\documentclass[10pt]{article}
\usepackage[T1]{fontenc}
\usepackage{lmodern,microtype,amsmath,amssymb,amsthm,mathtools}
\usepackage[margin=1in]{geometry}
\usepackage{booktabs,array,enumitem,xcolor,graphicx,mathrsfs}
\usepackage[
  colorlinks=true,
  linkcolor=blue!45!black,
  citecolor=blue!45!black,
  urlcolor=blue!45!black
]{hyperref}
\hypersetup{
  pdftitle={From Quadrupole Resonances to a Fourth-Order Effective Equation in High-Contrast Media},
  pdfauthor={Habib Ammari and Bowen Li},
  pdfsubject={Quadrupole homogenization of finite acoustic resonator arrays},
  pdfkeywords={Subwavelength resonances, quadrupole radiation,
    fourth-order effective equations, high-contrast acoustics}
}
\setlist{nosep,leftmargin=1.6em}
\numberwithin{equation}{section}

\newtheorem{theorem}{Theorem}[section]
\newtheorem{lemma}[theorem]{Lemma}
\newtheorem{proposition}[theorem]{Proposition}
\newtheorem{corollary}[theorem]{Corollary}
\theoremstyle{definition}
\newtheorem{definition}[theorem]{Definition}

\newcommand{\R}{\mathbb R}
\newcommand{\Z}{\mathbb Z}
\newcommand{\C}{\mathbb C}
\newcommand{\Q}{\mathcal Q}
\newcommand{\dd}{\,\mathrm d}
\newcommand{\op}[1]{\operatorname{#1}}

\newcommand{\Sph}{\mathbb S^2}
\newcommand{\cH}{\mathcal H}
\newcommand{\cM}{\mathcal M}
\newcommand{\fp}{\operatorname{fp}}
\newcommand{\scat}{\mathrm{sc}}
\newcommand{\fin}{\mathrm{fin}}
\newcommand{\pt}{\mathrm{pt}}
\newcommand{\inc}{\mathrm{in}}
\newcommand{\pv}{\operatorname{pv}}
\newcommand{\vm}{\mathsf v}
\newcommand{\Slat}{\mathsf S}
\title{From Quadrupole Resonances to a Fourth-Order Effective Equation in High-Contrast Media}
\author{Habib Ammari\thanks{Department of Mathematics, ETH Z\"urich,
R\"amistrasse 101, 8092 Z\"urich, Switzerland; and Hong Kong Institute
for Advanced Study, City University of Hong Kong, Kowloon Tong,
Hong Kong Special Administrative Region.
Email: \href{mailto:habib.ammari@math.ethz.ch}{habib.ammari@math.ethz.ch}.}
\and Bowen Li\thanks{Department of Mathematics, City University of
Hong Kong, Kowloon Tong, Hong Kong Special Administrative Region.
Email: \href{mailto:bowen.li@cityu.edu.hk}{bowen.li@cityu.edu.hk}.}}
\date{}
\begin{document}
\maketitle
\vspace{-1.2em}
\begin{abstract}
In this work, we study acoustic scattering by a finite array of high-contrast resonators near a subwavelength quadrupole resonance. For a single cluster of resonators, we show how symmetry and geometry determine the leading radiation pattern and the radiative decay rate of a resonant mode. We then consider a finite array of clusters, each consisting of four identical spherical resonators placed at the vertices of a square. In the quadrupole mode, opposite resonators oscillate in phase and adjacent resonators out of phase, causing the monopole and dipole moments to vanish. Under suitable frequency tuning, we derive a coupled system for the acoustic pressure and the quadrupole density in the homogenization limit. In particular, the acoustic pressure satisfies a strongly elliptic fourth-order equation inside the medium. We show that truncating the lattice forces the quadrupole density to vanish on the boundary and derive the resulting transmission conditions for the pressure. Finally, we identify a regime in which the macroscopic response is governed by a scalar Helmholtz equation, even though the pressure inside the resonators can still grow without bound.
\end{abstract}

\begingroup
\small
\textbf{Keywords.} Subwavelength resonances; multipole radiation; fourth-order effective equations; quadrupole homogenization; finite resonator arrays; high-contrast acoustic resonators.

\textbf{2020 Mathematics Subject Classification.} Primary 35B27, 35P25; Secondary 35B34, 35C20, 35J30.
\par
\endgroup

\section{Introduction}

Four identical spherical resonators placed at the vertices of a square support a mode in which opposite resonators oscillate in phase and adjacent resonators out of phase.
The monopole and dipole moments of this mode vanish by symmetry.
We show that its quadrupole moment is nonzero and determines the leading term of the far field.

In this paper, we study the propagation of acoustic waves through a finite array of such clusters near the quadrupole resonance.
Each cluster responds to the local pressure and to the difference of its second derivatives along the two diagonals of the square.
This coupling gives rise to a fourth-order equation for the pressure inside the sample.
A central question is how truncating the array determines the interface conditions for the effective scattering problem.

Layer potentials and capacitance matrices provide a framework for the analysis of subwavelength resonances \cite{MTM,Photonics,Minnaert,ADH}.
Effective medium theories have been derived near a monopole resonance \cite{AZ} and for coupled monopole and dipole resonances \cite{AFLYZ}.
For quantitative results in subcritical regimes, including high-contrast resonator packets, we refer to \cite{FAH}.
Liu et al.~\cite{LiuMetafluids} derived a quadrupolar effective parameter for a periodic array of thin-walled hollow cylinders in a fluid.
Related results include quadrupolar interface conditions in photonics \cite{LPDK,Fradkin,SilveirinhaBC} and the homogenization of a second-gradient material in elasticity \cite{PS}.

The analysis of subwavelength band gaps and band-edge envelopes \cite{Bandgap,ALZ} is closely related to high-frequency homogenization \cite{CKP}.
Near the upper edge of the first Bloch band, Ammari, Du, Fu, Jing and Melcher~\cite{ADFJM} obtained a sound-soft scattering limit away from the effective spectrum for a dense finite bubbly crystal with coordinate-reflection symmetry.
In the dilute array considered here, the Dirichlet condition applies to the quadrupole density, while the pressure satisfies a transmission law.

\begin{figure}[t]
\centering
\includegraphics[width=\textwidth]{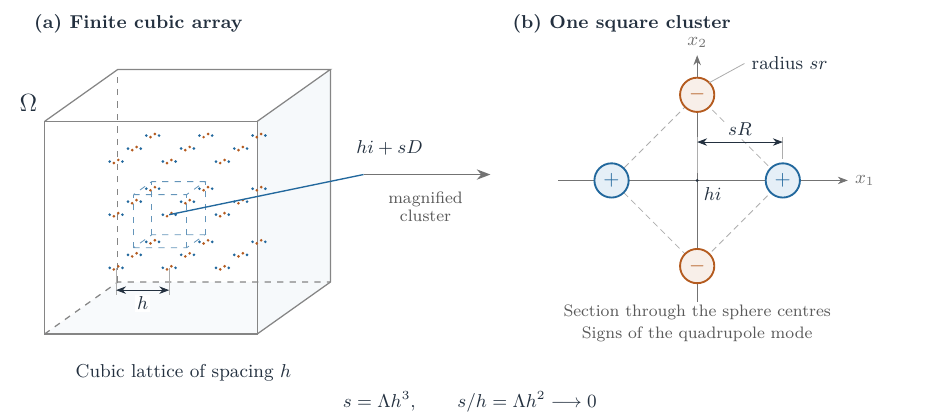}
\caption{(a) A finite array of aligned square clusters. The dashed cube indicates a lattice cell of side $h$. The clusters are enlarged for clarity. (b) A cross section of $hi+sD$ through the four ball centers. Each ball has radius $sr$ and its center lies at distance $sR$ from $hi$. The signs indicate the leading quadrupole mode.}
\label{fig:geometry-notation}
\end{figure}

\medskip
\noindent\textbf{Main results.}
Let $\Omega\subset\R^3$ be a bounded Lipschitz domain with connected exterior.
On a cubic lattice of spacing $h$, we retain the cells whose closures lie in $\Omega$.
In each retained cell centered at $hi$, $i\in\Z^3$, we place a cluster $hi+sD$, where $D$ consists of four balls of radius $0<r<R/\sqrt2$ centered at $(\pm R,0,0)$ and $(0,\pm R,0)$ (see Figure~\ref{fig:geometry-notation}).
As $h\to0$, the cluster scale $s$ and the interior-to-background density ratio $\delta_s$ satisfy
\[
s=\Lambda h^3,\qquad \delta_s=\mu^2s^2,\qquad \Lambda,\mu>0\ \text{fixed}.
\]

We first describe the resonance of a single cluster.
Feppon and Ammari~\cite[Sections~2.3.2, 2.3.5 and Remark~31]{FA} identified the eigenspaces of the square cluster and discussed the difficulty of obtaining a leading far field of higher multipole order.
For a general fixed cluster, let $m$ be the first harmonic degree allowed by a real one-dimensional character occurring once on the space of componentwise constants.
Symmetry excludes all lower radiation channels. If the corresponding charge moment is nonzero, the radiative decay rate is asymptotic to $\gamma_m\delta^{m+1}$ as the density contrast $\delta\to0$.
We give an explicit formula for $\gamma_m>0$ in Theorem~\ref{p1:resonance}.
For the scaled cluster $sD$ with contrast $\delta_s$, the decay rate is therefore asymptotic to $\mu^{2m+2}\gamma_m s^{2m+1}$ (Section~\ref{loc:geometry}).

For the alternating mode of the square, we have $m=2$ and the first radiating harmonic is proportional to $x_1^2-x_2^2$ (Corollary~\ref{loc:all-modes}).
The corresponding differential operator is given by
\[
T=\op{diag}(1,-1,0),\qquad \Q=T:D^2=\partial_1^2-\partial_2^2,
\]
where $M:D^2=\sum_{i,j=1}^3 M_{ij}\partial_i\partial_j$ for a constant matrix $M$.
The static quadrupole interaction $K(x)=\Q^2G_0(x)$, with $G_0(x)=1/(4\pi|x|)$ for $x\ne0$, is homogeneous of degree $-5$.
It contributes a leading lattice term $\lambda h^{-2}$, where $\lambda=\sum_{n\in\Z^3\setminus\{0\}}K(n)>0$.
To balance this interaction, we tune the incident frequency $\omega_h$ so that
\[
\Re\frac{h^3}{\alpha_2(s,\omega_h)}=\lambda h^{-2}+\tau.
\]
Here $\tau\in\R$ is a prescribed detuning and $\alpha_2$ is the quadrupole polarizability of one cluster.
For all sufficiently small $h$, this equation has a unique real solution $\omega_h$ near the limiting quadrupole resonance $\omega_0>0$, with $\omega_h\to\omega_0$ (Proposition~\ref{arr:tuning}).

Let $v$ denote the background sound speed and $\alpha_0$ the monopole polarizability of one cluster (see \eqref{loc:calibration}).
We set $k=\omega_0/v$ and $a=\lim_{h\to0}h^{-3}\alpha_0(s,\omega_h)<0$.
The lattice coefficients $M$ and $c_T$ are given by \eqref{lat:constants}.
Suppose that the incident Helmholtz fields at wavenumbers $\omega_h/v$ converge in $C^4$ near $\overline\Omega$ to a solution $U^{\inc}$ of $(\Delta+k^2)U^{\inc}=0$ in $\R^3$.
The limiting total pressure $u\in H^1_{\rm loc}(\R^3)$ and quadrupole density $t$ satisfy
\[
\begin{aligned}
(-\Delta-k^2)u&=a\mathbf1_\Omega u+\Q\widetilde t &&\text{in }\R^3,\\
(\tau-k^2c_T-M:D^2)t&=\Q u &&\text{in }\Omega,\\
t&\in H_0^1(\Omega),\qquad u-U^{\inc}\text{ outgoing}.&&
\end{aligned}
\]
Here, $\widetilde t$ denotes the zero extension of $t$ and $\mathbf1_\Omega$ the indicator of $\Omega$. Both equations hold in the sense of distributions.

For a smooth boundary and sufficiently regular solutions, the surface term in $\Q\widetilde t$ gives the transmission conditions
\[
[u]=0,\qquad [\partial_\nu u]=\nu\cdot T\nabla t|_-\quad\text{on }\partial\Omega,
\]
where $\nu$ is the outward unit normal, $[f]=f|_+-f|_-$ and $|_\pm$ denote the exterior and interior traces, respectively.
Eliminating $t$ in $\Omega$, we obtain the strongly elliptic fourth-order equation
\[
\bigl[(\tau-k^2c_T-M:D^2)(-\Delta-k^2-a)-\Q^2\bigr]u=0.
\]

The set $\mathcal E$ of complex detunings for which the homogeneous outgoing problem admits a nonzero solution is discrete (Theorem~\ref{eff:stability}).
For real $\tau$, Theorem~\ref{thm:finite-uniqueness} gives uniqueness whenever
\[
a\le -k^2\qquad\text{or}\qquad \tau\ge k^2c_T.
\]
Either inequality suffices for the finite sample, whereas both are needed to exclude nonzero real bulk wave vectors (Section~\ref{sec:dispersion}).

For each fixed $\tau\in\R\setminus\mathcal E$, we prove that the interpolated monopole and quadrupole densities converge strongly in $L^2(\Omega)$ to $au|_\Omega$ and $t$, respectively (Theorem~\ref{eff:physical}).
The scattered fields converge in $C^j$ on compact subsets of the exterior and the far fields in $C^j(\Sph)$ for every fixed $j\ge0$.
Replacing the clusters by point sources at the same spacing gives an $O(h^2)$ error in these norms.
Convergence from the point array to the continuum is qualitative.
We further determine the limiting pressure profile inside the resonators after rescaling the pressure by $h^6$ (Theorem~\ref{arr:interior-theorem}).

If we replace $\tau$ by $\eta_h\to+\infty$ with $h^2\eta_h\to0$, the quadrupole density tends to zero and the limiting pressure satisfies
\[
(-\Delta-k^2)u_0=a\mathbf1_\Omega u_0,\qquad u_0-U^{\inc}\text{ outgoing}.
\]
After multiplication by $\eta_h$, the quadrupole density converges to $\Q u_0|_\Omega$ (Proposition~\ref{prop:rescaled}).
If $\Q u_0|_\Omega\not\equiv0$, the $L^2$ norm of the pressure inside the resonators grows like $(h^3\eta_h)^{-1}$ (Corollary~\ref{cor:noncritical-interior}), compared with $h^{-3}$ at fixed nonexceptional detuning (Theorem~\ref{arr:interior-theorem}).
The $C^j(\Sph)$ norm of the far-field difference from the monopole point array at the same spacing has exact order $\eta_h^{-1}$ if and only if $\Q u_0|_\Omega\ne0$ (Corollary~\ref{cor:correction}).

\medskip
\noindent\textbf{Main difficulties and outline of the proofs.}
For a single cluster, cancellation of the lower static moments alone does not determine the leading far field.
We use symmetry to exclude the lower spherical harmonics at every frequency near the resonance.
The first nonzero charge moment then determines the leading far field and, through the outgoing flux, the radiative decay rate.

For the array, the main difficulty is to prove that $t$ has zero trace.
After subtracting the leading lattice term $\lambda h^{-2}$, the expansion of the lattice symbol at the origin identifies the limiting operator.
Since the quadrupole interaction changes sign, this expansion alone gives no control of rapidly oscillating densities.
We establish a coercive estimate on the entire Brillouin zone (Theorem~\ref{lat:band}).
Applied to the zero extension of the discrete density, this estimate controls differences across the sample boundary and yields $t\in H_0^1(\Omega)$ (Theorem~\ref{lat:boundary}).

To justify the point approximation for the acoustic transmission problem, we estimate the error in each interaction uniformly in the number of clusters.
Inversion symmetry eliminates the cubic moment, whose contribution to the quadrupole equation could otherwise be of order one.
Summing the remaining errors gives a residual of order $h^2$ relative to the incident field and the retained densities.
The stability of the point system then yields the approximation at fixed spacing.

The paper is organized as follows.
Section~\ref{p1:cluster} develops the single-cluster theory and gives explicit examples.
In Section~\ref{loc:geometry}, we analyze the square cluster and introduce the point interaction system.
Sections~\ref{lat:static} and~\ref{eff:section} establish the boundary condition and the convergence of the point system.
Section~\ref{eff:pde-section} studies the effective scattering problem, uniqueness, bulk dispersion and radiation.
Sections~\ref{eff:physical-section} and~\ref{sec:noncritical} establish the finite-array limits for fixed and growing detuning.
Section~\ref{sec:numerics} presents numerical methods and experiments.
Appendix~\ref{app:layer-potentials} collects the layer-potential and resonance expansions, and Appendix~\ref{cert:section} verifies a concrete choice of parameters.

\section{Multipole resonances of a single cluster}
\label{p1:cluster}

In this section, we determine the leading far field and the radiative decay rate of a subwavelength resonant mode of a fixed cluster.
Under a multiplicity-one assumption, we show that the first harmonic degree allowed by symmetry is the first radiating degree, provided that the corresponding charge moment is nonzero (Theorem~\ref{p1:resonance}).
We also compute the residue of the scattered far field under the low-frequency assumption on the incident field in Proposition~\ref{p1:driven}.

We follow the formulation in \cite[Sections~1.3 and~2.1]{ADH} and \cite[Sections~1.1--1.2]{MTM}.
The layer potentials and their low-frequency expansions are recalled in Appendix~\ref{app:layer-potentials}.

Let $N_D\in\mathbb N$ and $D=\bigcup_{i=1}^{N_D}D_i\subset\R^3$, where the $D_i$ are bounded, connected $C^{2,\alpha}$ domains with $0<\alpha<1$.
We assume that their closures are pairwise disjoint and that $\R^3\setminus\overline D$ is connected.
Let $v>0$ and $v_i>0$ be the wave speeds in the background and in $D_i$, respectively.
The density contrast $\delta_i>0$ is the ratio of the density in $D_i$ to that in the background.
Throughout this section, the resonators have the same material parameters, so that $v_i=v_b$ and $\delta_i=\delta$ for $i=1,\ldots,N_D$.
We keep $D$ and the wave speeds $v,v_b$ fixed as $\delta\to0$.
For a real frequency $\omega>0$, we set
\[
k=\omega/v,\qquad k_i=\omega/v_i,\qquad i=1,\ldots,N_D.
\]
Let $u^{\inc}$ be an incident field satisfying $(\Delta+k^2)u^{\inc}=0$ in $\R^3$, and let $u$ denote the total field.
We denote by $\nu$ the outward unit normal to $D$ and by $|_+$ and $|_-$ the exterior and interior traces, respectively.
The total field satisfies the transmission problem
\begin{equation}\label{p1:transmission}
\begin{cases}
(\Delta+k^2)u=0&\text{in }\R^3\setminus\overline D,\\
(\Delta+k_i^2)u=0&\text{in }D_i,\quad i=1,\ldots,N_D,\\
u|_+-u|_-=0&\text{on }\partial D,\\
\delta_i\left.\partial_\nu u\right|_+ -\left.\partial_\nu u\right|_-=0 &\text{on }\partial D_i,\quad i=1,\ldots,N_D,\\
u-u^{\inc}\text{ is outgoing}.&
\end{cases}
\end{equation}
Here, the scattered field $u^{\scat}=u-u^{\inc}$ satisfies the Sommerfeld radiation condition
\[
\lim_{r\to\infty}r(\partial_r-ik)u^{\scat}(r\theta)=0, \qquad \theta\in\Sph,
\]
uniformly in $\theta$, where $r=|x|$ and $\Sph$ is the unit sphere.
The far-field pattern $u^\infty$ is normalized by
\[
u^{\scat}(r\theta) =\frac{e^{ikr}}r\bigl(u^\infty(\theta)+O(r^{-1})\bigr), \qquad r\to\infty,
\]
with the remainder uniform in $\theta\in\Sph$.

Following \cite{ADH,MTM}, we use the outgoing Green function
\begin{equation}\label{p1:Green}
G^k(x)=-\frac{e^{ik|x|}}{4\pi|x|}, \qquad (\Delta+k^2)G^k=\delta_0,
\end{equation}
where $\delta_0$ denotes the Dirac mass at the origin.

For complex $\omega$ near zero, we define the outgoing exterior Dirichlet solution operator and its far-field map by analytic continuation from positive real frequencies.
We call $\omega$ a resonant frequency if \eqref{p1:transmission} with $u^{\inc}=0$ admits a nonzero outgoing solution in this sense.
Such a solution is called a resonant mode.
A family of resonant frequencies $\omega=\omega(\delta)$ is \emph{subwavelength} if it depends continuously on $\delta$ and satisfies
\[
\omega(\delta)\longrightarrow0\qquad\text{as }\delta\to0;
\]
see \cite[Definition~1.1]{ADH} and \cite[Definition~1.1]{MTM}.
Since the geometry and the wave speeds are fixed, the wavelengths are then large compared with the dimensions of the resonators.
For a resonance with $\Im\omega<0$, we call $-\Im\omega$ the radiative decay rate.

\subsection{The capacitance matrix and the Dirichlet-to-Neumann formulation}
\label{p1:capacitance-notation}
We first recall how the capacitance matrix relates the potentials on the resonators to their charges.
Let $\Gamma=\partial D$, and denote by $\chi_{\partial D_i}$ the characteristic function of $\partial D_i$ on $\Gamma$.
We use $\mathcal S_D^\kappa$ for both the single-layer potential associated with $G^\kappa$ and its common trace on $\Gamma$.
Since $\mathcal S_D^0:L^2(\Gamma)\to H^1(\Gamma)$ is an isomorphism (Appendix~\ref{app:layer-potentials}), we can define
\[
\psi_j=(\mathcal S_D^0)^{-1}[\chi_{\partial D_j}],\qquad j=1,\ldots,N_D.
\]
The capacitance matrix $C=(C_{ij})\in\R^{N_D\times N_D}$ is given by
\begin{equation}\label{p1:capacitance}
C_{ij}=-\int_{\partial D_i}\psi_j\,\dd\sigma,\qquad i,j=1,\ldots,N_D,
\end{equation}
in accordance with \cite[Definition~2.5]{ADH} and \cite[Definition~1.7]{MTM}.

The exterior potentials $V_j=\mathcal S_D^0[\psi_j]$ are harmonic in $\R^3\setminus\overline D$, satisfy $V_j|_{\partial D_i}=\delta_{ij}$, and decay as $O(|x|^{-1})$ at infinity.
Here, $\delta_{ij}$ is the Kronecker delta.
For $a\in\C^{N_D}$, the potential with boundary values $a_j$ on $\partial D_j$ and the associated single-layer density are given by
\[
\phi_a=\sum_{j=1}^{N_D}a_jV_j,\qquad \psi_a=\sum_{j=1}^{N_D}a_j\psi_j.
\]
By the jump relation \eqref{p1:jump} and the sign convention \eqref{p1:Green}, the charge density satisfies
\[
\rho_a=-\psi_a=-\left.\partial_\nu\phi_a\right|_+,\qquad (Ca)_i=\int_{\partial D_i}\rho_a\,\dd\sigma.
\]
In what follows, we use the charge density $\rho_a$ to define the harmonic moments.

The capacitance matrix is real symmetric and positive definite.
By \cite[Lemmas~2.11--2.12]{ADH} and \cite[Lemmas~1.13--1.14]{MTM}, we have
\[
a^*Ca=\int_{\R^3\setminus\overline D}|\nabla\phi_a|^2\,\dd x>0\qquad(a\ne0),
\]
where $a^*$ is the conjugate transpose.
Moreover, $C_{ij}<0$ for $i\ne j$ \cite[Lemma~1.15]{MTM}.

Let $\mathsf V_D=\op{diag}(|D_1|,\ldots,|D_{N_D}|)$ be the volume matrix.
Following \cite[Definition~2.6]{ADH} and \cite[Definition~1.8]{MTM}, we define the generalized capacitance matrix by
\[
\mathcal C_{ij}=\frac{\delta_i v_i^2}{|D_i|}C_{ij},\qquad \mathcal C=\delta v_b^2\mathsf V_D^{-1}C
\]
for the common material parameters considered here.
The matrix $C$ depends only on the geometry, while $\mathcal C$ incorporates the material parameters.
For positive material parameters, $\mathcal C$ is similar to a real symmetric positive definite matrix and hence admits a basis of eigenvectors (see \cite[Lemma~2.13]{ADH} and \cite[Lemma~1.16]{MTM}).

To separate the componentwise constant part of the boundary trace, we introduce the spaces $X=H^{1/2}(\Gamma)$ and $Y=H^{-1/2}(\Gamma)$.
The pairing $\langle\cdot,\cdot\rangle:Y\times X\to\C$ is bilinear, with $\langle g,f\rangle=\int_\Gamma gf\,\dd\sigma$ for regular functions.
Conjugation is written explicitly in energy identities, and $L^2$ inner products use the usual sesquilinear convention.
The single-layer trace $\mathcal S_D^\kappa:Y\to X$ and its inverse depend analytically on $\kappa$ near zero (Appendix~\ref{app:operator-expansions}).

Let $e_j$ denote the $j$\textsuperscript{th} standard basis vector of $\C^{N_D}$.
We identify $\C^{N_D}$ with the space of componentwise constant traces through the map $e:\C^{N_D}\to X$ and denote the averaging map by $J_{\rm av}:X\to\C^{N_D}$, where
\[
ea=\sum_{j=1}^{N_D}a_j\chi_{\partial D_j},\qquad (J_{\rm av}f)_j=\frac1{|\partial D_j|}\int_{\partial D_j}f\,\dd\sigma.
\]
In particular, $J_{\rm av}e=I$.
We denote the bilinear dual of $e$ by $e^*:Y\to\C^{N_D}$, so that
\[
(e^*g)_j=\langle g,\chi_{\partial D_j}\rangle,\qquad \rho_a=-(\mathcal S_D^0)^{-1}(ea),\qquad C=-e^*(\mathcal S_D^0)^{-1}e.
\]
The projection onto componentwise constant traces and its dual projection are
\[
P_X=eJ_{\rm av},\qquad \langle P_Yg,f\rangle=\langle g,P_Xf\rangle.
\]
Set $Q_X=I-P_X$ and $Q_Y=I-P_Y$.
The complementary spaces are
\[
X_0=Q_XX=\ker J_{\rm av},\qquad Y_0=Q_YY=\ker e^*.
\]
Thus, $X_0$ consists of traces with zero average on each component, and $Y_0$ consists of boundary densities with zero total charge on each component.

\noindent\textit{Reduction to the component averages.}
We now reduce \eqref{p1:transmission} to an equation for the mean values of the total field on the component boundaries.
For $(\omega,\delta)$ near $(0,0)$, the resulting $N_D\times N_D$ matrix determines the resonant frequencies and has a leading term given by the capacitance and volume matrices (Proposition~\ref{p1:operators}).

Let $\mathcal P_\kappa:X\to H^1(D)$ be the interior Dirichlet solution operator for $\Delta+\kappa^2$.
We denote by $T_{\rm int}(\kappa),T_{\rm ext}(\kappa):X\to Y$ the interior and outgoing exterior Dirichlet-to-Neumann (DtN) maps, respectively, using the outward normal to $D$ in both cases.
For complex $\kappa$ we use the analytic continuation of the exterior map.
Let $k_b=\omega/v_b$, $w=u^{\inc}|_\Gamma$ and $f=u|_\Gamma$.
For $\omega$ near zero, \eqref{p1:transmission} is equivalent to the boundary equation
\begin{equation}\label{p1:L}
L(\omega,\delta)f=-\delta(\mathcal S_D^k)^{-1}w,\qquad L(\omega,\delta)=T_{\rm int}(k_b)-\delta T_{\rm ext}(k).
\end{equation}
Indeed, the interior field is $\mathcal P_{k_b}f$, while the exterior field is
\[
u=u^{\inc}+\mathcal S_D^k\bigl[(\mathcal S_D^k)^{-1}(f-w)\bigr]\qquad\text{in }\R^3\setminus\overline D.
\]
Since $\partial_\nu u^{\inc}=T_{\rm int}(k)w$, the transmission condition on the normal derivatives gives $Lf=\delta(T_{\rm int}(k)-T_{\rm ext}(k))w$.
The jump relation \eqref{p1:jump} then yields \eqref{p1:L}.
For $u^{\inc}=0$, we thus recover the boundary integral formulation of \cite[Lemma~2.1]{ADH} and \cite[Lemma~1.2 and (1.47)]{MTM} in terms of the common trace $f$.
In particular, $\omega$ is a resonant frequency if and only if $\ker L(\omega,\delta)\ne\{0\}$.

The kernel of the static interior DtN map $T_0=T_{\rm int}(0)$ consists of the componentwise constant traces $e\C^{N_D}$.
Its restriction $T_0|_{X_0}:X_0\to Y_0$ is an isomorphism (Appendix~\ref{app:operator-expansions}).
With respect to this decomposition, we introduce the blocks
\begin{equation}\label{p1:As}
A=Q_YL|_{X_0},\qquad U=Q_YLe,\qquad V=e^*L|_{X_0},\qquad W=e^*Le.
\end{equation}
Here and below, we suppress the dependence of the blocks on $(\omega,\delta)$.
Since $L=T_0+O_{X\to Y}(|\omega|^2+|\delta|)$, the block $A:X_0\to Y_0$ is invertible near $(0,0)$.
Define
\begin{equation}\label{p1:Schur}
\mathcal E=e-A^{-1}U,\qquad \mathcal R=e^*-VA^{-1}Q_Y,\qquad \mathcal B=W-VA^{-1}U.
\end{equation}

\begin{proposition}[DtN formulation and capacitance reduction]\label{p1:operators}
For $(\omega,\delta)$ sufficiently close to $(0,0)$, the maps $\mathcal E$, $\mathcal R$ and the $N_D\times N_D$ matrix $\mathcal B$ are analytic, and
\[
\ker L=\mathcal E\ker\mathcal B,\qquad J_{\rm av}\mathcal E=I.
\]
The operator $L:X\to Y$ is Fredholm of index zero.
For fixed sufficiently small $\delta>0$, the characteristic values of $L(\cdot,\delta)$ near zero are precisely the zeros of $\det\mathcal B(\cdot,\delta)$ and coincide with the outgoing resonant frequencies.
Whenever $\mathcal B$ is invertible,
\begin{equation}\label{p1:inverse}
L^{-1}=A^{-1}Q_Y+\mathcal E\mathcal B^{-1}\mathcal R.
\end{equation}
Moreover, as $(\omega,\delta)\to(0,0)$,
\begin{equation}\label{p1:capacitance-leading}
\mathcal B(\omega,\delta)=\delta C-\frac{\omega^2}{v_b^2}\mathsf V_D+O\bigl(|\omega|^4+|\delta||\omega|+|\delta|^2\bigr),
\end{equation}
where the remainder is in matrix norm for the fixed geometry and wave speeds.
\end{proposition}

Taking the Schur complement of $A$ in \eqref{p1:As} gives the reduction, and the expansions in Appendix~\ref{app:operator-expansions}, in particular \eqref{p1:Icoeff}, together with the capacitance identity above, yield \eqref{p1:capacitance-leading}.

On the subwavelength scale $|\omega|=O(\delta^{1/2})$, the remainder in \eqref{p1:capacitance-leading} is $O(\delta^{3/2})$.
The leading-order resonance problem is therefore
\[
\delta Ca=\frac{\omega_{\rm lead}^2}{v_b^2}\mathsf V_Da,\qquad\text{equivalently}\qquad \mathcal Ca=\omega_{\rm lead}^2a,\qquad a\ne0.
\]
Thus, the corresponding eigenspaces of $\mathcal C$ determine the leading componentwise constant traces.
Denote the eigenvalues of $\mathcal C$ by $\lambda_n=\lambda_n(\delta)$, counted with multiplicity.
By \cite[Theorem~2.7]{ADH} and \cite[Theorem~1.9]{MTM}, the subwavelength resonant frequencies with non-negative real parts satisfy
\[
\omega_n(\delta)=\sqrt{\lambda_n}+O(\delta),\qquad \lambda_n=O(\delta),\qquad n=1,\ldots,N_D.
\]

\subsection{Multipole-capacitance maps}
To determine the radiation associated with a capacitance eigenvector, we consider the harmonic moments of its charge density.
Fix an origin and denote by $\cH_m$ the space of complex homogeneous harmonic polynomials of degree $m$ and by $\cH_m^*$ its complex-linear dual.
Recall that $\rho_a=-(\mathcal S_D^0)^{-1}(ea)\in Y$ and that the duality pairing in Section~\ref{p1:capacitance-notation} is bilinear.

\begin{definition}[Multipole-capacitance map]\label{p1:multipole-capacitance}
For $m\ge0$, we define
\begin{equation}\label{p1:cap-map}
\mathsf C_D^{(m)}:\C^{N_D}\longrightarrow\cH_m^*,\qquad (\mathsf C_D^{(m)}a)(H)=\langle\rho_a,H|_\Gamma\rangle=\int_\Gamma H(y)\rho_a(y)\,\dd\sigma(y).
\end{equation}
We also write
\begin{equation}\label{p1:moment}
\cM_H(a)=(\mathsf C_D^{(m)}a)(H),\qquad C^{(m)}_{H,j}=\langle\rho_{e_j},H|_\Gamma\rangle.
\end{equation}
\end{definition}

The pairing is well defined since $H|_\Gamma\in X$.
Linearity of the static problem gives
\begin{equation}\label{p1:cap-linearity}
\rho_a=\sum_{j=1}^{N_D}a_j\rho_{e_j},\qquad \cM_H(a)=\sum_{j=1}^{N_D}C^{(m)}_{H,j}a_j.
\end{equation}
Let $\mathbf1\in\R^{N_D}$ denote the all-ones vector.
In the basis consisting of the constant polynomial $1$, the degree-zero map has matrix
\begin{equation}\label{p1:cap-zero}
C^{(0)}=\mathbf1^TC.
\end{equation}
Thus, $C^{(0)}a$ is the total charge, whereas $Ca$ records the charge on each component.

For $a\ne0$, the first nonzero static harmonic moment has degree $m$ if and only if
\begin{equation}\label{p1:static-degree}
a\in\bigcap_{\ell=0}^{m-1}\ker\mathsf C_D^{(\ell)},\qquad \mathsf C_D^{(m)}a\ne0.
\end{equation}
For $m=0$ the intersection is the whole space.
At nonzero frequency, both the radial factors in the spherical harmonic expansion and the source density depend on the frequency.
Consequently, \eqref{p1:static-degree} alone does not imply that the lower spherical harmonic coefficients of the radiated field vanish.

\subsection{Symmetry-protected resonances and radiative decay}
\label{p1:symmetry}
Tsimokha et al.~\cite{TsimokhaSymmetry} classify the multipolar content of acoustic eigenmodes by symmetry.
We use the same group action on the boundary trace and on the far field to exclude all lower harmonic degrees along a resonance branch.
We then express the first nonzero term in the radiative decay rate in terms of a static charge moment.

Let a finite group $\mathsf G\subset O(3)$ preserve the geometry and all material parameters.
We define the action on $X$ by $(U_gf)(y)=f(g^{-1}y)$ and the action on $Y$ by duality, so that
\[
\langle U_g\rho,f\rangle=\langle\rho,U_{g^{-1}}f\rangle.
\]
If $gD_j=D_{\pi_g(j)}$, its action on component vectors is $(U_ga)_j=a_{\pi_g^{-1}(j)}$, so that $U_ge=eU_g$.
We use the same pullback action on fields and harmonic polynomials.
For a real one-dimensional character $\chi:\mathsf G\to\{\pm1\}$, the $\chi$ sector consists of all $f$ such that $U_gf=\chi(g)f$ for every $g\in\mathsf G$, or equivalently, $f(gy)=\chi(g)f(y)$.
The corresponding projection on each of these spaces is
\[
\Pi_\chi=\frac1{|\mathsf G|}\sum_{g\in\mathsf G}\chi(g)U_g.
\]

\begin{lemma}[Exact selection rule]\label{p1:selection}
Suppose that $\chi$ does not occur in the representation of $\mathsf G$ on $\cH_\ell$.
Then the degree-$\ell$ spherical harmonic component of the far field vanishes identically for every outgoing field in the $\chi$ sector.
Moreover, $\mathsf C_D^{(\ell)}a=0$ whenever $ea$ belongs to the $\chi$ sector.
\end{lemma}
\begin{proof}
Spherical harmonic projection commutes with orthogonal transformations, and the Bessel and Hankel radial factors are invariant under the group.
Hence the spherical harmonic component of degree $\ell$ transforms according to $\chi$ and must vanish by assumption.
For the static assertion, $(\mathcal S_D^0)^{-1}$ commutes with the group, so $\rho_a$ belongs to the $\chi$ sector whenever $ea$ does.
For every $H\in\cH_\ell$, duality gives
\[
\langle\rho_a,H|_\Gamma\rangle=\langle\rho_a,(\Pi_\chi H)|_\Gamma\rangle=0.
\]
\end{proof}

In the examples of Section~\ref{p1:examples}, we verify the nonvanishing of the first allowed moment by the following sign criterion.
\begin{lemma}[A criterion for a nonzero harmonic moment]\label{p1:hopf}
Suppose $a_j\in\{\pm1\}$ and a real $H_m\in\cH_m$ satisfies $a_jH_m>0$ on every $\partial D_j$.
Then $\cM_{H_m}(a)>0$.
\end{lemma}
\begin{proof}
The exterior maximum principle gives $-1<\phi_a<1$ away from the boundary.
By the Hopf lemma, $\left.\partial_\nu\phi_a\right|_+<0$ on $\partial D_j$ if $a_j=1$ and $\left.\partial_\nu\phi_a\right|_+>0$ if $a_j=-1$.
Thus, $\rho_a$ has the sign of $a_j$ on $\partial D_j$, and $H_m\rho_a>0$ on $\Gamma$.
\end{proof}

\begin{theorem}[A symmetry-protected degree-$m$ resonance]\label{p1:resonance}
Let $m\ge0$ be an integer.
Assume that $\chi$ occurs with multiplicity one in $e\C^{N_D}$ and that the corresponding subspace is spanned by a real vector $f_0=ea\ne0$.
Suppose that $\chi$ is absent from $\cH_\ell$ for $0\le\ell<m$, and $\mathsf C_D^{(m)}a\ne0$, equivalently $\cM_{H_m}(a)\ne0$ for some $H_m\in\cH_m$.
Set
\[
C_\chi=a^TCa,\qquad V_\chi=a^T\mathsf V_Da,\qquad \Omega_0=v_b\sqrt{C_\chi/V_\chi}.
\]
For sufficiently small $\delta>0$, there is a unique resonance branch in the $\chi$ sector satisfying $\omega(\delta)/\sqrt\delta\to\Omega_0$.
The quotient $\omega(\delta)/\sqrt\delta$ is analytic in $\sqrt\delta$ near zero, and the pole at $\omega(\delta)$ is simple in the $\chi$ sector for each such $\delta$.
Let $u_\delta$ be the resonant mode normalized so that its trace $f_\delta=u_\delta|_\Gamma$ satisfies $P_Xf_\delta=f_0$.
Then $f_\delta=f_0+O_X(\delta)$.

All spherical harmonic components of the far field of degree less than $m$ vanish identically.
The first nonzero far-field term is
\begin{equation}\label{p1:farfield}
u_\delta^\infty(\theta)=\delta^{m/2}(\Omega_0/v)^mA_m(\theta)+o(\delta^{m/2}),\qquad A_m\in\cH_m|_{\Sph}\setminus\{0\},
\end{equation}
uniformly for $\theta\in\Sph$, where
\begin{equation}\label{p1:Am}
A_m(\theta)=\frac{(-i)^m}{4\pi m!}\int_\Gamma(\theta\cdot y)^m\rho_a(y)\,\dd\sigma(y).
\end{equation}
The resonant frequency admits the expansion
\begin{equation}\label{p1:omega}
\omega(\delta)=\Omega_0\delta^{1/2}+\sum_{j=1}^m\Omega_{2j}\delta^{j+1/2}-i\gamma_m\delta^{m+1}+O(\delta^{m+3/2}),\qquad \Omega_{2j}\in\R,
\end{equation}
with
\begin{equation}\label{p1:gamma}
\gamma_m=\frac{v_b^2}{2\Omega_0V_\chi}\left(\frac{\Omega_0}{v}\right)^{2m+1}\|A_m\|_{L^2(\Sph)}^2>0.
\end{equation}
The same frequency may occur in other symmetry sectors.
\end{theorem}

\begin{proof}
\textit{Step 1.} We reduce the resonance problem in the $\chi$ sector to a scalar equation.
Set $\varepsilon=\sqrt\delta$ and write $\omega=\varepsilon z$, with $z$ near $\Omega_0$.
Since the boundary operators and the projections onto componentwise constants commute with the group action, the same holds for the maps in \eqref{p1:Schur}.
We introduce the corrected trace
\[
f_\chi(\varepsilon,z)=\mathcal E(\varepsilon z,\varepsilon^2)a=f_0-A(\varepsilon z,\varepsilon^2)^{-1}Q_YL(\varepsilon z,\varepsilon^2)f_0.
\]
Then $P_Xf_\chi=f_0$, $Q_YL(\varepsilon z,\varepsilon^2)f_\chi=0$, and $f_\chi=f_0+O_X(\varepsilon^2)$.
It remains to solve the equation for the component averages.
To this end, set
\begin{equation}\label{p1:F}
F(\varepsilon,z)=\varepsilon^{-2}\langle L(\varepsilon z,\varepsilon^2)f_\chi,f_0\rangle=\varepsilon^{-2}a^T\mathcal B(\varepsilon z,\varepsilon^2)a.
\end{equation}
Since $\mathcal B$ commutes with the group action and $\chi$ has multiplicity one on the componentwise constants, $\mathcal B(\varepsilon z,\varepsilon^2)a$ belongs to $\operatorname{span}\{a\}$.
Since $a$ is real and nonzero, the remaining equation is equivalent to $F(\varepsilon,z)=0$ for $\varepsilon\ne0$.
By the expansions in Appendix~\ref{app:operator-expansions}, $F$ extends analytically to $\varepsilon=0$, with
\[
F(0,z)=C_\chi-z^2V_\chi/v_b^2,\qquad F_z(0,\Omega_0)=-2\Omega_0V_\chi/v_b^2\ne0.
\]
The analytic implicit-function theorem gives a unique root $z=z(\varepsilon)$ near $\Omega_0$.
Thus, $\omega(\delta)=\sqrt\delta\,z(\sqrt\delta)$ is the required resonance, and $f_\delta=f_\chi(\sqrt\delta,z(\sqrt\delta))=f_0+O_X(\delta)$.
Since $F_z(\varepsilon,z(\varepsilon))\ne0$ for sufficiently small $\varepsilon$, the reconstruction of the resonant field and \eqref{p1:inverse} give a simple pole in the $\chi$ sector for each sufficiently small $\delta>0$.

\textit{Step 2.} We determine the leading term in the far field of the outgoing solution with trace $f_\chi(\varepsilon,z)$.
Let
\[
\kappa=\varepsilon z/v,\qquad \rho(\varepsilon,z)=-(\mathcal S_D^\kappa)^{-1}f_\chi(\varepsilon,z).
\]
The exterior solution is $-\mathcal S_D^\kappa[\rho(\varepsilon,z)]$, with $\rho(0,z)=\rho_a$.
By \eqref{p1:Green}, its far field is
\[
U^\infty(\theta;\varepsilon,z)=\frac1{4\pi}\int_\Gamma e^{-i\kappa\theta\cdot y}\rho(\varepsilon,z;y)\,\dd\sigma(y).
\]
Expanding in $Y$, we write $\rho(\varepsilon,z)=\sum_{j\ge0}\varepsilon^j\rho_j(z)$.
Every coefficient belongs to the $\chi$ sector, and $\rho_0=\rho_a$.
The Fischer decomposition expresses a homogeneous polynomial of degree $p$ as a sum of terms $|y|^{2t}H_{p-2t}(y)$, with $H_{p-2t}\in\cH_{p-2t}$.
Since the radial factors are invariant under $\mathsf G$ and $\chi$ is absent from $\cH_\ell$ for $\ell<m$, each $\rho_j$ annihilates every polynomial of degree $p<m$.
In the expansion of $U^\infty$, the coefficient of $\varepsilon^q$ involves pairings of $\rho_j$ with $(\theta\cdot y)^p$ for $p+j=q$.
All such pairings vanish for $q<m$.
At order $m$, the only contribution comes from $p=m$ and $j=0$.
For $m\ge2$, the resulting polynomial in $\theta$ is harmonic because
\[
\Delta_\theta\int_\Gamma(\theta\cdot y)^m\rho_a(y)\,\dd\sigma(y)=m(m-1)\int_\Gamma |y|^2(\theta\cdot y)^{m-2}\rho_a(y)\,\dd\sigma(y)=0.
\]
Indeed, the polynomial $|y|^2(\theta\cdot y)^{m-2}$ is a sum of radial multiples of harmonics of degree at most $m-2$, which have no $\chi$ component.
For $m=0,1$, harmonicity is automatic.
Thus, $A_m$ in \eqref{p1:Am} belongs to $\cH_m|_{\Sph}$.
Since the powers $(\theta\cdot y)^m$ span the homogeneous polynomials of degree $m$, the nonzero harmonic moment ensures $A_m\ne0$.
We obtain
\[
U^\infty(\theta;\varepsilon,z)=\varepsilon^m(z/v)^mA_m(\theta)+o(\varepsilon^m),
\]
uniformly for $\theta\in\Sph$ and locally uniformly for complex $z$ near $\Omega_0$.
Evaluating at $z(\varepsilon)$ proves \eqref{p1:farfield}.
By Lemma~\ref{p1:selection}, the lower spherical harmonic components vanish identically for each sufficiently small $\delta>0$.

\textit{Step 3.} We use the outgoing flux to compute the imaginary part of the resonant frequency.
Take $\varepsilon>0$ and $z$ real and close to $\Omega_0$.
Since $Q_YLf_\chi=0$ and $P_Xf_\chi=f_0$, duality gives
\[
\langle L(\varepsilon z,\varepsilon^2)f_\chi,\overline{f_0}\rangle=\langle L(\varepsilon z,\varepsilon^2)f_\chi,\overline{f_\chi}\rangle.
\]
The interior DtN map is self-adjoint, and the outgoing exterior flux identity is
\[
\Im\langle T_{\rm ext}(\kappa)f_\chi,\overline{f_\chi}\rangle=\kappa\|U^\infty\|_{L^2(\Sph)}^2,\qquad \kappa=\varepsilon z/v>0.
\]
Since the exterior term of $L(\varepsilon z,\varepsilon^2)$ carries the factor $-\varepsilon^2$, \eqref{p1:F} gives
\begin{equation}\label{p1:flux}
\Im F(\varepsilon,z)=-(z/v)^{2m+1}\|A_m\|_{L^2(\Sph)}^2\varepsilon^{2m+1}+o(\varepsilon^{2m+1}).
\end{equation}
The remainder is uniform for real $z$ in a smaller neighborhood of $\Omega_0$.
The real material parameters and the outgoing Green function give $F(-\varepsilon,z)=\overline{F(\varepsilon,\overline z)}$ for real $\varepsilon$ and complex $z$.
Hence, the even Taylor coefficients in $\varepsilon$ are real on the real axis, and the odd coefficients are purely imaginary.
By \eqref{p1:flux}, the odd coefficients of order less than $2m+1$ vanish for real $z$ near $\Omega_0$ and hence also for complex $z$ by analyticity.
Uniqueness of the root gives $z(-\varepsilon)=\overline{z(\varepsilon)}$ for real $\varepsilon$.
Substitution into $F(\varepsilon,z(\varepsilon))=0$ yields
\[
z(\varepsilon)=\Omega_0+\sum_{j=1}^m\Omega_{2j}\varepsilon^{2j}-i\gamma_m\varepsilon^{2m+1}+O(\varepsilon^{2m+2}),\qquad \Omega_{2j}\in\R.
\]
At order $\varepsilon^{2m+1}$, the coefficient equation is
\[
F_z(0,\Omega_0)(-i\gamma_m)-i(\Omega_0/v)^{2m+1}\|A_m\|_{L^2(\Sph)}^2=0.
\]
Substituting the value of $F_z(0,\Omega_0)$ gives \eqref{p1:gamma}.
Multiplying the expansion of $z(\varepsilon)$ by $\varepsilon=\sqrt\delta$ yields \eqref{p1:omega} and shows that the resonance lies in the lower half-plane.
\end{proof}

Theorem~\ref{p1:resonance} determines the first radiating degree, but higher degrees allowed by symmetry may also contribute to the far field.
For $m=0$, \eqref{p1:gamma} gives $\gamma_0=v_b^2|\mathbf1^TCa|^2/(8\pi vV_\chi)$, in agreement with the order-$\delta$ damping term in \cite[Section~1.6]{MTM}.
For $m>0$, the total charge vanishes, and \eqref{p1:gamma} identifies the first nonzero damping term.
The estimates are for a fixed cluster and need not be uniform as the gaps between the components tend to zero.

\begin{corollary}[Radiation in terms of harmonic moments]\label{p1:cap-radiation}
Under the assumptions of Theorem~\ref{p1:resonance}, let $Y_{m,1},\ldots,Y_{m,2m+1}$ be a real orthonormal basis of the spherical harmonics of degree $m$ in $L^2(\Sph)$.
Put
\[
H_{m,\ell}(y)=|y|^mY_{m,\ell}(\widehat y),\qquad c_\ell=(\mathsf C_D^{(m)}a)(H_{m,\ell}).
\]
Here, $\widehat y=y/|y|$ for $y\ne0$, and $H_{m,\ell}$ is extended polynomially to the origin.
The leading amplitude in \eqref{p1:farfield} satisfies
\begin{equation}\label{p1:cap-amplitude}
A_m(\theta)=\frac{(-i)^m}{(2m+1)!!}\sum_{\ell=1}^{2m+1}c_\ell Y_{m,\ell}(\theta),\qquad \|A_m\|_{L^2(\Sph)}^2=\frac{\sum_\ell|c_\ell|^2}{[(2m+1)!!]^2}.
\end{equation}
Here, $(2m+1)!!=1\cdot3\cdots(2m+1)$.
In particular, $\mathsf C_D^{(m)}a$ determines the norm entering the decay coefficient \eqref{p1:gamma}.
\end{corollary}
\begin{proof}
Let $j_m$ be the spherical Bessel function of order $m$.
The degree-$m$ projection in $\theta$ of $e^{-i\kappa\theta\cdot y}$ is
\[
4\pi(-i)^m j_m(\kappa|y|)\sum_{\ell=1}^{2m+1}Y_{m,\ell}(\theta)Y_{m,\ell}(\widehat y).
\]
Substituting $j_m(t)=t^m/(2m+1)!!+O(t^{m+2})$ into the far-field representation and using the limiting density $\rho_a$ gives the expansion of $A_m$ in \eqref{p1:cap-amplitude}.
The norm identity follows from orthonormality.
\end{proof}

\subsection{Explicit examples}
\label{p1:examples}
We now construct clusters for which the first radiating degree is prescribed.
An alternating mode on a regular ring realizes any positive degree, while the coordinate reflections of a cube give modes of degrees zero through three.
In both constructions, the centers and radii remain fixed as $\delta\to0$.

\noindent\textit{Alternating regular rings.}
On a ring of $2m$ balls, a rotation by $\pi/m$ changes the sign of the alternating mode.
Using the cyclic decomposition in \cite[Section~2.3.2]{FA}, we show that the first nonzero harmonic moment of this mode has degree $m$.

\begin{proposition}\label{p1:ring}
Fix an integer $m\ge1$ and $R>0$.
Take $2m$ identical balls with centers and component potentials
\[
z_j=R(\cos(j\pi/m),\sin(j\pi/m),0),\qquad a_j=(-1)^j,\qquad j=0,\ldots,2m-1,
\]
and common radius $0<r<R\sin(\pi/(2m))$.
Then $Ca=c_ma$ for some $c_m>0$.
With $V_0=4\pi r^3/3$, the corresponding subwavelength resonance with positive real part satisfies
\[
\frac{\omega(\delta)}{\sqrt\delta}\longrightarrow v_b\sqrt{c_m/V_0},\qquad -\Im\omega(\delta)\sim\gamma_m\delta^{m+1},\qquad \gamma_m>0.
\]
Its first radiating degree is exactly $m$, with $\gamma_m$ given by \eqref{p1:gamma}.
\end{proposition}
\begin{proof}
Rotation by $\pi/m$ cyclically permutes the balls, and its $-1$ eigenspace on componentwise constants is one-dimensional and spanned by $a$.
Since $C$ commutes with the rotation, $a$ is an eigenvector of $C$ with eigenvalue $c_m>0$ by positive definiteness.
Since $\mathsf V_D=V_0I$, the leading frequency coefficient in Theorem~\ref{p1:resonance} is $\Omega_0=v_b\sqrt{c_m/V_0}$.

A degree-$\ell$ spherical harmonic has azimuthal orders $|q|\le\ell$, so none has rotation eigenvalue $-1$ when $\ell<m$.
The harmonic polynomial $H_m(x)=\Re(x_1+ix_2)^m$ has sign $a_j$ at $z_j$.
The distance from $z_j$ to the nearest nodal half-plane of $H_m$ is $R\sin(\pi/(2m))>r$.
Thus, $a_jH_m>0$ on every inclusion boundary, and Lemma~\ref{p1:hopf} gives $\cM_{H_m}(a)>0$.
Theorem~\ref{p1:resonance} now gives the first radiating degree and the stated decay rate.
\end{proof}

\noindent\textit{Eight balls at cube vertices.}
For eight balls centered at the vertices of a cube, the first radiating degree equals the number of coordinate reflections under which the mode is odd.

\begin{proposition}\label{p1:cube}
Take eight balls with centers $z_\sigma=R(\sigma_1,\sigma_2,\sigma_3)$, where $R>0$ and $\sigma_j\in\{\pm1\}$, and common radius $0<r<R$.
For $A\subset\{1,2,3\}$, define
\[
a^A_\sigma=\prod_{j\in A}\sigma_j,\qquad H_A(x)=\prod_{j\in A}x_j,
\]
with empty products equal to $1$.
Each $a^A$ is a capacitance eigenvector.
The associated subwavelength resonance with positive real part has first radiating degree $|A|$ and radiative decay rate of order $\delta^{|A|+1}$.
Consequently, the numbers of symmetry modes with first radiating degrees $0,1,2,3$ are $1,3,3,1$, respectively.
\end{proposition}
\begin{proof}
The vectors $a^A$ span the eight distinct character spaces of the coordinate-reflection group, each with multiplicity one on componentwise constants.
Since the capacitance matrix commutes with the reflections, each $a^A$ is an eigenvector.
Every polynomial transforming according to the character of $a^A$ is odd in each coordinate indexed by $A$ and hence has degree at least $|A|$.
The polynomial $H_A$ is harmonic and has degree $|A|$.
Because $r<R$, each coordinate has constant sign on each ball, and $a^A_\sigma H_A>0$ on its boundary.
Lemma~\ref{p1:hopf} verifies the nonzero moment, so Theorem~\ref{p1:resonance} applies to every $A$.
There are $\binom{3}{m}$ such subsets of size $m$, which gives the stated counts.
\end{proof}

In particular, $a_\sigma=\sigma_1\sigma_2\sigma_3$ is octupolar, with radiative decay rate of order $\delta^4$.

\noindent\textit{Why static cancellation is insufficient.}
We illustrate the distinction between vanishing static moments and the exact selection rule of Lemma~\ref{p1:selection} with three collinear point charges.
Fix $d\in\Sph$, $\ell>0$, and $c\in\C\setminus\{0\}$.
Prescribe charges $c(1,-2,1)$ at $-\ell d,0,\ell d$, respectively, so that their total charge and dipole moment vanish.
With the Green function \eqref{p1:Green} and the charge convention of Section~\ref{p1:capacitance-notation}, the outgoing field is
\[
w(x)=-c\bigl[G^k(x+\ell d)-2G^k(x)+G^k(x-\ell d)\bigr].
\]
Its far field is
\[
w^\infty(\theta)=\frac{c}{2\pi}\bigl[\cos(k\ell\,\theta\cdot d)-1\bigr].
\]

Let $\Pi_j$ denote projection onto spherical harmonics of degree $j$.
Set $j_0(t)=\sin(t)/t$, with $j_0(0)=1$, and $P_2(t)=(3t^2-1)/2$.
Averaging over the sphere and expanding in $k$ give
\begin{align*}
\Pi_0w^\infty&=\frac{c}{2\pi}\bigl[j_0(k\ell)-1\bigr]=-\frac{c(k\ell)^2}{12\pi}+O\bigl(|c||k\ell|^4\bigr),\\
\Pi_2w^\infty(\theta)&=-\frac{c(k\ell)^2}{6\pi}P_2(\theta\cdot d)+O\bigl(|c||k\ell|^4\bigr),
\end{align*}
as $k\to0$, uniformly in $\theta\in\Sph$.
The exact monopole term therefore has the same order as the quadrupole term, despite the vanishing static monopole and dipole moments.
This example concerns prescribed sources.
For a resonant mode, the leading trace must also satisfy the capacitance eigenvalue problem of Section~\ref{p1:capacitance-notation}.

\subsection{The driven response near a resonance}
\label{p1:response}
We next consider the response of a cluster to an incident wave near the resonance of Theorem~\ref{p1:resonance}.
In the modal formulation of \cite{FA}, we show that the leading far-field residue in the $\chi$ sector is the product of an incident coupling coefficient and the radiation pattern $A_m$.

Let $W(x,\omega)$ solve $(\Delta+\omega^2/v^2)W=0$ in a fixed neighborhood of $\overline D$ and be analytic in $\omega$ near zero.
Write $w(\omega)=W(\cdot,\omega)|_\Gamma$, and let $f$ be the corresponding total trace.
By \eqref{p1:L}, the forcing equation and the scattered charge density are
\begin{equation}\label{p1:forcing}
L(\omega,\delta)f=-\delta(\mathcal S_D^k)^{-1}w,\qquad m_\delta[W]=-(\mathcal S_D^k)^{-1}(f-w),\qquad k=\omega/v.
\end{equation}
With the negative Green function \eqref{p1:Green}, the outgoing scattered field is
\begin{equation}\label{p1:source}
u_\delta^{\scat}(x)=-\langle m_\delta[W](y),G^k(x-y)\rangle,\qquad x\in\R^3\setminus\overline D.
\end{equation}
Its trace is $f-w$, and its far field is
\[
u_\delta^\infty(\theta,\omega)=\frac1{4\pi}\langle m_\delta[W](y),e^{-ik\theta\cdot y}\rangle.
\]
Let $w_\chi=\Pi_\chi w$ and $f_{\delta,\chi}=\Pi_\chi f$, and denote the far field produced by $w_\chi$ by $u_{\delta,\chi}^\infty$.
The expansion of the incident projection in the following proposition is an additional assumption, since analyticity in $\omega$ alone does not imply it.

\begin{proposition}[Driven residue]\label{p1:driven}
Under the assumptions of Theorem~\ref{p1:resonance}, suppose
\[
w_\chi(\omega)=\omega^mP_m|_\Gamma+O_X(|\omega|^{m+1})\qquad\text{as }\omega\to0
\]
for complex $\omega$, where $P_m\in\cH_m$ and $\cM_{P_m}(a)\ne0$.
Then the residue with respect to the physical frequency $\omega$ satisfies
\begin{equation}\label{p1:drivenresidue}
\begin{aligned}
\mathop{\rm Res}_{\omega=\omega(\delta)}u_{\delta,\chi}^\infty(\theta,\omega)&=\delta^{m+1/2}\bigl(R_m(\theta)+o(1)\bigr),\\
R_m&=-\frac{v_b^2\Omega_0^m}{2\Omega_0V_\chi}\left(\frac{\Omega_0}{v}\right)^m\cM_{P_m}(a)A_m\ne0,
\end{aligned}
\end{equation}
with the error uniform for $\theta\in\Sph$.
\end{proposition}
\begin{proof}
As in the proof of Theorem~\ref{p1:resonance}, set $\varepsilon=\sqrt\delta$ and $\omega=\varepsilon z$.
We use the corrected trace $f_\chi(\varepsilon,z)$ and the scalar function $F(\varepsilon,z)$ in \eqref{p1:F}, with its simple zero $z(\varepsilon)$.
All operator blocks below are evaluated at $(\omega,\delta)=(\varepsilon z,\varepsilon^2)$.
Put
\[
g_\chi=-\varepsilon^2(\mathcal S_D^{\varepsilon z/v})^{-1}w_\chi(\varepsilon z),\qquad \rho(\varepsilon,z)=-(\mathcal S_D^{\varepsilon z/v})^{-1}f_\chi(\varepsilon,z).
\]
Green's formula and the symmetry of the single-layer kernel imply that $L$ and $(\mathcal S_D^{\varepsilon z/v})^{-1}$ are symmetric with respect to the bilinear pairing.
Since $Q_YLf_\chi=0$, the dual projection identity yields
\[
a^T\mathcal Rg_\chi=\langle g_\chi,f_\chi\rangle=\varepsilon^2\langle\rho(\varepsilon,z),w_\chi(\varepsilon z)\rangle.
\]
The inverse formula \eqref{p1:inverse}, restricted to the $\chi$ sector, therefore gives
\[
f_{\delta,\chi}=A^{-1}Q_Yg_\chi+\frac{N(\varepsilon,z)}{F(\varepsilon,z)}f_\chi,\qquad N(\varepsilon,z)=\langle\rho(\varepsilon,z),w_\chi(\varepsilon z)\rangle.
\]

The first term is analytic in $z$ on a fixed disc about $\Omega_0$ for sufficiently small $\varepsilon$.
The incident trace subtracted in \eqref{p1:forcing} is also analytic, so the far field has the decomposition
\[
u_{\delta,\chi}^\infty(\theta,\varepsilon z)=u_{\rm reg}^\infty(\theta;\varepsilon,z)+\frac{N(\varepsilon,z)}{F(\varepsilon,z)}U^\infty(\theta;\varepsilon,z),
\]
where $u_{\rm reg}^\infty$ is analytic in $z$ and $U^\infty$ is the outgoing far field with trace $f_\chi$.
Since $\rho(\varepsilon,z)=\rho_a+O_Y(\varepsilon)$, the assumed incident expansion gives
\[
N(\varepsilon,z)=\varepsilon^mz^m\cM_{P_m}(a)+O(\varepsilon^{m+1}),
\]
uniformly on a smaller fixed disc about $\Omega_0$.

Taking the residue at the simple zero $z=z(\varepsilon)$ and returning to the frequency variable $\omega=\varepsilon z$ gives
\[
\mathop{\rm Res}_{\omega=\omega(\delta)}u_{\delta,\chi}^\infty(\theta,\omega)=\varepsilon\frac{N(\varepsilon,z(\varepsilon))}{F_z(\varepsilon,z(\varepsilon))}U^\infty(\theta;\varepsilon,z(\varepsilon)).
\]
The change of variables accounts for the factor $\varepsilon$.
By Theorem~\ref{p1:resonance} and its proof,
\[
z(\varepsilon)=\Omega_0+O(\varepsilon),\qquad F_z(\varepsilon,z(\varepsilon))=-2\Omega_0V_\chi/v_b^2+O(\varepsilon),
\]
and
\[
U^\infty(\theta;\varepsilon,z(\varepsilon))=\varepsilon^m(\Omega_0/v)^mA_m(\theta)+o(\varepsilon^m)
\]
uniformly for $\theta\in\Sph$.
Substitution gives \eqref{p1:drivenresidue}, since $\varepsilon^{2m+1}=\delta^{m+1/2}$.
Since $\cM_{P_m}(a)\ne0$ and $A_m\ne0$, the residue coefficient $R_m$ is nonzero.
\end{proof}

\section{The square cluster and the point interaction model}
\label{loc:geometry}
In this section, we study the four-ball cluster in Figure~\ref{fig:geometry-notation}.
We first show that its quadrupole resonance is separated from the monopole and dipole resonances for every admissible radius (Lemma~\ref{loc:ordering} and Corollary~\ref{loc:all-modes}).
Near the quadrupole resonance, we derive asymptotic formulas for the monopole and quadrupole polarizabilities and obtain uniform estimates for the response to a local incident field (Proposition~\ref{loc:polarizability} and Lemma~\ref{loc:local}).
We use these estimates to introduce a point interaction model for a finite array of such clusters.

\subsection{Spectral separation of the quadrupole resonance}
Let the four reference balls have radius $0<r<R/\sqrt2$ and centers
\[
p_1=(R,0,0),\quad p_2=(0,R,0),\quad p_3=(-R,0,0),\quad p_4=(0,-R,0).
\]
Write $V_0=4\pi r^3/3$, $b_q=(1,-1,1,-1)^T$, and $N=4V_0$.
By square symmetry, the capacitance matrix has eigenvalues $c_e$ and $c_q$ associated with the vectors $\mathbf1$ and $b_q$, respectively, and a double eigenvalue $c_d$ on the dipole space (see \cite[Section~2.3.5]{FA}).
A reflection argument gives the following strict ordering.

\begin{lemma}[Spectral ordering for the square]\label{loc:ordering}
For every $0<r<R/\sqrt2$,
\begin{equation}\label{loc:gap}
c_e<c_d<c_q.
\end{equation}
\end{lemma}
\begin{proof}
Square symmetry gives
\[
C=\begin{pmatrix}
c_0&b&c&b\\
b&c_0&b&c\\
c&b&c_0&b\\
b&c&b&c_0
\end{pmatrix},\qquad
c_e=c_0+2b+c,\quad c_d=c_0-c,\quad c_q=c_0-2b+c.
\]
The negativity of the off-diagonal entries recalled in Section~\ref{p1:capacitance-notation} gives $b,c<0$.
To compare them, set $\phi=\phi_{e_1}-\phi_{e_4}$.
The reflection $(x_1,x_2,x_3)\mapsto(-x_2,-x_1,x_3)$ interchanges balls $1$ and $4$ as well as balls $2$ and $3$.
By uniqueness of the exterior Dirichlet problem, $\phi$ is odd with respect to the plane $x_1+x_2=0$.
Since $r<R/\sqrt2$, balls $1,2$ lie strictly in the positive half-space.
In the connected domain
\[
\{x_1+x_2>0\}\setminus(\overline D_1\cup\overline D_2),
\]
$\phi$ is harmonic, equals one on ball $1$, vanishes on ball $2$ and on the plane, and tends to zero at infinity.
The strong maximum principle therefore gives $\phi>0$ in this domain.
On $\partial D_2$, the Hopf lemma gives $\left.\partial_\nu\phi\right|_+ >0$, with $\nu$ pointing out of the ball.
Thus,
\[
b-c=C_{21}-C_{24} =-\int_{\partial D_2}\left.\partial_\nu\phi\right|_+\,\dd S<0.
\]
It follows that $c_d-c_e=-2(b+c)>0$ and $c_q-c_d=2(c-b)>0$.
\end{proof}

We now consider a cluster $z+sD$ with density contrast $\delta_s=\mu^2s^2$.
Under the change of variables $x=z+sy$, a physical frequency $\omega$ corresponds to the frequency $s\omega$ on the reference cluster $D$.
Thus, $\omega_{\rm phys}(s)=s^{-1}\omega_{\rm ref}(\mu^2s^2)$, and \eqref{p1:omega} gives
\[
 -\Im\omega_{\rm phys}(s)\sim \mu^{2m+2}\gamma_m^{\rm ref}s^{2m+1},
\]
where $\gamma_m^{\rm ref}$ denotes the coefficient in \eqref{p1:gamma}.

For the volume and single-layer potentials in the array problem, we adopt the convention
\[
 G_\kappa(x)=-G^\kappa(x)=\frac{e^{i\kappa|x|}}{4\pi|x|},
 \qquad S_\kappa=-\mathcal{S}_D^\kappa .
\]
In this notation, \eqref{p1:jump} reads $T_{\rm ext}(\kappa)=T_{\rm int}(\kappa)-S_\kappa^{-1}$, and $S_0^{-1}ea=\rho_a$.
We write $L_s,A_s,\mathcal E_s,\mathcal R_s$ for the operators in \eqref{p1:L}--\eqref{p1:Schur} evaluated at $(s\omega,\mu^2s^2)$.
We normalize the reduced matrix by
\[
 \mathcal{B}_s=s^{-2}\mathcal{B}(s\omega,\mu^2 s^2),\qquad
 \mathcal{B}_0=\mu^2 C-\omega^2\mathsf V_D/v_b^2.
\]
The analytic extension at $s=0$ follows from Proposition~\ref{p1:operators} and the expansions in Appendix~\ref{app:operator-expansions}.

\begin{corollary}[Monopole, dipole, and quadrupole modes]\label{loc:all-modes}
For every $0<r<R/\sqrt2$, the cluster $D_s=sD$ with $\delta_s=\mu^2s^2$ has the four modes listed below.
The vectors specify their leading constant traces, and each displayed radiative decay rate has a strictly positive leading coefficient.
\begin{center}
\small
\begin{tabular}{@{}llll@{}}
\toprule
Mode & Leading vector & First harmonic & $-\Im\omega(s)$\\
\midrule
Monopole & $b_e=(1,1,1,1)$ & $1$ & $\asymp s$\\
Dipole $+$ & $b_{d,+}=(1,1,-1,-1)$ & $x_1+x_2$ & $\asymp s^3$\\
Dipole $-$ & $b_{d,-}=(1,-1,-1,1)$ & $x_1-x_2$ & $\asymp s^3$\\
Quadrupole & $b_q=(1,-1,1,-1)$ & $x_1^2-x_2^2$ & $\asymp s^5$\\
\bottomrule
\end{tabular}
\end{center}
Their leading frequencies are
\[
\omega_{e,0}=\mu v_b\sqrt{c_e/V_0} <\omega_{d,0}=\mu v_b\sqrt{c_d/V_0} <\omega_{q,0}=\mu v_b\sqrt{c_q/V_0}.
\]
The two dipole modes share the same exact resonance branch $\omega_d(s)$ and are linearly independent.
Each pole is simple in its symmetry sector.
\end{corollary}
\begin{proof}
The reflections $S(x_1,x_2,x_3)=(x_2,x_1,x_3)$ and $T_*(x_1,x_2,x_3)=(-x_2,-x_1,x_3)$ generate a four-element group.
The four vectors in the table have respective characters $(+,+)$, $(+,-)$, $(-,+)$, and $(-,-)$ under $(S,T_*)$, each with multiplicity one on the componentwise constants.
Degree zero contains only $(+,+)$, while degree one is spanned by $x_1+x_2$, $x_1-x_2$, and $x_3$, with characters $(+,-)$, $(-,+)$, and $(+,+)$.
Thus, the dipole sectors have no degree-zero channel, and the quadrupole sector has neither degree-zero nor degree-one channels.

Since $r<R/\sqrt2$, neither of the planes $x_1\pm x_2=0$ intersects a closed ball.
Each polynomial in the table thus has the sign of the corresponding component potential on each ball.
For the quadrupole, this follows from the factorization $x_1^2-x_2^2=(x_1+x_2)(x_1-x_2)$.
Lemma~\ref{p1:hopf} gives a nonzero moment at the first allowed degree, so Theorem~\ref{p1:resonance} applies in each sector.
The ordering of the limiting frequencies follows from Lemma~\ref{loc:ordering}.
A rotation through $\pi/2$ interchanges the two dipole sectors and commutes with the exact boundary operators.
By uniqueness of the resonance branch in each sector, the two dipole frequencies coincide for all sufficiently small $s>0$.
\end{proof}

For the array problem, we consider incident frequencies $\omega_h\to\omega_0:=\omega_{q,0}$.
We shall see in Section~\ref{eff:physical-section} that at fixed nonexceptional detuning the monopole and quadrupole responses contribute at leading order, while the sum of the dipole fields tends to zero.

Set
\[
T=\operatorname{diag}(1,-1,0),\qquad \Q=T:D^2=\partial_1^2-\partial_2^2,\qquad H(y)=y_1^2-y_2^2,
\]
\begin{equation}\label{loc:beta}
\beta=\frac14\int_{\partial D}H\rho_{b_q}\,\dd S>0, \qquad \frac12\int_{\partial D}y\otimes y\,\rho_{b_q}\,\dd S=\beta T, \qquad \omega_0=\mu v_b\sqrt{c_q/V_0}.
\end{equation}
In the notation of Definition~\ref{p1:multipole-capacitance},
\begin{equation}\label{loc:cap-beta}
\mathsf C_D^{(0)}b_q=0,\qquad \mathsf C_D^{(1)}b_q=0,\qquad \beta=\frac14(\mathsf C_D^{(2)}b_q)(H) =\frac14\sum_{j=1}^4C^{(2)}_{H,j}(b_q)_j.
\end{equation}
By Lemma~\ref{p1:hopf}, $\rho_{b_q}$ and $H$ have the same strict sign on each component of $\partial D$, whence $\beta>0$.
Thus, $c_q$ determines the limiting frequency $\omega_0$, while the moment $\beta$ enters both the pole residue and the radiative decay rate.

We now use the full symmetry group of the square cluster.
For each symmetry $g$, define $\chi(g)\in\{+1,-1\}$ by $H(gy)=\chi(g)H(y)$.
Let $\Pi_\chi$ denote the projection onto the quadrupole symmetry sector, consisting of boundary functions $f$ satisfying $f(gy)=\chi(g)f(y)$, and set $\Pi_{\rm nr}=I-\Pi_\chi$.
The lowest spherical harmonic degree in this sector is two.
Since $H(-y)=H(y)$, every density in this sector is even under inversion and all its Cartesian moments of odd total degree vanish.

\subsection{The isolated resonance and the polarizabilities}
By Lemma~\ref{loc:ordering}, only the quadrupole sector contributes a pole near $\omega_0$.
We isolate this pole in the inverse of $L_s$ and estimate the inverse on the remaining symmetry sectors.

For sufficiently small $s>0$, we interpret $L_s^{-1}\Pi_{\rm nr}$ at $\omega_q(s)$ by analytic continuation of the inverse on the complementary sectors.
The spectral separation \eqref{loc:gap}, the continuity of $\mathcal B_s$, and \eqref{p1:inverse} give, in a fixed small complex neighborhood of $\omega_0$,
\begin{equation}\label{loc:nonres}
\|L_s^{-1}\Pi_{\rm nr}\|_{Y\to X}\le Cs^{-2}.
\end{equation}
Indeed, on the complementary space of componentwise constants, the eigenvalues of $\mathcal B_s$ remain bounded away from zero.
The factor $s^{-2}$ comes from the normalization of $\mathcal B_s$, while $A_s^{-1}$ remains uniformly bounded.
Define
\[
f_q=\mathcal E_s b_q=eb_q+O_X(s^2),\qquad F(s,\omega)=b_q^T\mathcal B_s b_q.
\]
Then $Q_YL_sf_q=0$, $P_Xf_q=eb_q$, and
\[
F(0,\omega)=4\mu^2c_q-\omega^2N/v_b^2, \qquad F_\omega(0,\omega_0)=-2\omega_0N/v_b^2.
\]
Theorem~\ref{p1:resonance} gives the branch $\omega_q(s)$ and the factorization
\begin{equation}\label{loc:F}
F(s,\omega)=(\omega-\omega_q(s))d(s,\omega), \qquad 0<c\le |d(s,\omega)|\le C.
\end{equation}
For $g$ in the quadrupole sector and $\omega\ne\omega_q(s)$, the inverse formula \eqref{p1:inverse} reduces to
\begin{equation}\label{loc:inverse}
L_s^{-1}g=A_s^{-1}Q_Yg+ \frac{f_q\,b_q^T\mathcal R_sg}{s^2F(s,\omega)}.
\end{equation}
Thus, $\|L_s^{-1}\Pi_\chi\|_{Y\to X}\le C(1+s^{-2}\Delta_s^{-1})$, where $\Delta_s=|\omega-\omega_q(s)|$.
This estimate includes the nonconstant part of the boundary trace.

Substituting the moment identity \eqref{loc:beta} into \eqref{p1:Am} and \eqref{p1:gamma} gives
\begin{equation}\label{loc:radiation}
A_2(\theta)=-\frac{\beta}{4\pi}\theta^TT\theta, \qquad \gamma_2=\mu^6\gamma_2^{\rm ref}=\frac{\mu^2v_b^2\beta^2\omega_0^4}{30\pi v^5N}>0,
\end{equation}
where we have used $\int_{\mathbb S^2}(\theta^TT\theta)^2\dd\theta=16\pi/15$.
In particular,
\begin{equation}\label{loc:pole}
\omega_q(s)=\omega_0+\omega_2s^2+\omega_4s^4-i\gamma_2s^5+O(s^6), \qquad \omega_2,\omega_4\in\R.
\end{equation}
The coefficients $\omega_2$ and $\omega_4$ are computed in Appendix~\ref{app:isolated-expansion}.

\noindent\textit{Monopole and quadrupole polarizabilities.}
We define the monopole and quadrupole polarizabilities in terms of the exact source density of a single cluster.
By evaluating the response to two regular spherical waves, we determine the leading monopole coefficient and the residue of the quadrupole polarizability at $\omega_q(s)$.

Let $W$ solve $(\Delta+k^2)W=0$ in $B(z,R_0s)$, where $R_0>R+r$ is fixed and $k=\omega/v$.
Write $w(y)=W(z+sy)$ and denote its restriction to $\partial D$ by the same symbol.
The total trace $f$ for the cluster $z+sD$ satisfies
\begin{equation}\label{loc:forcing}
L_sf=\mu^2s^2\{\partial_{\nu_y}w-T_{\rm ext}(sk)w\} =\mu^2s^2S_{sk}^{-1}w.
\end{equation}
The second equality is \eqref{p1:jump} applied to the regular incident field.
The source density on the reference boundary and the scattered field are given by
\begin{equation}\label{loc:source}
m_s[W]=sS_{sk}^{-1}(f-w),\qquad w_s^{\scat}(x)=\langle m_s[W](y),G_k(x-z-sy)\rangle.
\end{equation}
The field has trace $f-w$ and is outgoing, so this representation is exact.
If $\varphi$ is a physical surface density, then $m_s(y)=s^2\varphi(z+sy)$.
Set $m_s^\chi=\Pi_\chi m_s$ and $m_s^{\rm nr}=\Pi_{\rm nr}m_s$.
Applying \eqref{loc:nonres} and \eqref{loc:inverse} to \eqref{loc:forcing} and using \eqref{loc:source}, we obtain
\begin{equation}\label{loc:source-map}
\|m_s^{\rm nr}[W]\|_Y\le Cs\|\Pi_{\rm nr}w\|_X, \qquad \|m_s^\chi[W]\|_Y\le Cs\Delta_s^{-1}\|\Pi_\chi w\|_X
\end{equation}
for $0<\Delta_s\le\Delta_0$, with a fixed sufficiently small $\Delta_0$.

Define the exact moments
\begin{equation}\label{loc:moments}
q_s=\langle m_s,1\rangle,\qquad d_s=-s\langle m_s,y\rangle,\qquad p_s=\frac{s^2}{4}\langle m_s,H\rangle.
\end{equation}
If $m_s$ has quadrupole symmetry, its monopole and dipole moments vanish ($q_s=0$ and $d_s=0$), and its second moment satisfies $s^2\langle m_s,y\otimes y\rangle=2p_sT$.
Indeed, reflections in the coordinate planes eliminate the off-diagonal entries.
Interchanging the first two coordinates reverses the sign of the density, so the first two diagonal entries are opposite, and the third is zero.
Pairing with $H$ fixes the remaining coefficient.

For a general source, the second-order term in the Taylor expansion of \eqref{loc:source} about $z$ is $\tfrac{s^2}{2}\langle m_s,y\otimes y\rangle:D^2G_k(x-z)$.
We retain its quadrupole component $p_s\Q G_k(x-z)$ together with the monopole and dipole terms.
The other second moments enter the remainder estimate \eqref{loc:source-remainders} for the complementary density.

For the response coefficients, we take the cluster center as the origin and use the regular spherical waves
\[
\Psi_0^k(x)=j_0(k|x|),\qquad \Psi_2^k(x)=\frac{15}{4k^2}j_2(k|x|)\frac{H(x)}{|x|^2}, \qquad \Psi_0^k(0)=\Q\Psi_2^k(0)=1,
\]
with regular values at the origin, and set
\begin{equation}\label{loc:calibration}
\alpha_0(s,\omega)=q_s[\Psi_0^k],\qquad \alpha_2(s,\omega)=p_s[\Psi_2^k].
\end{equation}
In particular, $\alpha_2$ measures the Cartesian quadrupole moment of the exact source, which in general differs from the degree-two spherical radiation coefficient.
For a polarizability tensor that includes quadrupole couplings of individual acoustic scatterers, see Yu and Shi~\cite{YuShi}.

\begin{proposition}[Polarizabilities]\label{loc:polarizability}
Uniformly for sufficiently small $s>0$ and $\omega$ in a fixed neighborhood of $\omega_0$ with $\omega\ne\omega_q(s)$,
\begin{align}
\alpha_0(s,\omega)&=s\frac{4c_et_\omega}{c_e-t_\omega}+O(s^2), &t_\omega&=\frac{\omega^2V_0}{\mu^2v_b^2},\label{loc:alpha0}\\
\alpha_2(s,\omega)&=s^5\left\{ \frac{r(s)}{\omega-\omega_q(s)}+b_{\rm reg}(s,\omega)\right\}, &r(s)&=r_0+O(s^2),\label{loc:alpha2}\\
r_0&=-\frac{\mu^2v_b^2\beta^2}{2\omega_0N}<0.&&\notag
\end{align}
Here, $b_{\rm reg}$ is analytic and bounded.
In a possibly smaller fixed neighborhood of $\omega_0$, we have
\begin{equation}\label{loc:alpha-bounds}
c\frac{s^5}{\Delta_s}\le |\alpha_2|\le C\frac{s^5}{\Delta_s}.
\end{equation}
\end{proposition}
\begin{proof}
For the monopole incident wave, $\Psi_0^k(sy)=1+O(s^2)$ on the reference boundary.
Projecting \eqref{loc:forcing} onto the constant mode and using $\mathcal B_0\mathbf1=\mu^2(c_e-t_\omega)\mathbf1$, we obtain the leading total trace $c_e/(c_e-t_\omega)$.
Subtracting the incident trace in \eqref{loc:source} and using $\langle S_0^{-1}\mathbf1,\mathbf1\rangle=4c_e$ gives \eqref{loc:alpha0}.

For the quadrupole response, write $\Psi_2^k(sy)=s^2w_2(s,\omega;y)$, where $w_2(0,\omega)=H/4$.
Let $\mathscr J_s=S_{sk}^{-1}$ and $\ell_H(m)=\langle m,H\rangle/4$.
Substituting \eqref{loc:inverse} into \eqref{loc:source} yields
\[
\frac{\alpha_2}{s^5} =\frac{a_s^{\rm src}h_s^{\rm rec}}{F(s,\omega)}+b_{{\rm reg},0}(s,\omega), \quad a_s^{\rm src}=\ell_H(\mathscr J_sf_q),\quad h_s^{\rm rec}=\mu^2 b_q^T\mathcal R_s\mathscr J_sw_2,
\]
\[
b_{{\rm reg},0}=\ell_H\bigl(\mathscr J_s[\mu^2s^2A_s^{-1}Q_Y\mathscr J_sw_2-w_2]\bigr).
\]
Static reciprocity gives $a_0^{\rm src}=\beta$ and $h_0^{\rm rec}=\mu^2\beta$.
We now separate the pole at $\omega_q(s)$ using the factorization \eqref{loc:F}.
The linear single-layer coefficient annihilates the quadrupole sector by \eqref{p1:Slayer}.
Thus, the two numerator factors at the pole differ from their static values by $O(s^2)$, and $F_\omega(s,\omega_q(s))=F_\omega(0,\omega_0)+O(s^2)$.
Taking the residue and using $F_\omega(0,\omega_0)=-2\omega_0N/v_b^2$, we obtain $r(s)=r_0+O(s^2)$ as in \eqref{loc:alpha2}.
Since $r_0\ne0$, the numerator $r(s)+b_{\rm reg}(s,\omega)(\omega-\omega_q(s))$ stays bounded away from zero in a smaller neighborhood of $\omega_0$.
This proves \eqref{loc:alpha-bounds}.
\end{proof}

At $\omega=\omega_0$, we have $t_{\omega_0}=c_q$, so we set
\begin{equation}\label{loc:a0}
a_0=\frac{4c_ec_q}{c_e-c_q}<0.
\end{equation}
By \eqref{loc:alpha0}, $\alpha_0(s,\omega_0)/s\to a_0$.

\subsection{Uniform source and receiver estimates}
In the array, the local incident field $W$ at each cluster is the sum of the prescribed incident wave and the fields scattered by all the other clusters.
We approximate the monopole and quadrupole moments by $\alpha_0 W(z)$ and $\alpha_2\Q W(z)$, respectively.
The following estimates control the errors in these approximations and the moments of the complementary density.

We omit the subscript $s$ from $q_s,d_s,p_s,m_s$ and evaluate $\alpha_0,\alpha_2$ at $(s,\omega)$.
We write $d^{\rm nr}$ for the dipole moment of $m^{\rm nr}$ as in \eqref{loc:moments}.
By inversion symmetry, $m^\chi$ has zero dipole moment, so $d=d^{\rm nr}$.
For derivative tensors $D^jW$, we use the Euclidean component norm.

\begin{lemma}\label{loc:local}
Put $U=W(z)$ and $H_j=\sup_{B(z,R_0s)}|D^jW|$.
Then
\begin{align}
|q-\alpha_0U|&\le Cs^3(H_2+|U|),\label{loc:local0}\\
\|m^{\rm nr}\|_Y&\le Cs(|U|+sH_1+s^2H_2), \qquad |d^{\rm nr}|\le C(s^3H_1+s^4H_2),\label{loc:localnr}\\
|\alpha_2^{-1}p-\Q W(z)|&\le Cs^2(H_4+H_2),\label{loc:local2}\\
\|m^\chi\|_Y&\le C\{s^{-2}|p|+|\alpha_2|(H_4+H_2)\}.\label{loc:localdensity}
\end{align}
All constants depend only on the fixed geometry, the material parameters, and the chosen frequency neighborhood.
\end{lemma}
\begin{proof}
Since $C^1(\partial D)$ embeds continuously into $X$, Taylor expansion gives $\|w\|_X\le C(|U|+sH_1+s^2H_2)$.
The first bound in \eqref{loc:source-map} therefore yields the estimate on $m^{\rm nr}$ in \eqref{loc:localnr}.
Only the odd part of $w$ contributes to the dipole moment.
Its $X$ norm is bounded by $C(sH_1+s^2H_2)$, which gives the estimate on $d^{\rm nr}$ by \eqref{loc:moments}.

To estimate the monopole moment, let $w_{\rm even}(y)=(w(y)+w(-y))/2$.
Both the odd part of the source and its quadrupole component have zero total charge.
Since $\|w_{\rm even}-U\Psi_0^k(s\cdot)\|_X\le Cs^2(H_2+|U|)$, applying \eqref{loc:source-map} to the nonresonant projection of this difference gives \eqref{loc:local0}.

For the quadrupole moment, set $E_2=\Q W(z)$.
Projecting the Taylor polynomial of $w$ of degree three onto the $\chi$ sector leaves only $s^2E_2H/4$.
It follows that
\[
\|\Pi_\chi w-E_2\Psi_2^k(s\cdot)\|_X\le Cs^4(H_4+H_2).
\]
The same bound holds for one derivative in the reference coordinates, since differentiation contributes a factor $s$ and the Taylor remainder involves at most four physical derivatives of $W$.
By \eqref{loc:source-map}, the corresponding source has norm at most $Cs^5\Delta_s^{-1}(H_4+H_2)$ in $Y$.
Its quadrupole moment is therefore bounded by $Cs^7\Delta_s^{-1}(H_4+H_2)$.
Dividing by $|\alpha_2|$ and using \eqref{loc:alpha-bounds} yields \eqref{loc:local2}.
Finally, $\|m_s[\Psi_2^k]\|_Y\le Cs^3\Delta_s^{-1}\le C|\alpha_2|s^{-2}$.
Combining this estimate for the response to $E_2\Psi_2^k$ with the remainder bound and \eqref{loc:local2} gives \eqref{loc:localdensity}.
\end{proof}

Let $w^\chi$ and $w^{\rm nr}$ be the outgoing potentials in \eqref{loc:source} with source densities $m^\chi$ and $m^{\rm nr}$, respectively.
For $\varrho=|x-z|\ge2R_0s$ in a fixed bounded region, Taylor's theorem also gives, for every fixed $j\ge0$,
\begin{align}
|D^j(w^\chi-p\Q G_k)(x)|&\le C_js^4\varrho^{-5-j}\|m^\chi\|_Y, \label{loc:source-remainders}\\
|D^j(w^{\rm nr}-qG_k-d\cdot\nabla G_k)(x)|&\le C_js^2\varrho^{-3-j}\|m^{\rm nr}\|_Y.\notag
\end{align}
Here, all kernels are centered at $z$.
The cubic term in the expansion of $w^\chi$ vanishes by inversion symmetry.
To bound the pairings in \eqref{loc:source}, it suffices to estimate the $C^1(\partial D)$ norm of each kernel remainder, which controls its $X$ norm.
A tangential derivative in the reference variables either differentiates the polynomial factor or contributes a factor $sD_x$.
The same argument applies to every fixed angular derivative of the far-field kernel.

\subsection{The finite array and the point interaction system}
\label{arr:point-model}
We now retain the monopole and quadrupole contributions of each cluster and use Lemma~\ref{loc:local} to formulate a discrete scattering problem.
We justify this approximation for the transmission problem in Section~\ref{eff:physical-section}.

Let $\Omega\subset\R^3$ be a bounded Lipschitz domain with connected exterior.
We retain the cells whose closures are contained in $\Omega$ and write
\begin{equation}\label{lat:cells}
C_i^h=h(i+[-1/2,1/2)^3),\qquad I_h=\{i\in\Z^3:\overline{C_i^h}\subset\Omega\},\qquad \Omega_h=\bigcup_{i\in I_h}C_i^h.
\end{equation}
In each retained cell we place a cluster $hi+sD$ with the orientation in Figure~\ref{fig:geometry-notation}.
We take $s=\Lambda h^3$ and $\delta_s=\mu^2s^2$, where $\Lambda,\mu>0$ are fixed.
Let $\omega_h\to\omega_0$ be real incident frequencies and write $k_h=\omega_h/v$ and $k=k_0=\omega_0/v$.
In what follows, $\alpha_0$ and $\alpha_2$ are evaluated at $(s,\omega_h)$.

Let $\vm_h$ and $t_h$ denote the monopole and quadrupole densities, normalized by $q_i=h^3\vm_i$ and $p_i=h^3t_i$.
We use $\vm$ for the monopole density to distinguish it from the background sound speed $v$.
The field at $hi$ due to a point source at $hj$, $j\ne i$, is $q_jG_{k_h}(hi-hj)+p_j\Q G_{k_h}(hi-hj)$.
Evaluating this field and its derivative $\Q$ at the receiving site leads to the discrete operators
\begin{align}
(S_h t)_i&=h^3\sum_{j\ne i}G_{k_h}(hi-hj)t_j,\notag\\
(H_h t)_i&=h^3\sum_{j\ne i}\Q G_{k_h}(hi-hj)t_j,\label{lat:discreteblocks}\\
(K_{k_h,h}t)_i&=h^3\sum_{j\ne i}\Q^2G_{k_h}(hi-hj)t_j, \qquad V_h=K_{k_h,h}-K_{0,h}.\notag
\end{align}
Here the sums run over $j\in I_h$ with $j\ne i$, and $K_{0,h}$ is obtained by setting the wavenumber to zero.

For an incident field $U_h^{\inc}$, set $f_h=(f_{0,h},f_{2,h})$, where
\[
f_{0,h}=(U_h^{\inc}(hi))_{i\in I_h},\qquad f_{2,h}=(\Q U_h^{\inc}(hi))_{i\in I_h}.
\]
At each site we approximate the moments by $\alpha_0$ times the exciting field and $\alpha_2$ times its $\Q$ derivative, respectively.
This gives the point interaction system
\begin{equation}\label{eff:pointmatrix}
\mathbb B_h\binom{\vm_h}{t_h}=\binom{f_{0,h}}{f_{2,h}},\qquad
\mathbb B_h=\begin{pmatrix}
(h^3/\alpha_0)I-S_h&-H_h\\
-H_h&(h^3/\alpha_2)I-K_{k_h,h}
\end{pmatrix}.
\end{equation}
When $\mathbb B_h$ is invertible, we denote the solution by $(\vm_h^{\pt},t_h^{\pt})=\mathbb B_h^{-1}f_h$.
In Section~\ref{arr:calibration-section}, we use the same normalization for the moments of the finite clusters and denote the corresponding densities by $(\vm_h^{\fin},t_h^{\fin})$.

The most singular interaction is the static part of $K_{k_h,h}$.
Since $K(x)=\Q^2G_0(x)$ is homogeneous of degree $-5$ away from zero, we have
\[
(K_{0,h}t)_i=h^{-2}\sum_{\substack{j\in I_h\\j\ne i}}K(i-j)t_j.
\]
Let $\lambda=\sum_{n\in\Z^3\setminus\{0\}}K(n)$ and set
\begin{equation}\label{lat:B0h}
B_{0,h}=\lambda h^{-2}I-K_{0,h},\qquad
a_h=\frac{\alpha_0}{h^3},\qquad D_h=a_h^{-1}I-S_h,\qquad
\tau_h=\frac{h^3}{\alpha_2}-\lambda h^{-2}.
\end{equation}
The quadrupole block then takes the form
\begin{equation}\label{arr:decomposition}
\frac{h^3}{\alpha_2}I-K_{k_h,h}
=\underbrace{\bigl(\lambda h^{-2}I-K_{0,h}\bigr)}_{B_{0,h}}
+\tau_h I-\underbrace{\bigl(K_{k_h,h}-K_{0,h}\bigr)}_{V_h}.
\end{equation}
We first study $B_{0,h}$ and the effect of truncating the lattice to $\Omega$.
We then include $V_h$ and the coupling to the monopoles.
Section~\ref{arr:calibration-section} determines the real frequency $\omega_h$ for a prescribed real part of the complex detuning $\tau_h$.

\section{Static quadrupole interactions and the boundary limit}
\label{lat:static}
In this section, we study the static operator $B_{0,h}$ in \eqref{arr:decomposition}.
We derive the expansion of the lattice symbol at the origin (Theorem~\ref{lat:low}) and establish a coercivity estimate on the entire Brillouin zone (Theorem~\ref{lat:band}).
The expansion determines the lattice coefficients in the effective equations, while the coercivity estimate yields the boundary condition on the quadrupole density in Section~\ref{lat:finite}.

\subsection{The low-frequency expansion of the lattice symbol}
Recall that $T=\op{diag}(1,-1,0)$ and $\Q=T:D^2$, and write $q(\xi)=\xi^TT\xi$.
We use the Fourier transform $\widehat f(\xi)=\int_{\R^3}e^{-ix\cdot\xi}f(x)\dd x$.
For $x\ne0$, differentiating the static Green function gives
\begin{equation}\label{lat:kernel}
K(x)=\Q^2G_0(x) =\frac{105(\widehat x_1^2-\widehat x_2^2)^2 -60(\widehat x_1^2+\widehat x_2^2)+12}{4\pi|x|^5}, \qquad \widehat x=x/|x|.
\end{equation}
The lattice symbol is given by
\begin{equation}\label{lat:symbol}
\sigma(\theta)=\sum_{n\in\Z^3\setminus\{0\}}K(n)e^{-in\cdot\theta}, \qquad \lambda=\sigma(0).
\end{equation}
The series in \eqref{lat:symbol} converges absolutely.
On the full lattice, convolution with $h^{-2}K(n)$, $n\ne0$, has Fourier multiplier $h^{-2}\sigma(h\xi)$ at the spatial frequency $\xi$.
The finite operator $K_{0,h}$ acts by extending the array by zero, applying this convolution and restricting the result to $I_h$.

To identify the term of order one in $h^{-2}\sigma(h\xi)$, we expand $\sigma$ to second order at the origin.
The lattice sums of the second moments of $K$ are only conditionally convergent.
We therefore compute their spherical sums and recover the remaining contribution from the Fourier transform of the spherical finite part of $K$.

For this purpose, we introduce the homogeneous polynomial
\begin{equation}\label{lat:harmonic4}
\mathsf H_4(x)=q(x)^2-\frac47|x|^2x^TT^2x+\frac4{35}|x|^4.
\end{equation}
A direct computation gives $\Delta\mathsf H_4=0$ and $K(x)=105\mathsf H_4(x)/(4\pi|x|^9)$.
Consequently, the restriction of $K$ to $\Sph$ is orthogonal to every polynomial of degree at most three.
For $\varphi\in C_c^\infty(\R^3)$, we can thus define
\[
\langle\fp K,\varphi\rangle =\lim_{\varepsilon\downarrow0}\int_{|x|>\varepsilon}K(x)\varphi(x)\dd x.
\]
Indeed, let $P_2$ be the Taylor polynomial of $\varphi$ of degree two at the origin and let $\chi$ be a smooth radial cutoff equal to one near the origin.
By orthogonality, replacing $\varphi$ by $\varphi-\chi P_2$ leaves the integral unchanged and makes it absolutely convergent.
We shall see that the spherical finite part $\fp K$ and the distributional derivative $\Q^2G_0$ differ by a distribution supported at the origin.

\begin{theorem}[Lattice constants and low-frequency symbol]\label{lat:low}
The spherical limits
\[
\Slat_{ab}=\lim_{R\to\infty}\sum_{0<|n|\le R}n_an_bK(n)
\]
exist.
Define $M$ and $c_T$ by
\begin{equation}\label{lat:constants}
M=\frac12\Slat+\frac47T^2-\frac4{35}I, \qquad c_T=\frac{\op{tr}\Slat}{14}-\frac4{15}.
\end{equation}
Then, as $\theta\to0$,
\begin{equation}\label{lat:low-equation}
\sigma(\theta)=\lambda+\frac{q(\theta)^2}{|\theta|^2} -\theta^TM\theta+o(|\theta|^2).
\end{equation}
The remainder is uniform in direction.
By symmetry, $M=\op{diag}(M_{11},M_{11},M_{33})$.
\end{theorem}
\begin{proof}
We first prove the convergence of the spherical sums defining $\Slat$.
The function $x_ax_bK(x)$ is homogeneous of degree $-3$ and has zero mean on $\Sph$.
For $|n|\ge2$, its value at $n$ differs from its integral over $n+[-1/2,1/2)^3$ by $O(|n|^{-5})$, since the linear term in the Taylor expansion integrates to zero.
This error is summable over $\Z^3$.
Moreover, replacing the outer boundary of the union of cubes by the sphere of radius $R$ changes the integral by $O(R^{-1})$.
Since the integral over each spherical annulus vanishes, the spherical sums converge.
The same limit is obtained with a smooth radial cutoff.

Next, we compute the expansion of $\sigma$.
Let $\chi$ be a smooth compactly supported radial function equal to one near the origin.
Writing $\theta=\varepsilon e$ with $|e|=1$ and using the evenness of $K$, we obtain
\begin{align*}
\sigma(\theta)-\lambda ={}&-\frac12\sum_{n\ne0}K(n)(n\cdot\theta)^2\chi(\varepsilon n)\\
&+\sum_{n\ne0}K(n) \left[\cos(n\cdot\theta)-1+\frac12(n\cdot\theta)^2\chi(\varepsilon n)\right].
\end{align*}
By the convergence just proved, the first term is $-\theta^T\Slat\theta/2+o(\varepsilon^2)$.
By the homogeneity of $K$, the second term divided by $\varepsilon^2$ is a Riemann sum for
\begin{equation}\label{lat:finitepartintegral}
\int_{\R^3}K(x) \left[\cos(e\cdot x)-1+\tfrac12(e\cdot x)^2\chi(x)\right]\dd x.
\end{equation}
The integrand is $O(|x|^{-1})$ near the origin and $O(|x|^{-5})$ at infinity, uniformly in $e$.
The contributions to the Riemann sum from $|x|<\rho$ and $|x|>R$ are bounded by $C\rho^2$ and $CR^{-2}$, respectively.
On the intervening annulus the sums converge uniformly in $e$, and hence so do the full sums.

It remains to evaluate \eqref{lat:finitepartintegral}.
By the angular cancellation and evenness of $K$, this integral equals $\widehat{\fp K}(e)$.
For a homogeneous harmonic polynomial $H_\ell$ of degree $\ell$ in dimension three, we recall the Fourier transform formula (see also \cite{Stein})
\[
\widehat{\fp\{H_\ell(x)|x|^{-\nu}\}}(\xi) =i^{-\ell}2^{3+\ell-\nu}\pi^{3/2} \frac{\Gamma((3+2\ell-\nu)/2)}{\Gamma(\nu/2)} H_\ell(\xi)|\xi|^{\nu-3-2\ell}.
\]
This identity follows by applying $H_\ell(D_\xi)$ to the radial Fourier transform formula and using meromorphic continuation in $\nu$.
All the pairs $(\ell,\nu)=(4,9),(4,7),(2,5)$ used here and in Section~\ref{lat:outgoing} are regular.
For $(\ell,\nu)=(4,9)$, the coefficient is $4\pi/105$.
It follows that
\begin{equation}\label{lat:finitepart}
\widehat{\fp K}(\xi)=\frac{\mathsf H_4(\xi)}{|\xi|^2}, \qquad \widehat{\Q^2G_0}(\xi)=\frac{q(\xi)^2}{|\xi|^2}.
\end{equation}
In particular, \eqref{lat:finitepartintegral} equals $\mathsf H_4(e)$.
The vanishing of the angular integral of $K$ against every quadratic polynomial excludes a logarithmic term of order two.
Combining the two sums, we obtain $\sigma(\theta)-\lambda=\mathsf H_4(\theta)/|\theta|^2-\theta^T\Slat\theta/2+o(|\theta|^2)$, which gives \eqref{lat:low-equation} by \eqref{lat:harmonic4}.
Finally, invariance of $K$ under the coordinate reflections and the interchange of the first two coordinates yields the stated form of $M$.
\end{proof}

By \eqref{lat:finitepart}, the Fourier transform of $\fp K-\Q^2G_0$ is the quadratic polynomial $-\tfrac47\xi^\top T^2\xi+\tfrac4{35}|\xi|^2$.
In physical space, this difference is supported at the origin.
It accounts for the last two terms in the expression for $M$ in \eqref{lat:constants}.

\subsection{Global coercivity on the Brillouin zone}
We now show that $\sigma$ attains its maximum at the origin and estimate $\lambda-\sigma$ throughout the Brillouin zone.
Although the interaction coefficients $K(n)$ change sign, their partial Fourier sums on each lattice plane away from the origin are nonnegative.
This allows us to estimate the variation of $\sigma$ in each coordinate direction separately.

\begin{theorem}[Global lattice estimate]\label{lat:band}
Let $d(\theta)=\sum_{j=1}^3 4\sin^2(\theta_j/2)$.
There is $C<\infty$ such that
\begin{equation}\label{lat:bandineq}
c_*d(\theta)\le\lambda-\sigma(\theta)\le Cd(\theta), \qquad \theta\in[-\pi,\pi]^3,
\end{equation}
where
\[
c_*=\frac{9\pi^3}{2\sqrt{10}}e^{-\pi\sqrt{10}}>0.
\]
In particular, zero is the unique maximum of $\sigma$ modulo $2\pi\Z^3$ and $\lambda\ge6c_*>0$.
\end{theorem}
\begin{proof}
Fix $j\in\{1,2,3\}$ and take the Fourier transform in the two coordinates orthogonal to the $j$\textsuperscript{th} coordinate axis.
We denote the remaining coordinate by $r$, the dual variable in the plane by $\kappa$ and its length by $\rho=|\kappa|$.
The partial Fourier transform of $G_0$ is $e^{-\rho|r|}/(2\rho)$.
For $r\ne0$, differentiation gives
\begin{align}
\widehat K_1(r;\kappa_2,\kappa_3) &=\frac{(2\kappa_2^2+\kappa_3^2)^2}{2\rho}e^{-\rho|r|},\label{lat:partial}\\
\widehat K_2(r;\kappa_1,\kappa_3) &=\frac{(2\kappa_1^2+\kappa_3^2)^2}{2\rho}e^{-\rho|r|},\notag\\
\widehat K_3(r;\kappa_1,\kappa_2) &=\frac{(\kappa_1^2-\kappa_2^2)^2}{2\rho}e^{-\rho|r|}.\notag
\end{align}
Each expression extends continuously to zero at $\kappa=0$.
Since we only consider planes with $r\ne0$, distributions supported on $r=0$ do not contribute.
Let $e_j$ denote the $j$\textsuperscript{th} coordinate vector and identify $\Z^2$ with the lattice in the plane perpendicular to $e_j$.
Applying Poisson's summation formula on the plane $r=m$, $m\ge1$, we obtain
\begin{equation}\label{lat:plane}
A_j(m;\eta):= \sum_{n_\perp\in\Z^2}K(me_j+n_\perp)e^{-in_\perp\cdot\eta} =\sum_{\ell\in\Z^2}\widehat K_j(m;\eta+2\pi\ell)\ge0.
\end{equation}
Both series converge absolutely, and the normalization in \eqref{lat:plane} follows from our Fourier transform convention.
Writing $\theta_\perp$ for the two components of $\theta$ perpendicular to $e_j$ and pairing the planes $r=\pm m$, we obtain
\begin{equation}\label{lat:increment}
\sigma(\theta\text{ with }\theta_j=0)-\sigma(\theta) =2\sum_{m\ge1}A_j(m;\theta_\perp)(1-\cos(m\theta_j)).
\end{equation}

For the lower bound, it suffices to estimate $A_j(1;\eta)$ uniformly in $\eta\in[-\pi,\pi]^2$.
In the sum in \eqref{lat:plane}, choose $\kappa$ by replacing $\eta_1$ by $\eta_1+2\pi\op{sgn}(\eta_1)$ and leaving $\eta_2$ unchanged, with $\op{sgn}(0)=1$.
The first component of this translate has absolute value between $2\pi$ and $3\pi$, so $\rho\le\pi\sqrt{10}$.
In the third formula of \eqref{lat:partial}, the numerator is therefore at least $9\pi^4$.
In the first two formulas, the translated component carries the coefficient two, giving the lower bound $64\pi^4$ for the numerator.
Thus, $A_j(1;\eta)\ge c_*$ in all three cases.
Retaining only the term $m=1$ in \eqref{lat:increment} bounds the increment from below by $4c_*\sin^2(\theta_j/2)$.
Setting the three components of $\theta$ successively equal to zero and adding the increments proves the lower bound in \eqref{lat:bandineq}.

For the upper bound, we use $1-\cos(mt)\le m^2(1-\cos t)$.
Since each numerator in \eqref{lat:partial} is bounded by $4\rho^4$, summing over $m$ gives
\[
\sum_{m\ge1}m^2A_j(m;\eta) \le2\sum_{\ell\in\Z^2}g(|\eta+2\pi\ell|), \qquad g(\rho)=\rho^3\frac{e^{-\rho}(1+e^{-\rho})}{(1-e^{-\rho})^3}.
\]
The function $g$ tends to two at zero and decays exponentially at infinity.
Thus, the sum on the right is uniformly bounded in $\eta$, including at $\eta=0$, where the term with $\kappa=0$ in \eqref{lat:plane} vanishes.
Applying \eqref{lat:increment} successively in the three coordinate directions gives the upper bound in \eqref{lat:bandineq}.

Finally, the averages of $\sigma$ and $d$ over the Brillouin zone are zero and six, respectively.
Averaging the lower bound in \eqref{lat:bandineq} yields $\lambda\ge6c_*$.
\end{proof}

The expansion \eqref{lat:low-equation} and the lower bound in \eqref{lat:bandineq} yield the following estimate for the coefficient matrix in the effective equations.

\begin{corollary}[Pointwise coercivity of the coupled energy]
\label{lat:matrix-coercivity}
For the aligned square clusters on the cubic lattice, we have
\begin{equation}\label{lat:matrix-bound}
M-T^2\ge c_*I.
\end{equation}
\end{corollary}
\begin{proof}
We set $\theta=\varepsilon e_j$ in \eqref{lat:bandineq}, divide by $\varepsilon^2$, and let $\varepsilon\to0$.
Equation \eqref{lat:low-equation} gives $M_{11}-1\ge c_*$, $M_{22}-1\ge c_*$, and $M_{33}\ge c_*$.
Since $M$ is diagonal and $T^2=\op{diag}(1,1,0)$, these inequalities prove the claim.
\end{proof}

\subsection{Finite sections and the limiting boundary condition}
\label{lat:finite}
We now show that truncating the cubic lattice to a bounded sample imposes a zero boundary trace on the limiting quadrupole density.
The main observation is that the estimate in Theorem~\ref{lat:band} controls the differences across the boundary of the retained cells.
We use this estimate to establish the convergence of the corresponding resolvents in operator norm (Theorem~\ref{lat:boundary}).

For the cells in \eqref{lat:cells}, we equip $\ell_h^2=\ell_h^2(I_h)=\C^{I_h}$ with the inner product $\langle t,z\rangle_h=h^3\sum_{i\in I_h}t_i\overline{z_i}$ and the norm $\|t\|_h=\langle t,t\rangle_h^{1/2}=\|t\|_{\ell_h^2}$.
For pairs of arrays we use the corresponding product norm.
We extend each array by zero outside $I_h$ and denote by $E_h$ its piecewise constant interpolation on the cells $C_i^h$.
Then $E_h:\ell_h^2\to L^2(\Omega)$ is an isometry and its adjoint $P_h=E_h^*$ is the cell averaging operator.
The orthogonal projections $\Pi_h=E_hP_h$ converge strongly to the identity on $L^2(\Omega)$.
We denote the zero extension of a function $t$ from $\Omega$ to $\R^3$ by $\widetilde t$.

For the finite operator $B_{0,h}$ in \eqref{lat:B0h}, Theorem~\ref{lat:band} and the discrete Plancherel identity applied to the zero extension give
\begin{equation}\label{lat:discreteenergy}
c_*\sum_{j=1}^3h^3\sum_{i\in\Z^3} \left|\frac{t_{i+e_j}-t_i}{h}\right|^2 \le \langle B_{0,h}t,t\rangle_h \le C\sum_{j=1}^3h^3\sum_{i\in\Z^3} \left|\frac{t_{i+e_j}-t_i}{h}\right|^2.
\end{equation}
In particular, the sums in \eqref{lat:discreteenergy} include all pairs of nearest neighbors for which only one cell is retained.

To describe the limit of $B_{0,h}$, we introduce the symbol
\begin{equation}\label{lat:b}
b_{\rm lat}(\xi)=\xi^TM\xi-\frac{q(\xi)^2}{|\xi|^2},\qquad b_{\rm lat}(0)=0.
\end{equation}
Theorems~\ref{lat:low} and \ref{lat:band} imply $c_*|\xi|^2\le b_{\rm lat}(\xi)\le C|\xi|^2$.
The closed form
\begin{equation}\label{lat:form}
\mathfrak b[t]=\frac1{(2\pi)^3} \int_{\R^3}b_{\rm lat}(\xi)|\widehat{\widetilde t}(\xi)|^2\dd\xi, \qquad D(\mathfrak b)=H_0^1(\Omega)
\end{equation}
defines a positive self-adjoint operator $B_0$ on $L^2(\Omega)$.
By \eqref{lat:finitepart}, the action of $B_0$ in the sense of distributions in $\Omega$ is given by
\begin{equation}\label{lat:B0}
B_0t=-M:D^2t-\Q^2(G_0*\widetilde t).
\end{equation}
The boundary condition is specified by the form domain in \eqref{lat:form}.

\begin{theorem}[Finite-section convergence]\label{lat:boundary}
Under the identification by $E_h$ and $P_h$, the quadratic forms associated with $B_{0,h}$ converge to \eqref{lat:form} in the sense of Mosco \cite{Mosco}.
The interpolated resolvents are collectively compact, and
\begin{equation}\label{lat:normres}
\left\|E_h(B_{0,h}+1)^{-1}P_h-(B_0+1)^{-1}\right\|_{L^2(\Omega)\to L^2(\Omega)} \longrightarrow0,
\end{equation}
as $h\rightarrow 0$.
\end{theorem}
\begin{proof}
We first establish compactness for sequences $t_h$ of uniformly bounded discrete energy.
Let $\mathcal I_ht_h$ be the multilinear interpolant on $\R^3$ with nodal values $t_i$ at $hi$, where $t_i=0$ for $i\notin I_h$.
We take forward differences on the entire lattice and write
\[
\|\nabla_ht_h\|_{h,\Z^3}^2=h^3\sum_{i\in\Z^3}\sum_{j=1}^3\left|\frac{t_{i+e_j}-t_i}{h}\right|^2.
\]
By \eqref{lat:discreteenergy} and the discrete Poincar\'e inequality on a fixed box containing $\overline\Omega$, both $\|\nabla_ht_h\|_{h,\Z^3}$ and $\|t_h\|_h$ are uniformly bounded.
Extending $E_ht_h$ by zero to $\R^3$ and applying the interpolation estimates on each cell, we obtain
\[
\|\mathcal I_ht_h-E_ht_h\|_{L^2(\R^3)} \le Ch\|\nabla_ht_h\|_{h,\Z^3},\qquad \|\nabla\mathcal I_ht_h\|_{L^2(\R^3)} \le C\|\nabla_ht_h\|_{h,\Z^3}.
\]
Thus, $\mathcal I_ht_h$ is bounded in $H^1(\R^3)$ and is supported within distance $Ch$ of $\Omega$.
By compactness, a subsequence of $\mathcal I_ht_h$ converges weakly in $H^1(\R^3)$ and strongly in $L^2(\R^3)$.
Along this subsequence, $E_ht_h$ converges to the same limit in $L^2(\R^3)$.
This limit vanishes outside $\overline\Omega$ and hence restricts to an element of $H_0^1(\Omega)$, since $\Omega$ is Lipschitz.

We next prove the lower bound for a sequence with $E_ht_h\rightharpoonup t$ in $L^2(\Omega)$.
If the lower limit of the energies is finite, the compactness argument applied to a subsequence attaining it gives $t\in H_0^1(\Omega)$.
Under the discrete Fourier transform $\widehat t_h^{\rm d}(\xi)=h^3\sum_i t_i e^{-ihi\cdot\xi}$ on $[-\pi/h,\pi/h]^3$, the energy has multiplier
\[
b_h(\xi)=h^{-2}\{\lambda-\sigma(h\xi)\}\ge0.
\]
By \eqref{lat:low-equation}, $b_h$ converges uniformly to $b_{\rm lat}$ on each fixed ball.
Moreover, integration over the cells gives
\[
\widehat{E_ht_h}(\xi)= \prod_{j=1}^3\operatorname{sinc}(h\xi_j/2)\, \widehat t_h^{\rm d}(\xi), \qquad \operatorname{sinc}(r)=\frac{\sin r}{r}.
\]
The product of the sinc factors tends uniformly to one on every fixed ball.
Hence $\widehat t_h^{\rm d}$ converges weakly there to $\widehat{\widetilde t}$.
Applying weak lower semicontinuity on each ball and then letting its radius tend to infinity gives the Mosco lower bound.

To construct a recovery sequence for $t\in C_c^\infty(\Omega)$, we take $t_i=t(hi)$.
For sufficiently small $h$, every nonzero sample lies in a retained cell, and $E_ht_h\to t$ in $L^2(\Omega)$.
By Poisson's summation formula, $\widehat t_h^{\rm d}(\xi)-\widehat t(\xi)=\sum_{m\in\Z^3\setminus\{0\}}\widehat t(\xi+2\pi m/h)$.
The rapid decay of $\widehat t$ bounds this sum by $O_N(h^N)$ uniformly on the Brillouin zone for every $N>3$.
Since $b_h(\xi)\le C|\xi|^2$ by \eqref{lat:bandineq}, the translated terms tend to zero in the energy norm.
Dominated convergence for the remaining term gives convergence of the energies to $\mathfrak b[t]$.
By density and a diagonal argument, we obtain a recovery sequence for every $t\in H_0^1(\Omega)$.

The Mosco convergence just proved yields strong convergence of the interpolated resolvents by minimization of the corresponding coercive quadratic functionals.

To prove \eqref{lat:normres}, observe that the solutions of $(B_{0,h}+1)t_h=P_hf$ have uniformly bounded energy for $\|f\|_2\le1$.
It follows from the first part of the proof that the interpolated resolvents are collectively compact.
Given $f_h\rightharpoonup f$ in $L^2(\Omega)$, every subsequence of $E_h(B_{0,h}+1)^{-1}P_h f_h$ thus has a strongly convergent subsequence.
Testing against a fixed function and using self-adjointness and strong resolvent convergence, we identify its limit as $(B_0+1)^{-1}f$.
Since $(B_0+1)^{-1}$ is compact, $(B_0+1)^{-1}f_h$ converges strongly to the same limit.
This proves \eqref{lat:normres}.
\end{proof}

\section{Stability and convergence of the point interaction system}
\label{eff:section}
We now establish the stability of the point interaction system \eqref{eff:pointmatrix} for detunings outside a discrete exceptional set (Theorem~\ref{eff:stability}).
Eliminating the monopole density reduces the system to an equation for the quadrupole density.
The compactness of the static resolvent in Theorem~\ref{lat:boundary} allows us to prove norm convergence of the inverse Schur complements using only the strong convergence of the mixed and quadrupole interactions and their adjoints.

\subsection{The outgoing interaction operators}
\label{lat:outgoing}
We consider the operators $S_h$, $H_h$ and $V_h$ in \eqref{lat:discreteblocks} for $k_h\to k>0$.
Subtracting the static quadrupole interaction leaves a kernel with a singularity of order $|x|^{-3}$.
We show that omitting the source cell in the lattice sum gives rise to a local term in the limiting quadrupole equation and compute its coefficient in terms of \eqref{lat:constants}.

The limiting operators on $L^2(\Omega)$ are
\begin{equation}\label{lat:operators}
\begin{aligned}
S t&=(G_k*\widetilde t)|_\Omega,\\
H t&=(\Q G_k*\widetilde t)|_\Omega,\\
V t&=(\Q^2(G_k-G_0)*\widetilde t)|_\Omega+k^2c_Tt.
\end{aligned}
\end{equation}
The derivatives in this formula are distributional.

\noindent\textit{The Helmholtz contact term.}
To derive the term $k^2c_Tt$ in \eqref{lat:operators}, we compare the lattice sum for $V_h$ with the distributional derivative $\Q^2(G_k-G_0)$.
For $x\ne0$ near the origin, we have
\begin{equation}\label{lat:L}
\Q^2(G_k-G_0)(x)=k^2L(x)+O(|x|^{-1}), \qquad L(x)=\frac{4-12(\widehat x_1^2+\widehat x_2^2) +15(\widehat x_1^2-\widehat x_2^2)^2}{8\pi|x|^3}.
\end{equation}
Indeed, applying $\Q^2$ to the expansion
\[
G_k=G_0+\frac{ik}{4\pi}-\frac{k^2|x|}{8\pi} -\frac{ik^3|x|^2}{24\pi}+O(|x|^3)
\]
annihilates the constant and quadratic terms.
The distribution $\mathcal L=-\Q^2|x|/(8\pi)$ agrees with $L$ away from the origin and has Fourier transform $\widehat{\mathcal L}(\xi)=q(\xi)^2/|\xi|^4$.
For $\varphi\in C_c^\infty(\R^3)$, we define
\[
\langle\pv L,\varphi\rangle =\lim_{\varepsilon\downarrow0}\int_{|x|>\varepsilon}L(x)\varphi(x)\dd x.
\]
Since $L$ has zero spherical mean, subtracting $\chi(x)\varphi(0)$ from $\varphi(x)$ leaves the integral unchanged and makes it absolutely convergent.
Here, $\chi$ is a smooth compactly supported radial cutoff equal to one near zero.
We claim that
\begin{equation}\label{lat:contact}
\pv L=\mathcal L-\frac4{15}\delta_0.
\end{equation}
To verify this, we put $\mathsf H_2(x)=x^TT^2x-\frac23|x|^2$.
Then
\[
L(x)=\frac{15}{8\pi}\frac{\mathsf H_4(x)}{|x|^7} -\frac3{7\pi}\frac{\mathsf H_2(x)}{|x|^5}.
\]
Both angular factors have zero mean.
Applying the harmonic Fourier formula used in \eqref{lat:finitepart} gives
\[
\widehat{\pv L}(\xi) =\frac{\mathsf H_4(\xi)}{|\xi|^4} +\frac47\frac{\mathsf H_2(\xi)}{|\xi|^2} =\frac{q(\xi)^2}{|\xi|^4}-\frac4{15},
\]
which proves \eqref{lat:contact}.

We next compute the contribution of the lattice sum.
As in the proof of Theorem~\ref{lat:low}, comparison with the integrals over the centered cells gives the existence of $\ell_T=\lim_{R\to\infty}\sum_{0<|n|\le R}L(n)$.
By \eqref{lat:kernel} and \eqref{lat:L},
\[
L(x)-\frac{|x|^2K(x)}{14} =-\frac3{7\pi}\frac{\mathsf H_2(x)}{|x|^5}.
\]
By cubic symmetry the sum of the right-hand side over each spherical shell of lattice points vanishes.
It follows that $\ell_T=\op{tr}\Slat/14$.

For $\varphi\in C_c^\infty(\R^3)$, consider the sum $h^3\sum_{n\ne0}L(hn)\varphi(x-hn)$.
Subtracting $\chi(hn)\varphi(x)$ from $\varphi(x-hn)$ gives a Riemann sum with an integrable singularity of order $|hn|^{-2}$ at the origin.
This sum converges to $((\pv L)*\varphi)(x)$.
By homogeneity and radial summation, the subtracted term converges to $\ell_T\varphi(x)$.
Combining these limits with \eqref{lat:contact}, we obtain $(\pv L)*\varphi+\ell_T\varphi=\mathcal L*\varphi+c_T\varphi$.

For the mixed interaction, the leading kernel $\Q G_0(x)=3q(x)/(4\pi|x|^5)$ changes sign under interchange of the first two coordinates.
Its spherical lattice sums therefore vanish.
Since $\op{tr}T=0$, the distribution $\Q G_0$ has no delta term.
Consequently there is no local correction to $H$.

The preceding calculation identifies the limiting operators on smooth test functions.
To extend the convergence to $L^2(\Omega)$, we compare the sampled kernels with the cell averages of their distributional extensions.

\begin{lemma}[Convergence of the outgoing interaction operators]\label{lat:blocks}
The operators $S,H,V$ are bounded on $L^2(\Omega)$, and $S$ is compact.
As $h\to0$,
\[
E_hS_hP_h\longrightarrow S \quad\hbox{in operator norm}.
\]
The operators $E_hH_hP_h$ and $E_hV_hP_h$ are uniformly bounded and converge strongly to $H$ and $V$, respectively, and their adjoints converge strongly to $H^*$ and $V^*$.
The bounds are uniform on compact frequency intervals, and the convergence holds for every sequence $k_h\to k>0$.
\end{lemma}
\begin{proof}
For the monopole interaction, we first restrict the kernels to $|x-y|\ge\varepsilon$.
On this set, cell quadrature gives convergence in operator norm.
The contributions from $|x-y|<\varepsilon$ have operator norms bounded by $C\varepsilon^2$ by Schur's test, uniformly for small $h$.
Letting $\varepsilon\to0$ proves norm convergence.
The kernel of $S$ belongs to $L^2(\Omega\times\Omega)$, so $S$ is compact.

We next treat the homogeneous kernels of degree $-3$ in the mixed and quadrupole interactions.
Let $\mathcal T$ denote convolution on $\R^3$ with either $\Q G_0$ or $\mathcal L$.
The corresponding Fourier multipliers are $-q(\xi)/|\xi|^2$ and $q(\xi)^2/|\xi|^4$, respectively, so $\mathcal T$ is bounded on $L^2(\R^3)$ in both cases.
Write $\mathcal K(x)$ for its kernel at $x\ne0$.
With $C_n=n+[-1/2,1/2)^3$, we define
\[
A_n=\langle\mathcal T\mathbf1_{C_0},\mathbf1_{C_n}\rangle, \qquad
Q_n=\begin{cases}\mathcal K(n),&n\ne0,\\0,&n=0,\end{cases}
\qquad D_n=Q_n-A_n.
\]
The $L^2$ pairing defines $A_n$ even when the closures of the cells intersect.
For large $|n|$, Taylor expansion about the centers of the two cells gives $D_n=O(|n|^{-5})$, since the linear terms integrate to zero.
In particular, $D\in\ell^1(\Z^3)$.
By homogeneity, the coefficients of the cell averages of $\mathcal T$ are $A_n$ at every mesh size.
Thus, the sampled operator differs from the compression of $\mathcal T$ to piecewise constant functions by discrete convolution with $D$, which gives the required uniform bound.

On the full lattice, the orthogonal projections onto piecewise constant functions converge strongly to the identity.
Consequently, the compressions of $\mathcal T$ converge strongly to $\mathcal T$.
For each fixed $n$, a shift by $n$ cells corresponds to translation by $hn$, which converges strongly to the identity as $h\to0$.
Since $D\in\ell^1(\Z^3)$, the discrete convolution therefore converges strongly to $(\sum_n D_n)I$.
The same argument applies to the adjoints.
By the calculation on smooth test functions, $\sum_n D_n$ equals zero for $\Q G_0$ and $c_T$ for $\mathcal L$.
These limits persist upon restriction to the retained cells, since $\Pi_h\to I$ strongly on $L^2(\Omega)$.

Finally, the kernels of the remainders $\Q(G_{k_h}-G_0)$ and $\Q^2(G_{k_h}-G_0)-k_h^2\mathcal L$ are $O(|x|^{-1})$ on $\Omega-\Omega$, uniformly for $k_h$ in a compact frequency interval.
The same diagonal cutoff argument as for $S_h$ gives norm convergence for both remainders.
Since the kernels are even, the adjoints have the conjugate kernels, which completes the proof.
\end{proof}

\subsection{The Schur complement and stability of the point system}
\label{eff:schur-section}
By \eqref{lat:B0h} and \eqref{arr:decomposition}, the matrix in \eqref{eff:pointmatrix} takes the form
\[
\mathbb B_h=\begin{pmatrix}
a_h^{-1}I-S_h&-H_h\\
-H_h&B_{0,h}+\tau_h I-V_h
\end{pmatrix}.
\]
In Theorem~\ref{eff:stability}, we allow $a_h$ and $\tau_h$ to vary independently in $\C$ and assume that
\[
k_h\longrightarrow k>0,\qquad a_h\longrightarrow a<0,\qquad \tau_h\longrightarrow\tau\in\C.
\]

For the physical array, the polarizabilities of a single cluster determine both coefficients through \eqref{lat:B0h}.
In Section~\ref{arr:calibration-section}, we choose real frequencies $\omega_h\to\omega_0$ so that
\begin{equation}\label{eff:calibration}
a_h\longrightarrow a=\Lambda a_0<0,\qquad \tau_h\longrightarrow\tau\in\R,
\end{equation}
where $a_0$ is given by \eqref{loc:a0} and $k=\omega_0/v$.

For data $(f_0,f_2)\in L^2(\Omega)\oplus L^2(\Omega)$, the limiting volume equations for $(\vm,t)\in L^2(\Omega)\oplus D(B_0)$ are
\begin{equation}\label{num:block}
D\vm-Ht=f_0,\qquad -H\vm+(B_0+\tau I-V)t=f_2, \qquad D=a^{-1}I-S.
\end{equation}
Here $D$ denotes the monopole block.
For an incident Helmholtz field $U^{\inc}$, the data are $f_0=U^{\inc}|_\Omega$ and $f_2=\Q U^{\inc}|_\Omega$.

\begin{lemma}[The monopole block is invertible]\label{eff:monopole}
For real $a\ne0$ and $k>0$, $D=a^{-1}I-S$ is invertible on $L^2(\Omega)$.
If $a_h\to a$ and $k_h\to k$, then $D_h$ is uniformly invertible for all sufficiently small $h$, and $E_hD_h^{-1}P_h$ and its adjoint converge strongly to $D^{-1}$ and $(D^{-1})^*$, respectively.
\end{lemma}
\begin{proof}
By Lemma~\ref{lat:blocks}, $S$ is compact, so it suffices to prove that $D$ is injective.
If $D\vm=0$, let $u=G_k*\widetilde \vm$.
Then $\vm=au$ in $\Omega$ and $(-\Delta-k^2)u=a\mathbf1_\Omega u$ globally.
Since $a$ is real, the outgoing flux identity and Rellich's lemma give $u=0$ outside $\Omega$.
Thus, $\mathbf1_\Omega u=u$ almost everywhere, and $u$ is a compactly supported solution of $(-\Delta-k^2-a)u=0$ in $\R^3$.
Taking the Fourier transform gives $u=0$ and hence $\vm=0$.

By Lemma~\ref{lat:blocks}, $I-a_hE_hS_hP_h$ converges in norm to $I-aS=aD$.
It follows that the inverses exist for small $h$ and converge in norm to $(aD)^{-1}$.
Since $E_hD_h^{-1}P_h=a_h(I-a_hE_hS_hP_h)^{-1}\Pi_h$ and $\Pi_h\to I$ strongly, the asserted bound and the strong convergence follow.
Taking adjoints in this factorization and using $\Pi_h^*=\Pi_h$ gives the corresponding strong convergence of the adjoints.
\end{proof}

Eliminating the monopole density in \eqref{eff:pointmatrix} gives $L_ht_h=\mathcal F_h$, where
\begin{equation}\label{eff:Schur}
L_h=B_{0,h}+\tau_h I-W_h,\qquad W_h=V_h+H_hD_h^{-1}H_h,\qquad
\mathcal F_h=f_{2,h}+H_hD_h^{-1}f_{0,h}.
\end{equation}
The corresponding Schur complement of \eqref{num:block} is
\begin{equation}\label{eff:Ltau}
L_\tau=B_0+\tau I-W,\qquad W=V+HD^{-1}H, \quad D(L_\tau)=D(B_0).
\end{equation}
Thus, \eqref{num:block} is equivalent to
\begin{equation}\label{num:Schur}
L_\tau t=g,\qquad g=f_2+HD^{-1}f_0,\qquad \vm=D^{-1}(f_0+Ht).
\end{equation}
The operator $W$ is bounded on $L^2(\Omega)$ and need not be self-adjoint.
By Lemmas~\ref{lat:blocks} and~\ref{eff:monopole}, the operators $E_hW_hP_h$ are uniformly bounded and converge strongly to $W$, and their adjoints converge strongly to $W^*$.

\begin{theorem}[Stability and convergence of the point interaction system]
\label{eff:stability}
Let $\mathcal E=\{\tau\in\C:0\in\operatorname{spec}(L_\tau)\} =-\operatorname{spec}(B_0-W)$.
Then $\mathcal E$ has no finite accumulation points.
If $k_h\to k>0$, $a_h\to a<0$ and $\tau_h\to\tau\notin\mathcal E$, then
\begin{equation}\label{eff:Schur-convergence}
\sup_{h\ll1}\|\mathbb B_h^{-1}\|<\infty,\qquad \left\|E_hL_h^{-1}P_h-L_\tau^{-1}\right\|_{L^2\to L^2}\to0.
\end{equation}
If the interpolated data converge strongly in $L^2(\Omega)\oplus L^2(\Omega)$, the interpolated solutions converge strongly in the same space to the solution of the limiting system.
The assertions hold uniformly on compact subsets of $\C\setminus\mathcal E$ whenever the coefficients converge uniformly there.
\end{theorem}
\begin{proof}
We first show that $\mathcal E$ is discrete.
Let $R=(B_0+1)^{-1}$ and $R_h=E_h(B_{0,h}+1)^{-1}P_h$.
Since $R$ is compact, $I+R\{(\tau-1)I-W\}$ is an analytic Fredholm family of index zero.
Its kernel lies in $D(B_0)$ and coincides with that of $L_\tau$.
For real $\tau>\|W\|$, the real part of the form of $L_\tau$ is coercive.
Hence $L_\tau$ is invertible for such $\tau$, and $B_0-W$ has compact resolvent.
The discreteness of $\mathcal E$ follows from the analytic Fredholm theorem.

By Theorem~\ref{lat:boundary}, $\|R_h-R\|\to0$.
We claim that
\[
\|R_h\widetilde W_h-RW\|\to0, \quad \widetilde W_h=E_hW_hP_h.
\]
Indeed, $\|(R_h-R)\widetilde W_h\|\to0$ by the uniform bound on $\widetilde W_h$.
Since $\widetilde W_h^*\to W^*$ strongly and $R^*$ is compact, approximation of $R^*$ by finite-rank operators gives $\|(\widetilde W_h^*-W^*)R^*\|\to0$.
Taking adjoints proves the claim.

On $L^2(\Omega)$, we define
\[
F_h=I+R_h\{(\tau_h-1)I-\widetilde W_h\},\qquad F=I+R\{(\tau-1)I-W\}.
\]
It follows that $F_h\to F$ in operator norm.
The operator $F_h$ acts as the identity on the orthogonal complement of $\op{ran}\Pi_h$ and as the preconditioned Schur operator on $\op{ran}\Pi_h$.
For $\tau\notin\mathcal E$, $F$ is invertible by the Fredholm alternative.
Hence $F_h$ is uniformly invertible for small $h$, and $E_hL_h^{-1}P_h=F_h^{-1}R_h\to F^{-1}R=L_\tau^{-1}$ in norm.

Substituting the quadrupole density back into the monopole equation and using Lemmas~\ref{lat:blocks} and~\ref{eff:monopole}, we obtain the uniform bound for $\mathbb B_h^{-1}$ and strong convergence of the interpolated solutions.
If the coefficient limits are uniform on a compact subset of $\C\setminus\mathcal E$, the same argument applies uniformly there.
\end{proof}

We emphasize that the norm convergence in \eqref{eff:Schur-convergence} concerns the Schur inverse.
For the full system, the term $a_h\Pi_h$ in the monopole block generally prevents convergence of the interpolated inverses in operator norm.

For incident Helmholtz data, the right-hand side of \eqref{num:Schur} has a useful interpretation.
Let $u_0$ be the total pressure in the monopole problem
\begin{equation}\label{eq:monoPDE}
(-\Delta-k^2)u_0=a\mathbf1_\Omega u_0, \qquad u_0-U^{\inc}\text{ outgoing}.
\end{equation}
By Lemma~\ref{eff:monopole}, $u_0=U^{\inc}+G_k*\widetilde{D^{-1}f_0}$ and $D^{-1}f_0=au_0|_\Omega$.
Since $u_0\in H^2_{\rm loc}(\R^3)$ by local elliptic regularity, we obtain
\begin{equation}\label{eff:monopole-forcing}
g=\Q U^{\inc}|_\Omega+HD^{-1}f_0=\Q u_0|_\Omega\in L^2(\Omega).
\end{equation}
This identity gives the criterion for field enhancement in Section~\ref{arr:interior} and determines the first quadrupole correction in Section~\ref{sec:noncritical}.

\section{The effective scattering problem}
\label{eff:pde-section}
We now show that the limiting volume equations \eqref{num:block} are equivalent to a coupled system for the pressure and the quadrupole density.
The zero trace of the quadrupole density determines the jump in the normal derivative of the pressure.
We use the fourth-order equation satisfied by the pressure in the interior to study uniqueness for the finite sample and dispersion in the bulk.

\subsection{The coupled equations and transmission conditions}
\label{eff:transmission}
Let $(\vm,t)$ solve \eqref{num:block} with incident field $U^{\inc}$.
We define the total pressure by
\begin{equation}\label{eff:reconstruction}
u=U^{\inc}+G_k*\widetilde \vm+\Q G_k*\widetilde t.
\end{equation}
The first volume equation gives $\vm=au|_\Omega$.
Since $t\in D(B_0)$, it belongs to the form domain $H_0^1(\Omega)$ in \eqref{lat:form}.
Applying $-\Delta-k^2$ to \eqref{eff:reconstruction} and using \eqref{lat:B0} and \eqref{lat:operators} in the second volume equation, we obtain
\begin{equation}\label{eff:model}
\boxed{\begin{aligned}
(-\Delta-k^2)u&=a\mathbf1_\Omega u+\Q\widetilde t &&\text{in }\mathcal D'(\R^3),\\
(\tau-k^2c_T-M:D^2)t&=\Q u&&\text{in }\Omega,\\
t&\in H_0^1(\Omega),\qquad u-U^{\inc}\text{ outgoing}.&&
\end{aligned}}
\end{equation}
Since $\widetilde t\in H^1(\R^3)$, we have $\Q\widetilde t\in H^{-1}(\R^3)$ and hence $u\in H^1_{\rm loc}(\R^3)$.
The weak form of the first equation is
\[
\int_{\R^3}\nabla u\cdot\nabla\overline\phi-k^2u\overline\phi =a\int_\Omega u\overline\phi-\int_\Omega T\nabla t\cdot\nabla\overline\phi, \quad \phi\in C_c^\infty(\R^3).
\]
For the second equation, we have
\[
\int_\Omega M\nabla t\cdot\nabla\overline\psi +(\tau-k^2c_T)t\overline\psi =-\int_\Omega T\nabla u\cdot\nabla\overline\psi, \qquad\psi\in H_0^1(\Omega).
\]

Conversely, let $(u,t)$ be a weak solution of \eqref{eff:model}.
By uniqueness for the outgoing free Helmholtz problem, $u$ satisfies \eqref{eff:reconstruction} with $\vm=au|_\Omega$.
Substituting this representation into the second equation gives
\[
B_0t=\Q U^{\inc}+H\vm+Vt-\tau t\in L^2(\Omega).
\]
By density, this identity holds against every test function in $H_0^1(\Omega)$.
It follows from \eqref{lat:form} that $t\in D(B_0)$.
We thus recover \eqref{num:block} and, upon eliminating $\vm$, the Schur equation \eqref{num:Schur}.

Suppose that $\partial\Omega$ is smooth and that $u$ and $t$ are sufficiently regular up to the boundary in their respective domains.
Let $u_{\rm int}$ and $u_{\rm ext}$ denote the interior and exterior restrictions of $u$, and let $\nu$ point out of $\Omega$.
Then \eqref{eff:model} is equivalent to the classical transmission problem
\begin{equation}\label{eff:interface}
\begin{cases}
(\Delta+k^2)u_{\rm ext}=0 &\text{in }\R^3\setminus\overline\Omega,\\
(\Delta+k^2+a)u_{\rm int}+\Q t=0&\text{in }\Omega,\\
-\operatorname{div}(M\nabla t)+(\tau-k^2c_T)t=\Q u_{\rm int} &\text{in }\Omega,\\
t=0,\quad u_{\rm ext}=u_{\rm int}&\text{on }\partial\Omega,\\
\partial_\nu u_{\rm ext} =\partial_\nu u_{\rm int}+\nu\cdot T\nabla t&\text{on }\partial\Omega,\\
u_{\rm ext}-U^{\inc}\text{ is outgoing}.&
\end{cases}
\end{equation}
Indeed, $u\in H^1_{\rm loc}(\R^3)$ implies continuity of the pressure across $\partial\Omega$.
Since $t$ has zero trace, the surface part of $\Q\widetilde t$ is $-(\nu\cdot T\nabla t)\delta_{\partial\Omega}$.
Equating it with the surface part of $-\Delta u$ gives the normal derivative condition in \eqref{eff:interface}.

For the exterior scattered field $w=u_{\rm ext}-U^{\inc}$, the two pressure conditions on $\partial\Omega$ become
\[
u_{\rm int}-w=U^{\inc},\qquad
\partial_\nu u_{\rm int}+\nu\cdot T\nabla t-\partial_\nu w=\partial_\nu U^{\inc}.
\]

For a Lipschitz boundary we use the weak formulation above.
Additional interface conditions also arise in electromagnetic quadrupolar media \cite{SilveirinhaBC,Fradkin}.
In the present setting, the discrete energy determines the trace of $t$ on the whole boundary.

\subsection{The fourth-order pressure equation}
\label{eff:orders}
Eliminating $t$ in the interior of $\Omega$ gives a strongly elliptic fourth-order equation for the pressure.
We set
\[
A=k^2+a,\qquad B=\tau-k^2c_T.
\]

\begin{proposition}[The fourth-order equation and its symbol]\label{prop:dispersion}
In $\mathcal D'(\Omega)$, every solution of \eqref{eff:model} satisfies
\begin{equation}\label{eq:fourth}
\bigl[(B-M:D^2)(-\Delta-A)-\Q^2\bigr]u=0.
\end{equation}
The full symbol of the operator in \eqref{eq:fourth} is
\begin{equation}\label{eff:full-symbol}
\mathcal D(\xi)=(|\xi|^2-A)(B+\xi^TM\xi)-q(\xi)^2.
\end{equation}
Its fourth-order principal symbol is
\begin{equation}\label{eq:principal}
P_4(\xi)=|\xi|^2\xi^TM\xi-q(\xi)^2 =|\xi|^2b_{\rm lat}(\xi)\ge c_*|\xi|^4.
\end{equation}
\end{proposition}
\begin{proof}
In $\Omega$, the operators $B-M:D^2$ and $\Q$ commute.
Applying the former to $(-\Delta-A)u=\Q t$ and using the equation for $t$ gives \eqref{eq:fourth}.
Taking the symbol of the resulting operator gives \eqref{eff:full-symbol}.
The identity and lower bound in \eqref{eq:principal} follow from \eqref{lat:b} and Theorem~\ref{lat:band}.
\end{proof}

This interior equation alone determines neither the interface conditions nor all quadrupole amplitudes.
The coupled system \eqref{eff:model} retains the boundary condition on $t$ and couples the interior pressure to the exterior Helmholtz field.

To obtain an equivalent equation for the pressure alone, suppose that the Dirichlet operator
\[
\mathscr A_\tau=\tau-k^2c_T-M:D^2: H_0^1(\Omega)\longrightarrow H^{-1}(\Omega)
\]
is invertible.
By \eqref{lat:matrix-bound} and the Poincar\'e inequality, this holds in particular for $\tau\ge k^2c_T$.
Solving the second equation of \eqref{eff:model} for $t$ gives
\begin{equation}\label{eff:nonlocal-pressure}
t=\mathscr A_\tau^{-1}\Q u,\qquad \bigl[-\Delta-k^2-a-\Q\mathscr A_\tau^{-1}\Q\bigr]u=0 \quad\text{in }\Omega.
\end{equation}
With the outgoing condition on $u-U^{\inc}$, the equation $(-\Delta-k^2)u=a\mathbf1_\Omega u+\Q\widetilde{\mathscr A_\tau^{-1}\Q u}$ in $\R^3$ is equivalent to \eqref{eff:model}.
The nonlocal term in \eqref{eff:nonlocal-pressure} has order two in the interior.
Applying $\mathscr A_\tau$ there yields the local fourth-order equation \eqref{eq:fourth}.

With $s=\Lambda h^3$ and $\delta_s=\mu^2s^2$, the order of the limiting pressure equation depends on the detuning.
For $\tau_h\to\tau\in\R\setminus\mathcal E$ we obtain \eqref{eq:fourth}, whereas for $\Re\tau_h=\eta_h\to+\infty$ with $h^2\eta_h\to0$ the limiting pressure satisfies the scalar Helmholtz equation \eqref{eq:monoPDE} (Theorem~\ref{thm:noncritical}).
The first contribution of the quadrupoles is given by Proposition~\ref{prop:rescaled}, which yields $\eta_hE_ht_h^{\fin}\to\Q u_0|_\Omega$ in $L^2(\Omega)$.

\subsection{Uniqueness and real exceptional detunings}
\label{eff:uniqueness}
For real detuning, every homogeneous outgoing solution vanishes in the exterior.
We first use the interior energy to obtain a sufficient condition for uniqueness and then sharpen it using the symbol \eqref{eff:full-symbol}.

\begin{lemma}[Flux and energy identities]\label{eff:real-regime}
For the aligned square clusters on the cubic lattice, let $(u,t)$ solve the homogeneous outgoing problem \eqref{eff:model} with $\tau\in\C$.
Then
\begin{equation}\label{eff:flux}
k\|u^\infty\|_{L^2(\Sph)}^2=(\Im\tau)\|t\|_{L^2(\Omega)}^2.
\end{equation}
In particular, $\mathcal E$ lies in the closed upper half-plane.
For real $\tau$, we have $u=0$ in $\R^3\setminus\overline\Omega$, $u|_\Omega\in H_0^1(\Omega)$ and
\begin{equation}\label{eff:energy}
0=\mathcal P[u,t]-(k^2+a)\|u\|_2^2+(\tau-k^2c_T)\|t\|_2^2,
\end{equation}
where
\begin{align*}
\mathcal P[u,t] &=\int_\Omega\left(|\nabla u|^2+\nabla t\cdot M\nabla\overline t +2\Re(\nabla u\cdot T\nabla\overline t)\right)\dd x\\
&=\int_\Omega\left(|\nabla u+T\nabla t|^2 +\nabla t\cdot(M-T^2)\nabla\overline t\right)\dd x.
\end{align*}
Consequently, the homogeneous problem has only the zero solution if
\begin{equation}\label{eff:range}
a\le-k^2\qquad\text{and}\qquad \tau\ge k^2c_T.
\end{equation}
\end{lemma}
\begin{proof}
Set $J=\int_\Omega\nabla u\cdot T\nabla\overline t\dd x$.
Testing the second equation with $t$ and taking imaginary parts gives $(\Im\tau)\|t\|_2^2=-\Im J$.
Testing the first equation with $u$ in a ball containing $\overline\Omega$, we find that the imaginary part of the boundary flux is $\Im\overline J$.
Letting the radius tend to infinity and using the radiation condition gives \eqref{eff:flux}.
If $\Im\tau<0$, \eqref{eff:flux} forces $t=0$, and Lemma~\ref{eff:monopole} then gives $u=0$.

For real $\tau$, it follows from \eqref{eff:flux} and Rellich's lemma that $u$ vanishes in the connected exterior.
In particular, $u|_\Omega\in H_0^1(\Omega)$.
Adding the real parts of the two weak identities and completing the square gives \eqref{eff:energy}.
By Corollary~\ref{lat:matrix-coercivity}, $\mathcal P[u,t]\ge\|\nabla u+T\nabla t\|_2^2+c_*\|\nabla t\|_2^2$.
Under \eqref{eff:range}, the remaining terms in \eqref{eff:energy} are nonnegative.
Hence $\nabla t=\nabla u=0$, and the zero traces give $t=u=0$ in $\Omega$.
\end{proof}

We next show that either of the two inequalities in \eqref{eff:range} suffices for uniqueness.
The proof uses a compactly supported potential for both $u$ and $t$.
A dilation of this potential gives a second identity to complement \eqref{eff:energy}.

\begin{theorem}[Uniqueness for the effective scattering problem]\label{thm:finite-uniqueness}
Let $\Omega$ be a bounded Lipschitz domain with connected exterior and let $\tau\in\R$.
For aligned square clusters on the cubic lattice, the outgoing problem \eqref{eff:model} has a unique solution whenever
\[
a\le -k^2\qquad\text{or}\qquad \tau\ge k^2c_T.
\]
Under either condition, $\tau\notin\mathcal E$ and all conclusions of Theorem~\ref{eff:stability} hold.
Thus, every real $\tau\in\mathcal E$ satisfies $A>0$ and $B<0$.
\end{theorem}
\begin{proof}
Let $\tau\in\mathcal E\cap\R$ and let $(u,t)$ be a nonzero homogeneous solution.
We first construct a potential $z$ supported in $\overline\Omega$ such that $u=\Q z$ and $\widetilde t=(-\Delta-A)z$.
By Lemma~\ref{eff:real-regime}, $u$ vanishes outside $\overline\Omega$.
The first equation of \eqref{eff:model} therefore reduces to $(-\Delta-A)u=\Q\widetilde t$ in $\R^3$.

Set $z=\Phi_A*\widetilde t$, where $\Phi_A(x)=e^{i\sqrt A|x|}/(4\pi|x|)$ with $\sqrt A>0$ for $A>0$ and $\Im\sqrt A>0$ for $A<0$.
For $A=0$ we use the Newtonian kernel.
Since $\widetilde t\in H^1(\R^3)$, local elliptic regularity gives $z\in H^3_{\rm loc}(\R^3)$.
Using the compact support of $u$ to transfer $-\Delta-A$ to the fundamental solution, we obtain
\[
(-\Delta-A)z=\widetilde t,\qquad \Q z=\Phi_A*((-\Delta-A)u)=u\quad\text{in }\R^3.
\]

It remains to verify the support of $z$.
Choose $R$ with $\overline\Omega\subset\{|x_3|<R\}$.
For $x_3>R$ we have $(\partial_1-\partial_2)(\partial_1+\partial_2)z=0$.
Thus, $(\partial_1+\partial_2)z$ is constant along each line parallel to $(1,-1,0)$ in this half-space.
Since $z$ and its first derivatives tend to zero at infinity, this constant is zero.
Applying the same argument to $z$ along $(1,1,0)$ gives $z=0$ in the half-space.
Unique continuation for $-\Delta-A$ gives $z=0$ throughout the exterior.
Hence $z\in H^3(\R^3)$ and $\op{supp}z\subset\overline\Omega$.

We now derive the dilation identity.
Substituting $t=(-\Delta-A)z$ and $u=\Q z$ into the second equation of \eqref{eff:model} yields $P(D)z=0$ in $\Omega$, where the symbol in \eqref{eff:full-symbol} decomposes as
\[
P(\xi)=\mathcal D(\xi)=P_4(\xi)+P_2(\xi)-AB,\qquad P_2(\xi)=B|\xi|^2-A\xi^TM\xi,
\]
with $P_4$ given by \eqref{eq:principal}.
For $f,g\in H^2(\R^3)$, set
\[
\mathfrak p(f,g)=(2\pi)^{-3}\int_{\R^3}P(\xi)\widehat f(\xi)\overline{\widehat g(\xi)}\dd\xi.
\]
By density, $\mathfrak p(z,g)=0$ for every zero extension $g$ of a function in $H_0^2(\Omega)$.
In particular, we may take $g=z$ and $g=w:=\tfrac32 z+x\cdot\nabla z$.
Indeed, both functions belong to $H^2(\R^3)$ and are supported in $\overline\Omega$, so the support characterization of $H_0^2(\Omega)$ on Lipschitz domains applies.

Put $E_j=(2\pi)^{-3}\int_{\R^3}P_j(\xi)|\widehat z(\xi)|^2\dd\xi$ for $j=2,4$.
Since $z$ is compactly supported and belongs to $H^3(\R^3)$, the curve $z_\rho(x)=\rho^{3/2}z(\rho x)$ is differentiable in $H^2(\R^3)$ at $\rho=1$ with derivative $w$.
By homogeneity,
\[
\mathfrak p(z_\rho,z_\rho)=\rho^4E_4+\rho^2E_2-AB\|z\|_2^2.
\]
At $\rho=1$ the left-hand side vanishes, and its derivative is $2\Re\mathfrak p(z,w)=0$ since $P$ is real.
Only $z$ and $w$ enter these two tests, so we need no support condition on $z_\rho$ for $\rho\ne1$.
We conclude that
\[
E_4+E_2-AB\|z\|_2^2=0,\qquad 4E_4+2E_2=0.
\]
Eliminating $E_2$ gives $-AB\|z\|_2^2=E_4>0$ by \eqref{eq:principal}, since $z=0$ would imply $u=t=0$.
The energy identity \eqref{eff:energy} rules out the case in which $A<0$ and $B>0$.
Hence $A>0$ and $B<0$.
Unique solvability outside $\mathcal E$ follows from the Fredholm alternative for $L_\tau$ and the equivalence with \eqref{eff:model}.
\end{proof}

For the physical array, $a=\Lambda a_0$ with $a_0<0$ given by \eqref{loc:a0}.
Thus, the sufficient condition in Theorem~\ref{thm:finite-uniqueness} reads
\begin{equation}\label{eff:Lambda}
\Lambda\ge k^2/|a_0|\qquad\text{or}\qquad \tau\ge k^2c_T.
\end{equation}
For any fixed $\Lambda>0$ the array remains dilute, since $s/h=\Lambda h^2\to0$.

\subsection{Bulk dispersion and propagating modes}
\label{sec:dispersion}
The symbol \eqref{eff:full-symbol} also determines the dispersion relation for bulk waves.
We seek solutions of the two interior equations of the form $(u,t)=(U,T_0)e^{i\xi\cdot x}$.
Since $\Q e^{i\xi\cdot x}=-q(\xi)e^{i\xi\cdot x}$, the plane-wave amplitudes satisfy
\[
\begin{pmatrix}|\xi|^2-A&q(\xi)\\q(\xi)&B+\xi^TM\xi\end{pmatrix}
\binom{U}{T_0}=0.
\]
The determinant of this matrix is $\mathcal D(\xi)$, so a nonzero plane-wave pair exists if and only if
\begin{equation}\label{eq:dispersion}
\mathcal D(\xi)=0.
\end{equation}

For real $\tau$, the number of propagating bulk modes can be read off from the signs of $A$ and $B$.
For each direction $n\in\Sph$, set
\[
m(n)=n^TMn,\qquad q_n=n_1^2-n_2^2,\qquad d_n=m(n)-q_n^2\ge c_*.
\]
Writing $\xi=\kappa n$ and $z=\kappa^2$, \eqref{eq:dispersion} becomes
\begin{equation}\label{eq:radialdispersion}
d_nz^2+(B-m(n)A)z-AB=0.
\end{equation}
Its two real roots, counted with multiplicity, are
\begin{equation}\label{eq:roots}
z_\pm(n)=\frac{m(n)A-B\ \pm \sqrt{(B-m(n)A)^2+4d_nAB}}{2d_n}.
\end{equation}
To see why the roots are real for all $A$ and $B$, note that $d_n>0$ implies
\[
J_n=\begin{pmatrix}1&q_n\\q_n&m(n)\end{pmatrix}>0.
\]
Equation~\eqref{eq:radialdispersion} is the characteristic equation of the real symmetric matrix $J_n^{-1/2}\op{diag}(A,-B)J_n^{-1/2}$.
For $AB\ne0$, Sylvester's law of inertia gives the following count.
\begin{center}
\begin{tabular}{@{}ccc@{}}
\toprule
$A=k^2+a$ & $B=\tau-k^2c_T$ & Number of positive roots $z$\\
\midrule
$A<0$ & $B>0$ & $0$\\
$A>0$ & $B>0$ & $1$\\
$A<0$ & $B<0$ & $1$\\
$A>0$ & $B<0$ & $2$\\
\bottomrule
\end{tabular}
\end{center}
If $A=0$, the roots are $0$ and $-B/d_n$.
If $B=0$, they are $0$ and $m(n)A/d_n$.
Thus, $\mathcal D(\xi)>0$ for every real $\xi\ne0$ if and only if $A\le0$ and $B\ge0$.
Both inequalities are therefore required to exclude nonzero real bulk wave vectors, whereas either suffices for uniqueness in the finite sample by Theorem~\ref{thm:finite-uniqueness}.

When $q_n=0$, the two amplitudes decouple and the roots are $z=A$ and $z=-B/m(n)$.
The latter admits a pure quadrupole mode with $U=0$ and $T_0\ne0$.
When $q_n\ne0$ and $z>0$, both amplitudes of any nontrivial mode are nonzero.

\subsection{Far-field patterns and angular selection}
\label{sec:farfield}
The direct contribution of the quadrupoles to the far field vanishes in the directions $\theta_1^2=\theta_2^2$.
The quadrupoles also modify the monopole density, and this effect can persist in the same directions.
We derive the two contributions from \eqref{eff:reconstruction}.

We normalize the scattered field by $u^{\scat}(r\theta)=r^{-1}e^{ikr}\{u^\infty(\theta)+O(r^{-1})\}$ and use the Fourier convention of Section~\ref{lat:static}.
For comparison, the total field associated with the point densities of Section~\ref{arr:point-model} is
\begin{equation}\label{eff:point-reconstruction}
U_h^{\pt}(x)=U_h^{\inc}(x)+h^3\sum_{i\in I_h} \left[\vm_{h,i}^{\pt}G_{k_h}(x-hi) +t_{h,i}^{\pt}\Q G_{k_h}(x-hi)\right],\qquad x\notin hI_h.
\end{equation}

\begin{proposition}[Far-field formula]\label{prop:farfield}
Let $(u,t)$ solve \eqref{eff:model}.
Then
\begin{equation}\label{eq:farfield}
u^\infty(\theta)=\frac1{4\pi}\int_\Omega e^{-ik\theta\cdot y} \left[au(y)-k^2q(\theta)t(y)\right]\dd y.
\end{equation}
In particular, the direct quadrupole contribution is
\begin{equation}\label{eq:quadfar}
u^\infty_{\rm quad}(\theta) =-\frac{k^2}{4\pi}q(\theta)\widehat{\widetilde t}(k\theta), \qquad u^\infty_{\rm quad}(\theta)=0\quad\text{if }\theta_1^2=\theta_2^2.
\end{equation}
For every fixed $j\ge0$, $\|u^\infty_{\rm quad}\|_{C^j(\Sph)}\le C_j\|t\|_{L^2(\Omega)}$.
For the point array, the far field of $U_h^{\pt}-U_h^{\inc}$ is
\begin{equation}\label{eq:pointfar}
(U_h^{\pt})^\infty(\theta) =\frac{h^3}{4\pi}\sum_{i\in I_h}e^{-ik_h\theta\cdot hi} \left[\vm_{h,i}^{\pt}-k_h^2q(\theta)t_{h,i}^{\pt}\right].
\end{equation}
\end{proposition}
\begin{proof}
By \eqref{eff:reconstruction}, $u^{\scat}=G_k*(a\mathbf1_\Omega u)+\Q G_k*\widetilde t$.
Uniformly for $y\in\Omega$, we have
\[
G_k(r\theta-y)=\frac{e^{ikr}}{4\pi r}e^{-ik\theta\cdot y}+O(r^{-2}),
\]
and applying $\Q$ in the observation variable multiplies the leading coefficient by $-k^2q(\theta)$.
Integration gives \eqref{eq:farfield} and \eqref{eq:quadfar}.
Since $\Omega$ is bounded, differentiating the integrand with respect to $\theta$ and applying the Cauchy--Schwarz inequality gives the $C^j$ estimate.
Applying the same expansion to each term of \eqref{eff:point-reconstruction} proves \eqref{eq:pointfar}.
\end{proof}

On the equator $\theta=(\cos\varphi,\sin\varphi,0)$, the factor $q(\theta)$ reduces to $\cos(2\varphi)$.
The factor $\widehat{\widetilde t}(k\theta)$ also depends on direction, so even the direct quadrupole field of the sample need not be a spherical harmonic of degree two.

To determine the change in the total far field due to the quadrupoles, let $u_0$ solve the monopole problem \eqref{eq:monoPDE} with the same incident field.
The two monopole densities satisfy $\vm=au|_\Omega=D^{-1}(U^{\inc}|_\Omega+Ht)$ and $\vm_0=au_0|_\Omega=D^{-1}(U^{\inc}|_\Omega)$.
Subtracting the far fields gives
\begin{equation}\label{eq:dressed}
u^\infty-u_0^\infty =\frac1{4\pi}\left[ \widehat{\widetilde{D^{-1}Ht}}(k\theta) -k^2q(\theta)\widehat{\widetilde t}(k\theta)\right].
\end{equation}
The first term in \eqref{eq:dressed} is the change in the monopole field induced by the quadrupoles.

\noindent\textit{Plane-wave incidence.}
For $U^{\inc}(x)=e^{ikd\cdot x}$ with $d\in\Sph$, the direct quadrupole forcing is
\[
\Q U^{\inc}(x)=-k^2q(d)e^{ikd\cdot x},\qquad q(d)=d_1^2-d_2^2.
\]
Thus, the same polynomial $q$ enters the direct quadrupole forcing through $d$ and the direct quadrupole radiation through $\theta$.
If $q(d)=0$, the direct forcing vanishes, but the monopole field may still excite the quadrupoles through $HD^{-1}f_0$ in \eqref{eff:monopole-forcing}.
If $q(\theta)=0$, the direct radiation \eqref{eq:quadfar} vanishes, but the change in the monopole density may still contribute to the far field through \eqref{eq:dressed}.

\section{Homogenization of finite resonator arrays}
\label{eff:physical-section}
We now establish the homogenization result for the acoustic transmission problem.
At a fixed nonexceptional detuning, the limiting pressure and quadrupole density satisfy \eqref{eff:model}.
The proof combines a uniform estimate for the error in replacing the clusters by point sources at the same spacing with the convergence of the point system in Theorem~\ref{eff:stability}.

\subsection{Frequency tuning and the main homogenization theorem}
\label{arr:calibration-section}
We choose the real incident frequency so that $\Re\tau_h=\eta_h$, where $\eta_h$ is a prescribed real detuning.
The following estimates apply both to fixed detuning $\eta_h=\tau$ and to the growing detunings considered in Section~\ref{sec:noncritical}.
Fix $\Lambda>0$, let $s=\Lambda h^3$ and put $k_0=\omega_0/v$.
The lattice constant $\lambda$ is positive by Theorem~\ref{lat:band}.

\begin{samepage}
\begin{proposition}[Real frequency tuning]\leavevmode\label{arr:tuning}
For all sufficiently small $h$ and every real $\eta_h$ with $-\lambda/2\le h^2\eta_h\le\lambda$, there is a unique real frequency $\omega_h$ in a fixed small neighborhood of $\omega_0$ satisfying
\begin{equation}\label{arr:root}
\Re\frac{h^3}{\alpha_2(\Lambda h^3,\omega_h)}=\lambda h^{-2}+\eta_h.
\end{equation}
Uniformly in this range, we have
\begin{equation}\label{eq:tuningbounds}
|\omega_h-\omega_q(s)|\asymp h^{10},\qquad |\alpha_2(s,\omega_h)|\asymp h^5,\qquad |\alpha_0(s,\omega_h)|\asymp h^3,
\end{equation}
and
\begin{align}
a_h&\longrightarrow a=\Lambda a_0=\Lambda\frac{4c_ec_q}{c_e-c_q}<0,\label{arr:a}\\
\tau_h&=\eta_h-i\frac{k_0^5}{15\pi}h^3+O(h^4),\label{arr:radiative}\\
\omega_h&=\omega_0+\omega_2\Lambda^2h^6+r_0\Lambda^5\lambda h^{10}+(\omega_4\Lambda^4+r_0\Lambda^5\eta_h)h^{12}+O(h^{16}).\label{arr:omega}
\end{align}
\end{proposition}
\end{samepage}

For fixed $\eta_h=\tau\in\R$, \eqref{arr:a} and \eqref{arr:radiative} give \eqref{eff:calibration}.
We defer the proof of Proposition~\ref{arr:tuning} until after the main theorem.

Let $\mathcal D_h=\bigcup_{i\in I_h}(hi+sD)$ be the array of Section~\ref{arr:point-model}.
For small $h$, the clusters are disjoint and contained in $\Omega$.
Let $U_h$ solve \eqref{p1:transmission} on $\mathcal D_h$ with contrast $\delta_s=\mu^2s^2$, frequency $\omega_h$ and incident field $U_h^{\inc}$.

Let $\varphi_h$ be the single-layer density of $U_h-U_h^{\inc}$ on $\partial\mathcal D_h$ (see Section~\ref{arr:reduction}).
As in \eqref{loc:source}, we set $m_i(y)=s^2\varphi_h(hi+sy)$ for $y\in\partial D$.
For the monopole and quadrupole moments $q_i$ and $p_i$ of $m_i$ defined by \eqref{loc:moments}, we use the normalization of Section~\ref{arr:point-model},
\[
q_i=h^3\vm_i^{\fin},\qquad p_i=h^3t_i^{\fin},\qquad x_h^{\fin}=(\vm_h^{\fin},t_h^{\fin}).
\]
When $\mathbb B_h$ is invertible, let $x_h^{\pt}=\mathbb B_h^{-1}f_h$ as in \eqref{eff:pointmatrix}.

\begin{theorem}[Finite-array homogenization]\label{eff:physical}
Let $\Omega$ be a bounded Lipschitz domain with connected exterior and let $\mathcal D_h$ be the array of aligned square clusters defined above.
Fix $\Lambda>0$ and $\tau\in\R\setminus\mathcal E$, where $\mathcal E$ is defined in Theorem~\ref{eff:stability}.
Choose $\omega_h$ by \eqref{arr:root} with $\eta_h=\tau$.
Let $U_h^{\inc}$ and $U^{\inc}$ solve the Helmholtz equation in $\R^3$ at wavenumbers $k_h$ and $k_0$, respectively.
Assume $U_h^{\inc}\to U^{\inc}$ in $C^4$ on a fixed neighborhood of $\overline\Omega$.
If $(u,t)$ denotes the solution of \eqref{eff:model}, then
\[
E_h\vm_h^{\fin}\longrightarrow au|_\Omega, \qquad E_ht_h^{\fin}\longrightarrow t \quad\text{strongly in }L^2(\Omega).
\]
For every compact $K\Subset\R^3\setminus\overline\Omega$ and integer $j\ge0$, we have
\begin{equation}\label{eff:exterior-limit}
U_h-U_h^{\inc}\longrightarrow u-U^{\inc}\quad\text{in }C^j(K), \qquad U_h^\infty\longrightarrow u^\infty\quad\text{in }C^j(\Sph).
\end{equation}
Here $U_h^\infty$ and $u^\infty$ denote the far fields of the scattered waves.
At the same spacing $h$, the exact array and its point approximation differ by $O(h^2)$ in the two norms in \eqref{eff:exterior-limit} and by $O(h^2)$ in $\ell_h^2\oplus\ell_h^2$ for the moment densities.
\end{theorem}

In particular, Theorem~\ref{eff:physical} applies to incident plane waves $U_h^{\inc}(x)=e^{ik_hd\cdot x}$ for any fixed $d\in\Sph$, since $k_h\to k$ gives convergence in $C^4$ on every bounded set.
By \eqref{eff:Lambda}, the hypothesis $\tau\notin\mathcal E$ holds for all real $\tau$ if $\Lambda\ge k^2/|a_0|$, and for all $\tau\ge k^2c_T$ at any fixed $\Lambda>0$.
We prove Theorem~\ref{eff:physical} in Section~\ref{arr:homogenization-proof} after estimating the residual of the point system.

\begin{proof}[Proof of Proposition~\ref{arr:tuning}]
By \eqref{loc:alpha2}, the function
\begin{equation}\label{eq:Aexpand}
\mathcal A(s,\omega)=\frac{s^5}{\alpha_2(s,\omega)}=\frac{\omega-\omega_q(s)}{r(s)+b_{\rm reg}(s,\omega)(\omega-\omega_q(s))}
\end{equation}
is analytic across the pole, with $\partial_\omega\mathcal A(0,\omega_0)=1/r_0\ne0$.
Equation~\eqref{arr:root} is equivalent to
\begin{equation}\label{eq:root}
\Re\mathcal A(s,\omega_h)=d_h,\qquad d_h=\Lambda^5h^{10}(\lambda+h^2\eta_h).
\end{equation}
Since $\lambda/2\le\lambda+h^2\eta_h\le2\lambda$, we have $d_h\asymp h^{10}$ uniformly in $\eta_h$.
The real implicit function theorem and strict monotonicity of $\Re\mathcal A$ in $\omega$ on a smaller fixed interval therefore give a unique solution near $\omega_0$.

Set $\Delta=\omega_h-\omega_q(s)$.
Since $\omega_h$ is real, \eqref{loc:pole} gives $\Im\Delta=\gamma_2s^5+O(s^6)$.
Using $r(s)=r_0+O(s^2)$ in \eqref{eq:Aexpand}, we obtain
\begin{equation}\label{arr:Aexp}
\mathcal A(s,\omega_h)=\Delta/r_0+O(s^2|\Delta|+|\Delta|^2).
\end{equation}
Taking real parts and absorbing the remainder gives $|\Delta|\le C(d_h+s^5)=O(h^{10})$.
Substituting this estimate into \eqref{arr:Aexp} yields
\begin{equation}\label{eq:frequency}
\Re\Delta=r_0d_h+O(h^{16}).
\end{equation}
Together with \eqref{loc:pole}, this proves \eqref{arr:omega}.
Since $r_0\ne0$ and $d_h\asymp h^{10}$, the pole expansion \eqref{loc:alpha2} gives
\begin{equation}\label{arr:comparability}
|\Delta|\asymp h^{10},\qquad |\alpha_2(s,\omega_h)|\asymp s^5/|\Delta|\asymp h^5.
\end{equation}
The remaining estimate in \eqref{eq:tuningbounds} and the monopole limit \eqref{arr:a} follow from \eqref{loc:alpha0} and \eqref{loc:a0}.

It remains to compute the imaginary part of $\tau_h$.
By \eqref{arr:Aexp}, \eqref{loc:radiation} and \eqref{loc:alpha2},
\begin{equation}\label{eq:imag}
\Im\mathcal A(s,\omega_h)=(\gamma_2/r_0)s^5+O(h^{16}),\qquad \gamma_2/r_0=-k_0^5/(15\pi).
\end{equation}
Multiplying by $h^3/s^5$ and recalling \eqref{arr:root} gives \eqref{arr:radiative}.
\end{proof}

The shift of order $h^{10}$ due to the lattice and the frequency interval of order $h^{12}\asymp s^4$ corresponding to bounded variations of $\tau$ both exceed the radiative decay rate of order $h^{15}\asymp s^5$ of the isolated cluster.
Appendix~\ref{app:isolated-expansion} gives the coefficients $\omega_2$ and $\omega_4$ in \eqref{arr:omega}.
The expansion \eqref{arr:radiative} holds along \eqref{arr:root} and does not give an exact optical identity for the moment polarizability $\alpha_2$.
Although $\Im\tau_h$ tends to zero, the limiting field still satisfies the outgoing radiation condition.

\subsection{Uniform reduction to the point interaction system}
\label{arr:reduction}
We estimate the residual obtained by substituting the exact monopole and quadrupole moments into \eqref{eff:pointmatrix}.
The estimate is uniform in the number of clusters and applies to both detuning regimes.

We first justify the representation used to define the exact moments.
For positive real coefficients, the flux identity and Rellich's lemma give zero exterior field for the homogeneous transmission problem.
The transmission conditions then give zero Cauchy data on each inclusion, so the interior field also vanishes.
Fredholm theory for the outgoing transmission problem gives existence.

For sufficiently small $h$, the interior Dirichlet problem at wavenumber $k_h$ is uniquely solvable on each ball.
The single-layer trace operator on $\partial\mathcal D_h$ is therefore invertible, and $U_h-U_h^{\inc}$ admits a single-layer representation in the exterior.

Splitting the layer density by cluster, we define $W_i$ as the sum of $U_h^{\inc}$ and the fields scattered by all clusters other than $i$.
Since $s/h\to0$, the exciting field $W_i$ satisfies the background Helmholtz equation in $B(hi,R_0s)$ for small $h$.
By uniqueness for a single cluster, the density $m_i$ defined in Section~\ref{arr:calibration-section} is precisely $m_s[W_i]$ in \eqref{loc:source}.

Let $F_{\rm in}$ bound $\|U_h^{\inc}\|_{C^4}$ on a fixed neighborhood of $\overline\Omega$.
To estimate the derivatives of the exciting fields, we set
\[
H_{j,i}=\sup_{B(hi,R_0s)}|D^jW_i|,\qquad X_h=\|x_h^{\fin}\|_{\ell_h^2\oplus\ell_h^2},\qquad Z_h=\sum_{j=1}^4h^j\|H_j\|_{\ell_h^2}.
\]

\begin{proposition}[Uniform finite-size residual]\label{arr:residual}
Assume that $\omega_h\to\omega_0$, $|\alpha_0(s,\omega_h)|\asymp h^3$ and $|\alpha_2(s,\omega_h)|\asymp h^5$.
Then the exact moment densities satisfy
\begin{equation}\label{arr:residual-eq}
\mathbb B_hx_h^{\fin}=f_h+r_h, \qquad r_h=(r_{0,h},r_{2,h}),\qquad Z_h\le C(F_{\rm in}+X_h).
\end{equation}
The residuals in the two equations satisfy
\begin{equation}\label{arr:row-residuals}
\|r_{0,h}\|_{\ell_h^2}\le Ch^4(F_{\rm in}+X_h),\qquad \|r_{2,h}\|_{\ell_h^2}\le Ch^2(F_{\rm in}+X_h).
\end{equation}
In particular,
\begin{equation}\label{eq:residual}
\|r_h\|_{\ell_h^2\oplus\ell_h^2}\le Ch^2(F_{\rm in}+X_h).
\end{equation}
For fixed geometry, material parameters, $\Lambda$ and $\Omega$, the constants can be chosen independently of $h$ and the number of clusters whenever the frequency neighborhood and the comparison constants for the two polarizabilities are fixed.
In particular, the estimates are uniform throughout the range of Proposition~\ref{arr:tuning}.
\end{proposition}
\begin{proof}
We first estimate the source densities in terms of $X_h$ and $Z_h$.
Let $U_i=W_i(hi)$.
Dividing \eqref{loc:local0} by $|\alpha_0|\asymp h^3$ and absorbing the term of order $h^6\|U\|_{\ell_h^2}$, we obtain
\[
\|U\|_{\ell_h^2}\le C(X_h+h^4Z_h).
\]
Since $|\alpha_2|\asymp h^5$, the remaining estimates of Lemma~\ref{loc:local} give
\begin{equation}\label{arr:densities}
\begin{aligned}
\|m^{\rm nr}\|_{\ell_h^2(Y)}&\le C(h^3X_h+h^5Z_h),\\
\|d^{\rm nr}\|_{\ell_h^2}&\le Ch^8Z_h,\\
\|m^\chi\|_{\ell_h^2(Y)}&\le C(h^{-3}X_h+hZ_h).
\end{aligned}
\end{equation}
To estimate $Z_h$, we sum the fields generated by the other clusters.
For $p>0$, summation over spherical shells gives
\begin{equation}\label{arr:shells}
\sup_i\sum_{l\ne i}|hi-hl|^{-p}\le C_p
\begin{cases}
h^{-3},&0<p<3,\\
h^{-3}(1+|\log h|),&p=3,\\
h^{-p},&p>3.
\end{cases}
\end{equation}
Indeed, the shell $mh\le|hi-hl|<(m+1)h$ contains at most $C(m+1)^2$ centers, and the sum extends to $m\le C/h$.
For $x\in B(hi,R_0s)$ and $l\ne i$, we have $|x-hl|\ge |hi-hl|/2$ for small $h$ since $s/h\to0$.
For the quadrupole contribution to $W_i$, we take the supremum on each ball before applying Schur's test with \eqref{arr:shells}.
This gives
\[
h^j\left\|\left(\sup_{x\in B(hi,R_0s)}\left|D^j\sum_{l\ne i}p_l\Q G_{k_h}(x-hl)\right|\right)_{i\in I_h}\right\|_h\le Ch^jh^3h^{-(j+3)}\|t_h^{\fin}\|_h\le CX_h,\quad 1\le j\le4.
\]
The same bound holds for the retained monopoles, since the factor $h^2(1+|\log h|)$ in the borderline case $j=2$ remains bounded.

The contribution of the omitted dipoles to $Z_h$ is bounded by $Ch^6(1+|\log h|)Z_h$.
By \eqref{loc:source-remainders}, the remaining nonresonant and selected sources contribute, respectively,
\[
Cs^2h^{-3}\|m^{\rm nr}\|\le C(h^6X_h+h^8Z_h),\qquad Cs^4h^{-5}\|m^\chi\|\le C(h^4X_h+h^8Z_h).
\]
Including the incident field gives $Z_h\le C(F_{\rm in}+X_h)+Ch^2Z_h$.
Absorbing the last term proves the estimate in \eqref{arr:residual-eq}.

We next evaluate $W_i$ and $\Q W_i$ at $hi$.
The retained monopoles and quadrupoles give the interaction terms in \eqref{eff:pointmatrix}.
Combining \eqref{loc:local0}, \eqref{loc:local2} and \eqref{loc:source-remainders} with \eqref{arr:shells}, we obtain the following bounds for the remaining terms in $\ell_h^2$, up to a constant independent of $h$.
\begin{center}
\small
\begin{tabular}{@{}lll@{}}
\toprule
Contribution & Monopole row $r_{0,h}$ & Quadrupole row $r_{2,h}$\\
\midrule
Receiver remainder & $h^4Z_h+h^6X_h$ & $h^2Z_h$\\
Higher selected moments & $h^4X_h+h^8Z_h$ & $h^2X_h+h^6Z_h$\\
Omitted dipoles & $h^5Z_h$ & $h^4Z_h$\\
Higher nonresonant moments & $(1+|\log h|)(h^6X_h+h^8Z_h)$ & $h^4X_h+h^6Z_h$\\
\bottomrule
\end{tabular}
\end{center}
For instance, the higher moments in the quadrupole sector contribute at most $Cs^4h^{-7}\|m^\chi\| \le C(h^2X_h+h^6Z_h)$ to the quadrupole equation.
In the monopole row the same calculation uses $h^{-5}$, while the nonresonant remainder uses the borderline $p=3$ shell sum.
The dipole terms use $p=2$ and $p=4$, respectively.
Summing the entries in each column gives the bounds $Ch^4(X_h+Z_h)$ and $Ch^2(X_h+Z_h)$, respectively.
The estimate for $Z_h$ now yields \eqref{arr:row-residuals}.
The constants are uniform because we retain $\alpha_2^{-1}p$ exactly in \eqref{loc:local2} throughout the reduction, without using a bound on $\tau_h$.
\end{proof}

Inversion symmetry is essential for the $O(h^2)$ bound in the quadrupole equation.
It eliminates the cubic moment, whose contribution would in general be bounded only by $s h^{-3}=O(1)$.
The first omitted term in the quadrupole sector involves $s^2D^6G_{k_h}$ after applying $\Q$ at the receiving cluster, and its operator norm is bounded by $Cs^2h^{-4}=O(h^2)$.

Whenever $\mathbb B_h^{-1}$ is uniformly bounded, applying it to \eqref{arr:residual-eq} and using \eqref{eq:residual} gives $X_h\le C(F_{\rm in}+h^2X_h)$.
Absorbing the last term for small $h$ and using $x_h^{\fin}-x_h^{\pt}=\mathbb B_h^{-1}r_h$, we obtain
\begin{equation}\label{arr:point-error}
X_h+Z_h\le CF_{\rm in},\qquad \|x_h^{\fin}-x_h^{\pt}\|\le Ch^2F_{\rm in}.
\end{equation}
On compact subsets of $\R^3\setminus\overline\Omega$, the kernels and all their derivatives are smooth in the source variable.
By \eqref{loc:source-remainders}, \eqref{arr:densities} and \eqref{arr:point-error}, the omitted dipoles contribute $O(h^5F_{\rm in})$ and the higher moments contribute $O(h^6F_{\rm in})$.
The same bounds hold for each fixed spatial derivative and for each fixed angular derivative of the far field.
Together with \eqref{arr:point-error}, this yields an error of order $h^2F_{\rm in}$ for the exterior scattered field and its far field.

\subsection{Proof of Theorem~\ref{eff:physical}}
\label{arr:homogenization-proof}
For $\eta_h=\tau$, Proposition~\ref{arr:tuning} gives \eqref{eff:calibration} and the bounds \eqref{eq:tuningbounds} required in Proposition~\ref{arr:residual}.
Since $\tau\notin\mathcal E$, Theorem~\ref{eff:stability} gives a uniform bound on $\mathbb B_h^{-1}$.
Thus, \eqref{arr:point-error} and the field estimates following it give the claimed $O(h^2)$ comparison at the same spacing.

By the $C^4$ convergence of the incident fields and the fact that $|\Omega\setminus\Omega_h|\to0$, the interpolants $E_hf_h$ converge strongly to $(U^{\inc},\Q U^{\inc})|_\Omega$ in $L^2(\Omega)\oplus L^2(\Omega)$.
Theorem~\ref{eff:stability} therefore gives $E_hx_h^{\pt}\to(\vm,t)$ in the same space, with $\vm=au|_\Omega$.
The estimate for $x_h^{\fin}-x_h^{\pt}$ proves the asserted convergence of the exact moment densities.

It remains to prove \eqref{eff:exterior-limit}.
Since $K$ is separated from $\overline\Omega$ and $k_h\to k$, the kernels $G_{k_h}(x-y)$ and $\Q G_{k_h}(x-y)$ converge uniformly with all fixed derivatives on $K\times\overline\Omega$.
Applying cell quadrature and the Cauchy--Schwarz inequality to \eqref{eff:point-reconstruction} therefore gives
\[
U_h^{\pt}-U_h^{\inc}\longrightarrow G_k*\widetilde\vm+\Q G_k*\widetilde t=u-U^{\inc}\qquad\text{in }C^j(K).
\]
The same argument applies to the smooth far-field kernels in \eqref{eq:pointfar}.
Together with the $O(h^2)$ comparison above, this proves \eqref{eff:exterior-limit}.\qed

The constants in Theorem~\ref{eff:physical} may depend on the fixed geometry, domain, material parameters, $\Lambda$ and detuning, but are independent of $h$ and the number of clusters.

\subsection{The interior corrector and field enhancement}
\label{arr:interior}
The pressure inside the resonators can grow even when the exterior scattered field converges.
We use the exact quadrupole density to determine the amplitude of the quadrupole mode of a single cluster in the rescaled pressure $h^6U_h$.
The estimate applies both at fixed nonexceptional detuning and in the positive noncritical regime of Section~\ref{sec:noncritical}.

We identify $b_q$ with the function on $D$ taking the value $(b_q)_j$ on $D_j$, so that $\|b_q\|_{L^2(D)}^2=N$.
Pulling each cluster back to $D$, we define
\[
\mathcal U_h(x,y)=
\begin{cases}
h^6U_h(hi+sy),&x\in C_i^h,\ i\in I_h,\\
0,&x\notin\Omega_h.
\end{cases}
\]
\begin{theorem}[Interior corrector and mass]\label{arr:interior-theorem}
Under the assumptions of Proposition~\ref{arr:residual}, suppose that $\mathbb B_h$ is uniformly invertible for all sufficiently small $h$.
Then
\begin{equation}\label{arr:corrector}
\left\|\mathcal U_h- \frac{E_ht_h^{\fin}(x)}{\beta\Lambda^3}b_q(y)\right\|_{L^2(\Omega;H^1(D))} \le Ch^6F_{\rm in}.
\end{equation}
If, in addition, $F_{\rm in}$ can be chosen independently of $h$ and $E_ht_h^{\fin}\to t$ strongly in $L^2(\Omega)$, then
\begin{equation}\label{arr:interior-limit}
\begin{aligned}
\mathcal U_h&\to\frac{t(x)}{\beta\Lambda^3}b_q(y) &&\text{in }L^2(\Omega;H^1(D)),\\
h^6\int_{\mathcal D_h}|U_h|^2&\to\frac{N}{\beta^2\Lambda^3}\int_\Omega|t|^2.
\end{aligned}
\end{equation}
\end{theorem}
\begin{proof}
The uniform bound on $\mathbb B_h^{-1}$ gives $X_h+Z_h\le CF_{\rm in}$ by \eqref{arr:point-error}.
We recover the amplitude of the quadrupole mode from the exact moment $p_i$.
Let $f_i$ and $w_i$ be the traces on $\partial D$ of $U_h(hi+s\,\cdot)$ and $W_i(hi+s\,\cdot)$, respectively.
Projecting \eqref{loc:forcing} onto the quadrupole sector and using \eqref{loc:inverse} gives
\[
f_i^\chi=A_i f_q+g_i,\qquad g_i=A_s^{-1}Q_Y(\mu^2s^2S_{sk_h}^{-1}w_i^\chi),\qquad \|g_i\|_X\le Cs^2\|w_i^\chi\|_X.
\]
Put $\ell_s(f)=\langle S_{sk_h}^{-1}f,H\rangle/4$ and $\beta_s=\ell_s(f_q)=\beta+O(s^2)$.
By \eqref{loc:source} and \eqref{loc:moments},
\[
p_i=s^3\ell_s(f_i^\chi-w_i^\chi) =s^3\{\beta_sA_i+\ell_s(g_i-w_i^\chi)\}.
\]
Since $\beta>0$, $\beta_s$ is bounded away from zero for small $h$.
We can therefore solve for $A_i$ without estimating $1/F(s,\omega_h)$ near the pole.
Substituting into the trace decomposition and using $f_q=eb_q+O_X(s^2)$ gives
\[
\left\|f_i^\chi-\frac{p_i}{\beta s^3}eb_q\right\|_X \le C(s^{-1}|p_i|+\|w_i^\chi\|_X) \le C(s^{-1}|p_i|+s^2H_{2,i}).
\]
The complementary trace satisfies $\|f_i^{\rm nr}\|_X\le C(|U_i|+sH_{1,i}+s^2H_{2,i})$ by \eqref{loc:nonres} and \eqref{loc:forcing}.
For $U_i=W_i(hi)$, the proof of Proposition~\ref{arr:residual} gives $\|U\|_{\ell_h^2}\le C(X_h+h^4Z_h)$.
Recalling that $p_i=h^3t_i^{\fin}$ and $s=\Lambda h^3$, we obtain
\[
\left\|h^6f_i-\frac{t_i^{\fin}}{\beta\Lambda^3}eb_q\right\|_{\ell_h^2(X)} \le C(h^6X_h+h^8Z_h)\le Ch^6F_{\rm in}.
\]
By \eqref{p1:Poisson}, the interior Poisson operator $\mathcal P_{s\omega_h/v_b}$ is uniformly bounded from $X$ to $H^1(D)$.
Since the harmonic extension of $eb_q$ is $b_q$, the same expansion gives
\[
\|\mathcal P_{s\omega_h/v_b}eb_q-b_q\|_{H^1(D)}\le Cs^2.
\]
Applying the Poisson operator to the trace estimate and using $s^2\|t_h^{\fin}\|_h\le Ch^6F_{\rm in}$ proves \eqref{arr:corrector}.

For uniformly bounded incident fields in $C^4$, the right-hand side of \eqref{arr:corrector} tends to zero.
The assumed strong convergence of $E_ht_h^{\fin}$ then implies the first limit in \eqref{arr:interior-limit}.
For the second, the change of variables $x=hi+sy$ in each cluster gives
\begin{equation}\label{arr:mass-identity}
h^6\int_{\mathcal D_h}|U_h|^2=\Lambda^3\|\mathcal U_h\|_{L^2(\Omega\times D)}^2.
\end{equation}
The conclusion follows from $\|b_q\|_{L^2(D)}^2=N$.
\end{proof}

The derivatives in $H^1(D)$ are taken with respect to the reference variable $y$.
The $O(h^6)$ estimate in \eqref{arr:corrector} is relative to the exact density $E_ht_h^{\fin}$.
The convergence to the profile determined by $t$ is qualitative.

Under the assumptions of Theorem~\ref{eff:physical}, the bounds \eqref{eq:tuningbounds} and Theorem~\ref{eff:stability} give the required polarizability estimates and uniform invertibility of $\mathbb B_h$.
The second limit in \eqref{arr:interior-limit} gives
\[
h^3\|U_h\|_{L^2(\mathcal D_h)}\longrightarrow\left(\frac{N}{\beta^2\Lambda^3}\right)^{1/2}\|t\|_{L^2(\Omega)}.
\]

Let $u_0$ be the total pressure in the monopole problem \eqref{eq:monoPDE}.
For every fixed $\tau\in\R\setminus\mathcal E$, \eqref{num:Schur} and \eqref{eff:monopole-forcing} yield
\[
t=L_\tau^{-1}(\Q u_0|_\Omega),\qquad t\not\equiv0\quad\Longleftrightarrow\quad\Q u_0|_\Omega\not\equiv0.
\]
Thus, $\|U_h\|_{L^2(\mathcal D_h)}\asymp h^{-3}$ if and only if $\Q u_0|_\Omega\not\equiv0$.
In this case, the microscopic pressure is unbounded in $L^2$ on any fixed bounded region containing the sample.
If $\Q u_0|_\Omega=0$, the limit gives only $\|U_h\|_{L^2(\mathcal D_h)}=o(h^{-3})$.

In the positive noncritical regime of Section~\ref{sec:noncritical}, $\Q u_0|_\Omega$ determines both the rescaled interior pressure and the first far-field correction.

\section{The monopole limit and the first quadrupole correction}
\label{sec:noncritical}
Theorem~\ref{eff:physical} treats a fixed real detuning outside the exceptional set $\mathcal E$ of Theorem~\ref{eff:stability}.
We now let the detuning tend to positive infinity and assume that
\begin{equation}\label{eq:eta}
\eta_h\to+\infty,\qquad h^2\eta_h\to0,\qquad \Re\tau_h=\eta_h.
\end{equation}
In this regime the detuning is still of lower order than the leading lattice interaction $\lambda h^{-2}$.
The exterior scattered field converges to its monopole limit (Theorem~\ref{thm:noncritical}), but the pressure inside the resonators can still grow without bound (Corollary~\ref{cor:noncritical-interior}).
We also determine the first quadrupole correction relative to the monopole point array at the same spacing (Corollary~\ref{cor:correction}).
The argument uses the positivity of $\eta_h$ and does not cover detunings tending to $-\infty$.

\subsection{Homogenization in the positive noncritical regime}
Under \eqref{eq:eta}, the bounds $-\lambda/2\le h^2\eta_h\le\lambda$ hold for all sufficiently small $h$.
The threshold may depend on the detuning sequence, but the constants in Propositions~\ref{arr:tuning} and~\ref{arr:residual} are uniform in this range.
Comparing \eqref{arr:omega} with the expansion for a frequency $\omega_h^{\rm crit}$ satisfying \eqref{arr:root} at fixed detuning $\eta_h=\tau_*$, we obtain
\begin{equation}\label{eq:window}
\omega_h-\omega_h^{\rm crit} =r_0\Lambda^5h^{12}(\eta_h-\tau_*)+O(h^{16}).
\end{equation}
For $\eta_h=h^{-\gamma}$, $0<\gamma<2$, this difference is of order $h^{12-\gamma}$, larger than the critical $h^{12}$ window but smaller than the leading $h^{10}$ collective displacement.
Since $r_0<0$, increasing the detuning from $\tau_*$ to $\eta_h$ lowers the incident frequency for all sufficiently small $h$.
Here, critical tuning refers to the scaling of the frequency, and a fixed detuning need not be a resonance of the effective problem.

The term $\eta_h I$ in the real part of the Schur operator forces the quadrupole density to decay at least as fast as $\eta_h^{-1}$.
Recall the Schur complement \eqref{eff:Schur} and write
\begin{equation}\label{eq:inputs}
\mathfrak b_h[z]=\langle B_{0,h}z,z\rangle_h,\qquad \sup_h(\|D_h^{-1}\|+\|H_h\|+\|V_h\|+\|W_h\|)<\infty.
\end{equation}
The uniform bound follows from Lemmas~\ref{lat:blocks} and~\ref{eff:monopole}.
By \eqref{lat:discreteenergy}, $\mathfrak b_h$ is nonnegative and uniformly comparable to the squared discrete gradient norm of the zero extension.

As in Section~\ref{arr:reduction}, let $F_{\rm in}$ bound $\|U_h^{\inc}\|_{C^4}$ on a fixed neighborhood of $\overline\Omega$.
At each spacing $h$, we compare the scattered field with that of the monopole point array defined by
\begin{equation}\label{eq:monopoint}
\vm_h^0=D_h^{-1}f_{0,h},\qquad u_h^0(x)=U_h^{\inc}(x)+h^3\sum_{i\in I_h}\vm_{h,i}^0G_{k_h}(x-hi).
\end{equation}
\begin{theorem}[Positive noncritical finite-size limit]\label{thm:noncritical}
Consider the geometry of Section~\ref{eff:physical-section} and choose the real frequencies by \eqref{arr:root} under the assumption \eqref{eq:eta}.
Let $U_h^{\inc}$ and $U^{\inc}$ solve the Helmholtz equation in $\R^3$ at wavenumbers $k_h$ and $k_0$, respectively.
Suppose that $U_h^{\inc}\to U^{\inc}$ in $C^4$ on a fixed neighborhood of $\overline\Omega$.
Then the matrices $\mathbb B_h$ are uniformly invertible for small $h$.
For all sufficiently small $h$,
\begin{align}
\|t_h^{\pt}\|_h+\|t_h^{\fin}\|_h &\le C\eta_h^{-1}F_{\rm in}, \label{eq:tbound}\\
\|x_h^{\fin}-x_h^{\pt}\| &\le Ch^2F_{\rm in},& \|t_h^{\fin}-t_h^{\pt}\|_h &\le Ch^2\eta_h^{-1}F_{\rm in}, \label{eq:discrepancy}\\
\|\vm_h^{\fin}-\vm_h^0\|_h &\le C(\eta_h^{-1}+h^2)F_{\rm in},& \mathfrak b_h[t_h^{\fin}] &\le C\eta_h^{-1}F_{\rm in}^2. \label{eq:monodifference}
\end{align}
Let $u_0$ denote the solution of the monopole problem \eqref{eq:monoPDE}.
Then
\begin{equation}\label{eq:momentlimit}
E_h\vm_h^{\fin}\to au_0|_\Omega,\qquad E_ht_h^{\fin}\to0 \quad\text{strongly in }L^2(\Omega).
\end{equation}
For any fixed $j\ge0$ and compact set $K\Subset\R^3\setminus\overline\Omega$, the scattered fields and their far fields converge to those of \eqref{eq:monoPDE} in $C^j(K)$ and $C^j(\Sph)$, respectively.
The error relative to the monopole point array at the same spacing satisfies
\begin{equation}\label{eq:fieldreference}
\|U_h-u_h^0\|_{C^j(K)} +\|U_h^\infty-(u_h^0)^\infty\|_{C^j(\Sph)} \le C_{K,j}(\eta_h^{-1}+h^2)F_{\rm in}.
\end{equation}
\end{theorem}
\begin{proof}
We first estimate the inverse of the Schur operator \eqref{eff:Schur}.
Choose $C_W$ such that $\|W_h\|\le C_W$ by \eqref{eq:inputs}.
Since $\Re\tau_h=\eta_h$ and $B_{0,h}$ is nonnegative, for $\eta_h>C_W$ we have
\begin{equation}\label{eq:coercive}
\Re\langle L_hz,z\rangle_h \ge\mathfrak b_h[z]+(\eta_h-C_W)\|z\|_h^2, \qquad \|L_h^{-1}\|\le(\eta_h-C_W)^{-1}.
\end{equation}
Indeed, the lower bound implies injectivity and hence invertibility in finite dimension.
Solving first for the quadrupole density and then for the monopole density in \eqref{eff:pointmatrix}, we obtain a uniform bound on $\mathbb B_h^{-1}$ and the estimate for $t_h^{\pt}$ in \eqref{eq:tbound}.

By Proposition~\ref{arr:residual} and \eqref{arr:point-error}, we have $X_h+Z_h\le CF_{\rm in}$, $\|r_h\|\le Ch^2F_{\rm in}$ and the first bound in \eqref{eq:discrepancy}.
To obtain the sharper estimate for the quadrupole density, we eliminate $\vm_h^{\fin}$ from \eqref{arr:residual-eq}.
This gives
\begin{equation}\label{eq:exactschur}
L_ht_h^{\fin}=\mathcal F_h+r_{2,h}+H_hD_h^{-1}r_{0,h}.
\end{equation}
The right-hand side is bounded by $CF_{\rm in}$ in $\ell_h^2$.
Testing \eqref{eq:exactschur} with $t_h^{\fin}$ and using \eqref{eq:coercive}, we obtain the bound for $t_h^{\fin}$ in \eqref{eq:tbound} and the energy estimate in \eqref{eq:monodifference}.
Subtracting $L_ht_h^{\pt}=\mathcal F_h$ from \eqref{eq:exactschur} and applying \eqref{eq:coercive} gives the second estimate in \eqref{eq:discrepancy}.
Finally, the first equation in \eqref{arr:residual-eq} gives
\[
\vm_h^{\fin}-\vm_h^0 =D_h^{-1}H_ht_h^{\fin}+D_h^{-1}r_{0,h},
\]
which yields the remaining estimate in \eqref{eq:monodifference}.

By Lemma~\ref{eff:monopole}, the monopole problem is uniquely solvable for real $a\ne0$, and the strong convergence of the interpolated inverses of $D_h$ gives $E_h\vm_h^0\to au_0|_\Omega$.
Together with \eqref{eq:tbound} and \eqref{eq:monodifference}, this proves \eqref{eq:momentlimit}.

The maps from the retained moment densities to the scattered field are uniformly bounded from $\ell_h^2\oplus\ell_h^2$ to $C^j(K)$, and the same holds for the far field in $C^j(\Sph)$.
The field estimates following \eqref{arr:point-error} therefore apply uniformly and give an error of order $h^2F_{\rm in}$ in both norms when we replace the finite clusters by point sources.
Omitting the quadrupoles from the point system gives a further error of order $\eta_h^{-1}F_{\rm in}$ by \eqref{eq:tbound} and the first row of \eqref{eff:pointmatrix}.
This proves \eqref{eq:fieldreference}.
The convergence of the monopole fields follows by cell quadrature as in the proof of Theorem~\ref{eff:physical}.
\end{proof}

In particular, the factor $\eta_h^{-1}$ in the second estimate of \eqref{eq:discrepancy} comes from applying $L_h^{-1}$ to the residual in \eqref{eq:exactschur}.
The positive detuning alone gives the bound \eqref{eq:coercive}, so no condition $a\le-k_0^2$ is needed here.

\subsection{The rescaled quadrupole density and the interior field}
We next determine the leading term of the quadrupole density.
It is governed by the second derivatives of the total monopole field $u_0$.

\begin{proposition}[Sharp rescaled limit]\label{prop:rescaled}
Under the assumptions of Theorem~\ref{thm:noncritical}, let
\begin{equation}\label{eq:forcinglimit}
F_0=g=\Q u_0|_\Omega\in L^2(\Omega),
\end{equation}
where $g$ is the right-hand side of \eqref{num:Schur} for the incident field $U^{\inc}$.
Then
\begin{equation}\label{eq:rescaled}
\eta_hE_ht_h^{\pt}\to F_0,\qquad \eta_hE_ht_h^{\fin}\to F_0 \quad\text{strongly in }L^2(\Omega).
\end{equation}
Consequently, the $O(\eta_h^{-1})$ bound is sharp whenever $F_0\ne0$.
\end{proposition}
\begin{proof}
We first show that $\eta_h E_hL_h^{-1}P_h$ converges strongly to the identity.
Set $R_h=(B_{0,h}+\eta_hI)^{-1}$.
The positivity of $B_{0,h}$ gives $\|\eta_hR_h\|\le1$.
For $\phi\in C_c^\infty(\Omega)$, the support of $\phi$ is separated from the omitted cells for small $h$.
Hence the upper bound in \eqref{lat:discreteenergy} implies $\sup_h\mathfrak b_h[P_h\phi]<\infty$.
By the spectral theorem,
\[
\|\eta_hR_hP_h\phi-P_h\phi\|_h^2 \le\eta_h^{-1}\mathfrak b_h[P_h\phi]\to0,
\]
since $x^2/(\eta_h+x)^2\le x/\eta_h$ for $x\ge0$.
Since $E_hP_h\phi\to\phi$, the contraction bound and density give $\eta_hE_hR_hP_h\to I$ strongly on $L^2(\Omega)$.
With $\varepsilon_h=\Im\tau_h$, the resolvent identity gives
\[
\eta_h\|L_h^{-1}-R_h\| \le\frac{C_W+|\varepsilon_h|}{\eta_h-C_W}\to0.
\]
By the convergence of the incident fields and Lemmas~\ref{lat:blocks} and~\ref{eff:monopole}, $E_h\mathcal F_h$ converges strongly in $L^2(\Omega)$ to $g$, which equals $\Q u_0|_\Omega$ by \eqref{eff:monopole-forcing}.
Since $P_hE_h$ is the identity on the grid, we have $\eta_hE_ht_h^{\pt}=(\eta_hE_hL_h^{-1}P_h)E_h\mathcal F_h$.
The first factor is uniformly bounded and converges strongly to the identity, while the second converges to $F_0$.
This proves the first limit in \eqref{eq:rescaled}.
Multiplying the second estimate in \eqref{eq:discrepancy} by $\eta_h$ yields the second limit.
\end{proof}

The interpolated densities in \eqref{eq:rescaled} are piecewise constant, and their $L^2$ convergence gives no information on the boundary trace of $F_0$.
Even when $\Q U^{\inc}=0$, the scattered monopole field can contribute to $\Q u_0$.

\begin{corollary}[Interior field enhancement in the noncritical regime]\label{cor:noncritical-interior}
Under the assumptions of Theorem~\ref{thm:noncritical}, let $F_0=\Q u_0|_\Omega$ as in \eqref{eq:forcinglimit}.
Then
\begin{equation}\label{eq:noncritical-interior}
\begin{aligned}
\eta_h\mathcal U_h&\longrightarrow\frac{F_0(x)}{\beta\Lambda^3}b_q(y) \quad\text{in }L^2(\Omega;H^1(D)),\\
\eta_hh^3\|U_h\|_{L^2(\mathcal D_h)}&\longrightarrow\left(\frac{N}{\beta^2\Lambda^3}\right)^{1/2}\|F_0\|_{L^2(\Omega)}.
\end{aligned}
\end{equation}
In particular, if $F_0\ne0$, then $\|U_h\|_{L^2(\mathcal D_h)}\asymp(h^3\eta_h)^{-1}$.
\end{corollary}
\begin{proof}
The bounds \eqref{eq:tuningbounds} and the uniform invertibility of $\mathbb B_h$ in Theorem~\ref{thm:noncritical} allow us to apply Theorem~\ref{arr:interior-theorem}.
Multiplying \eqref{arr:corrector} by $\eta_h$ gives
\[
\left\|\eta_h\mathcal U_h-\frac{\eta_h E_ht_h^{\fin}(x)}{\beta\Lambda^3}b_q(y)\right\|_{L^2(\Omega;H^1(D))}\le C\eta_hh^6F_{\rm in}\to0,
\]
since $h^2\eta_h\to0$ and the incident fields are uniformly bounded in $C^4$ near $\overline\Omega$.
Since $b_q\in H^1(D)$, Proposition~\ref{prop:rescaled} now gives the first limit in \eqref{eq:noncritical-interior}.
The second follows from \eqref{arr:mass-identity} and $\|b_q\|_{L^2(D)}^2=N$.
\end{proof}

Since $h^3\eta_h\to0$, the interior $L^2$ norm diverges whenever $F_0\ne0$.
For example, if $\eta_h=h^{-\gamma}$ with $0<\gamma<2$, then $\|U_h\|_{L^2(\mathcal D_h)}\asymp h^{-3+\gamma}$ in this case.
If $F_0=0$, \eqref{eq:noncritical-interior} gives only $\|U_h\|_{L^2(\mathcal D_h)}=o((h^3\eta_h)^{-1})$.

\subsection{The first correction to the scattered field}
The quadrupole density contributes to the scattered field both directly and through the change it induces in the monopole density.
We compute these two contributions relative to the monopole point array at the same lattice spacing and characterize when their sum vanishes in the far field.

\begin{corollary}[First noncritical far-field correction]\label{cor:correction}
Under the assumptions of Theorem~\ref{thm:noncritical}, let $F_0$ be given by \eqref{eq:forcinglimit} and set $V_1=D^{-1}HF_0$.
For the monopole field $u_h^0$ defined in \eqref{eq:monopoint}, we have
\begin{equation}\label{eq:firstfar}
\eta_h\left[U_h^\infty-(u_h^0)^\infty\right] \longrightarrow \frac1{4\pi}\left[ \widehat{\widetilde V_1}(k_0\theta) -k_0^2q(\theta)\widehat{\widetilde F_0}(k_0\theta)\right]
\end{equation}
in $C^j(\Sph)$ for every fixed $j\ge0$.
For every compact set $K\Subset\R^3\setminus\overline\Omega$, we also have
\begin{equation}\label{eq:firstfield}
\eta_h(U_h-u_h^0) \longrightarrow G_{k_0}*\widetilde V_1+\Q G_{k_0}*\widetilde F_0 \quad\text{in }C^j(K).
\end{equation}
The limit in \eqref{eq:firstfar} vanishes identically if and only if $F_0=0$.
If $F_0\ne0$, then for each fixed $j\ge0$,
\[
\|U_h^\infty-(u_h^0)^\infty\|_{C^j(\Sph)}\asymp\eta_h^{-1}.
\]
The limiting correction may still vanish in individual observation directions.
\end{corollary}
\begin{proof}
By Proposition~\ref{prop:rescaled}, $\eta_hE_ht_h^{\fin}\to F_0$ strongly in $L^2(\Omega)$.
For the monopole density, the first equation in \eqref{arr:residual-eq} gives
\[
\eta_h(\vm_h^{\fin}-\vm_h^0) =D_h^{-1}H_h(\eta_ht_h^{\fin})+\eta_hD_h^{-1}r_{0,h}.
\]
By \eqref{arr:row-residuals} and \eqref{arr:point-error}, $\|r_{0,h}\|_h=O(h^4)$, so the interpolant of the second term tends to zero by \eqref{eq:eta}.
The interpolant of the first converges strongly to $D^{-1}HF_0$ by Lemmas~\ref{lat:blocks} and~\ref{eff:monopole}.
The $O(h^2)$ error in the field approximation also tends to zero after multiplication by $\eta_h$.
Applying cell quadrature to the smooth exterior and far-field kernels as in the proof of Theorem~\ref{eff:physical} proves \eqref{eq:firstfar} and \eqref{eq:firstfield}.

To characterize the vanishing of the limiting far field, set
\[
 w=G_{k_0}*\widetilde V_1+\Q G_{k_0}*\widetilde F_0,\qquad
 P_0=-\Delta-k_0^2-a\mathbf1_\Omega.
\]
Since $G_{k_0}*\widetilde F_0\in H^2_{\rm loc}(\R^3)$, we have $w\in L^2_{\rm loc}(\R^3)$.
The equation $DV_1=HF_0$ implies $V_1=a w|_\Omega$, so that
\[
 P_0 w=\Q\widetilde F_0,\qquad P_0u_0=0 .
\]
Suppose that $w^\infty\equiv0$.
By Rellich's lemma and the connectedness of the exterior, $\op{supp}w\subset\overline\Omega$.
Choose $\chi\in C_c^\infty(\R^3)$ equal to one near $\overline\Omega$.
By density we may test the equation for $w$ with $\chi\overline{u_0}\in H_c^2(\R^3)$.
Since $a$ and $k_0$ are real, $P_0(\chi\overline{u_0})$ vanishes in a neighborhood of $\op{supp}w$.
It follows that
\[
 0=\int_{\R^3} w\,P_0(\chi\overline{u_0})\,\dd x
   =\int_\Omega F_0\,\Q\overline{u_0}\,\dd x
   =\|F_0\|_{L^2(\Omega)}^2 .
\]
Conversely, if $F_0=0$, then $V_1=D^{-1}HF_0=0$, and hence $w=0$.
For $F_0\ne0$, convergence in \eqref{eq:firstfar} to a nonzero function gives the stated two-sided estimate in each $C^j(\Sph)$ norm.
\end{proof}

Replacing $u_h^0$ by $u_0$ in \eqref{eq:firstfar} would require $\eta_h\|(u_h^0)^\infty-u_0^\infty\|\to0$.
The qualitative convergence of the monopole point array does not provide this rate.

\section{Numerical methods and experiments}
\label{sec:numerics}

We study the Picard iteration for the coupled volume equations and compare it with an adjoint iteration and preconditioned GMRES.
We then test the coupled and fourth-order formulations on the unit cube and compute the far field of a finite sample.
Finally, in Section~\ref{num:microscopic}, we test the point approximation against a numerical solution of the transmission problem for twelve balls.

The numerical mesh size $\ell$ is independent of the physical lattice spacing $h$.
A subscript $\ell$ denotes discretization on the numerical grid, as specified for the outgoing problem in Section~\ref{num:discretization}.
For cell values $z_i$, we write $\|z\|_\ell^2=\ell^3\sum_i|z_i|^2$.
For a matrix $A$, $\|A\|_2$ denotes its Euclidean operator norm and $\kappa_2(A)=\|A\|_2\|A^{-1}\|_2$ its condition number when $A$ is invertible.

\subsection{Iterative solution of the effective scattering problem}
Eliminating the monopole density in \eqref{num:block} gives the Schur equation $L_\tau t=g$ with $g$ as in \eqref{num:Schur}.
Once $t$ is known, we recover $\vm=D^{-1}(f_0+Ht)$ and then $u$ from \eqref{eff:reconstruction}.
For a plane wave incident in the direction $d\in\Sph$, we have $f_0=e^{ikd\cdot x}$ and $f_2=-k^2q(d)f_0$.

By lattice coercivity and the Poincar\'e inequality on $H_0^1(\Omega)$, $\beta_0:=\inf\operatorname{spec}(B_0)>0$.
For real $\tau>-\beta_0$, let $P_\tau=B_0+\tau I$.
Starting from $t^{(0)}=0$, we consider the Picard iteration
\begin{equation}\label{num:Picard}
\boxed{\begin{aligned}
D\vm^{(j)}&=f_0+Ht^{(j)},\\
P_\tau t^{(j+1)}&=f_2+H\vm^{(j)}+Vt^{(j)}.
\end{aligned}}
\end{equation}
Equivalently, $t^{(j+1)}=P_\tau^{-1}(g+Wt^{(j)})$.
Each step requires two applications of $H$, one of $V$ and one solve each with $D$ and $P_\tau$.
The latter is a nonlocal elliptic operator of order two.
In the discrete system, \eqref{num:Picard} reuses factorizations of $D_\ell$ and $P_{\tau,\ell}$ without forming $H_\ell D_\ell^{-1}H_\ell$.
With $N_{\rm grid}$ cells, dense storage requires $O(N_{\rm grid}^2)$ memory and dense factorization takes $O(N_{\rm grid}^3)$ operations.
When the frequency is fixed and only the incident field varies, one can also reuse a direct factorization of the Schur matrix.

\begin{proposition}[Convergence of the Schur iteration]\label{num:contraction}
Assume that $\tau> -\beta_0$ and
\begin{equation}\label{num:qbnd}
q_\tau:=\frac{\|W\|_{L^2\to L^2}}{\beta_0+\tau}<1.
\end{equation}
Then \eqref{num:Picard} converges to the unique solution of \eqref{num:block}.
For any initial $t^{(0)}\in L^2(\Omega)$,
\[
\|t^{(j)}-t\|_2\le q_\tau^j\|t^{(0)}-t\|_2.
\]
If $r^{(j)}=g-L_\tau t^{(j)}$, with $t^{(j)}\in D(B_0)$, then
\begin{equation}\label{num:residual-bound}
\|t-t^{(j)}\|_2 \le\frac{\|P_\tau^{-1}r^{(j)}\|_2}{1-q_\tau} \le\frac{\|r^{(j)}\|_2}{(\beta_0+\tau)(1-q_\tau)}.
\end{equation}
Moreover, $\|\vm-\vm^{(j)}\|_2\le\|D^{-1}H\|\,\|t-t^{(j)}\|_2$.
The corresponding exterior fields and far fields converge in every fixed smooth norm used in Theorem~\ref{eff:physical}.
\end{proposition}
\begin{proof}
By the spectral theorem, $\|P_\tau^{-1}\|=(\beta_0+\tau)^{-1}$.
Hence $T_\tau:=P_\tau^{-1}W$ satisfies $\|T_\tau\|\le q_\tau<1$.
The contraction mapping theorem gives a unique fixed point $t$ and the geometric error estimate.
The fixed-point equation implies $t\in D(B_0)$ and $L_\tau t=g$.
Since $(I-T_\tau)(t-t^{(j)})=P_\tau^{-1}r^{(j)}$, we obtain \eqref{num:residual-bound}.
The estimate for $\vm$ follows from $\vm-\vm^{(j)}=D^{-1}H(t-t^{(j)})$.
The field estimates now follow from the smoothness of the kernels in \eqref{eff:reconstruction} and \eqref{eq:farfield} for the indicated observation sets.
\end{proof}

Condition~\eqref{num:qbnd} holds for all sufficiently large fixed $\tau$.
Such detunings still lie in the critical regime.
The scalar limit of Section~\ref{sec:noncritical} requires the detuning to grow as $h\to0$.

The proof only requires $\|P_\tau^{-1}W\|<1$.
For the discrete system, convergence from every initial vector to the unique solution is equivalent to $\rho(T_{\tau,\ell})<1$, where $T_{\tau,\ell}=P_{\tau,\ell}^{-1}W_\ell$ and $\rho$ denotes the spectral radius.
Even when $L_{\tau,\ell}$ is invertible, this condition may fail.

In the computations below we monitor the residual of the original block or Schur equation.
Under \eqref{num:qbnd}, an additive error of norm at most $\varepsilon$ at each step contributes at most $\varepsilon/(1-q_\tau)$ to the limiting error bound.
This factor determines the accuracy required of the inner solves.

Even when the Picard iteration diverges, we can obtain a convergent iteration by applying the adjoint of a preconditioned Schur operator to the residual.
For $\tau\in\R\setminus\mathcal E$ and real $\zeta>-\beta_0$, set
\begin{equation}\label{num:preconditioned}
\begin{aligned}
P_\zeta&=B_0+\zeta I,\qquad C_\zeta=W+(\zeta-\tau)I,\\
\mathcal A_\zeta&=I-P_\zeta^{-1}C_\zeta,\qquad b_\zeta=P_\zeta^{-1}g.
\end{aligned}
\end{equation}
The bounded operator $\mathcal A_\zeta$ extends $P_\zeta^{-1}L_\tau$ from $D(B_0)$ to $L^2(\Omega)$.
Since $P_\zeta^{-1}$ is compact, $\mathcal A_\zeta$ is Fredholm of index zero.
If $\mathcal A_\zeta z=0$, then $z=P_\zeta^{-1}C_\zeta z\in D(B_0)$ and $L_\tau z=0$.
Thus, $z=0$ and $\mathcal A_\zeta$ is invertible.
We set
\[
\sigma_\zeta=\inf_{\|z\|_2=1}\|\mathcal A_\zeta z\|_2>0, \qquad \Sigma_\zeta=\|\mathcal A_\zeta\|.
\]

\begin{proposition}[Adjoint fixed-point iteration]\label{num:normal}
For $0<\gamma<2/\Sigma_\zeta^2$, the iteration
\begin{equation}\label{num:normal-iteration}
\boxed{t^{(j+1)}=t^{(j)}+ \gamma\mathcal A_\zeta^* \bigl(b_\zeta-\mathcal A_\zeta t^{(j)}\bigr)}
\end{equation}
converges in $L^2(\Omega)$ to the solution of $L_\tau t=g$.
Its error contraction factor is at most
\[
\max\{|1-\gamma\sigma_\zeta^2|, |1-\gamma\Sigma_\zeta^2|\}<1.
\]
If the two extremal bounds are known, then the choice $\gamma=2/(\sigma_\zeta^2+\Sigma_\zeta^2)$ gives the factor $(\kappa_\zeta^2-1)/(\kappa_\zeta^2+1)$, where $\kappa_\zeta=\Sigma_\zeta/\sigma_\zeta$.
\end{proposition}
\begin{proof}
The error at each step is obtained by applying $I-\gamma\mathcal A_\zeta^*\mathcal A_\zeta$ to the preceding error.
Since the spectrum of $\mathcal A_\zeta^*\mathcal A_\zeta$ lies in $[\sigma_\zeta^2,\Sigma_\zeta^2]$, the spectral theorem gives the stated contraction factor.
The limit satisfies the normal equation and hence $\mathcal A_\zeta t=b_\zeta$ by invertibility.
It follows that $t=P_\zeta^{-1}(g+C_\zeta t)\in D(B_0)$ and $L_\tau t=g$.
\end{proof}

To implement \eqref{num:normal-iteration} without forming the normal matrix, we use $\mathcal A_\zeta^*=I-C_\zeta^*P_\zeta^{-1}$ and $W^*=V^*+H^*D^{-*}H^*$, where $D^{-*}=(D^{-1})^*$.
As in the classical gradient method for the normal equations \cite{Saad}, the convergence factor depends on the square of the condition number.

We also apply left-preconditioned GMRES \cite{GMRES} to $\mathcal A_{\zeta,\ell}t_\ell=b_{\zeta,\ell}$.
This method avoids the adjoint solves.
Its convergence depends on the spectrum and nonnormality of the preconditioned matrix.
For both methods, we use the residual of the original Schur equation as the stopping criterion.

\subsection{Discretization of the volume equations}
\label{num:discretization}
We discretize \eqref{num:block} by the lattice sums of Section~\ref{arr:point-model}.
For a numerical mesh of spacing $\ell$, let $I_\ell$ denote the indices of the retained cells in \eqref{lat:cells} and $x_i=\ell i$ their centers.
We use the matrices $S_\ell,H_\ell,K_{0,\ell},V_\ell$ of \eqref{lat:discreteblocks}, with $h$ replaced by $\ell$ and the wavenumber fixed at $k$.
The sampled data are $f_{0,\ell,i}=U^{\inc}(x_i)$ and $f_{2,\ell,i}=\Q U^{\inc}(x_i)$.
We set
\begin{equation}\label{num:discrete}
\begin{aligned}
B_{0,\ell}&=\lambda\ell^{-2}I-K_{0,\ell},\qquad D_\ell=a^{-1}I-S_\ell,\\
D_\ell \vm_\ell-H_\ell t_\ell&=f_{0,\ell},\\
-H_\ell \vm_\ell+(B_{0,\ell}+\tau I-V_\ell)t_\ell&=f_{2,\ell}.
\end{aligned}
\end{equation}
This is the point system of Section~\ref{eff:schur-section} with $h=\ell$, $k_\ell=k$, $a_\ell=a$ and $\tau_\ell=\tau$.
For fixed $\tau\notin\mathcal E$, Theorem~\ref{eff:stability} therefore gives convergence of the interpolated solutions as $\ell\to0$.
As in \eqref{lat:discreteblocks}, we omit the self-interactions.
The limit of $V_\ell$ already includes the contact term $k^2c_T I$.
The outgoing Green function $G_k$ incorporates the radiation condition.

Since the factor $\ell^{-2}$ amplifies any error in $\lambda$, we evaluate this constant by the rapidly convergent formula
\begin{equation}\label{num:Ewald}
\lambda=4\pi^3\sum_{n\in\Z^3\setminus\{0\}} \mathsf H_4(n)\int_1^\infty (r^{7/2}+1)e^{-\pi|n|^2r}\dd r,
\end{equation}
where $\mathsf H_4$ is defined in \eqref{lat:harmonic4}.
To derive \eqref{num:Ewald}, we use the Mellin representation of $|n|^{-9}$ and split the integral at one.
On $(0,1)$, Poisson summation for $\Theta(r)=\sum_n\mathsf H_4(n)e^{-\pi r|n|^2}$ gives $\Theta(r)=r^{-11/2}\Theta(1/r)$.
The change of variables $r\mapsto1/r$ then gives the second term in the integrand.
Cutoffs $|n|_\infty\le4$ and $|n|_\infty\le5$ agree to thirteen significant digits, giving $\lambda\simeq17.8088270688626$.

For a plane wave incident in the direction $d$, cell quadrature in \eqref{eq:farfield} gives
\begin{equation}\label{num:farfield}
u_\ell^\infty(\theta;d)=\frac{\ell^3}{4\pi} \sum_{i\in I_\ell} e^{-ik\theta\cdot x_i} \{\vm_{\ell,i}-k^2q(\theta)t_{\ell,i}\}.
\end{equation}

\subsection{Numerical experiments for the effective model}
\label{num:effective-tests}
We measure the algebraic error by comparison with a direct solution on the same grid.
To assess the discretization, we use an exact solution for the interior problem and compare successive meshes for the scattering problem.

\noindent\textit{Comparison with a fourth-order solver.}
Equation~\eqref{eq:fourth} holds in the interior of the sample.
For scattering, a scalar solver must also account for the boundary condition on $t$, the continuity of $u$ and the flux jump in \eqref{eff:interface}.
Clamped or simply supported plate conditions would generally give a different problem.
The coupled formulation uses first-order Sobolev spaces, while a conforming fourth-order formulation typically requires $H^2$ trial functions.
Mixed methods and $C^0$ interior-penalty methods avoid the global $C^1$ requirement (see, for example, \cite{BrennerSung}).

For elliptic bulk discretizations, the unpreconditioned fourth-order matrix typically has condition number of order $\ell^{-4}$, while the coupled second-order matrix has order $\ell^{-2}$ under a coercive scaling.
To compare both solvers for the same discrete boundary value problem, we consider a separable example with a prescribed exact solution.
On $(0,1)^3$, we impose $u=t=0$ on the boundary and solve
\[
\mathscr A u-\Q t=F,\qquad \mathscr L t-\Q u=G,
\]
where $\mathscr A=-\Delta+1$ and $\mathscr L=-4\partial_1^2-4\partial_2^2-\partial_3^2+2$.
We choose these coefficients to obtain a coercive example with the same coupling as the bulk equations, independently of the square-lattice values.
Let $\phi_{pqr}(x)=\sin(p\pi x_1)\sin(q\pi x_2)\sin(r\pi x_3)$, where $p,q,r$ are positive integers, and take
\begin{equation}\label{num:exact-solution}
u=\phi_{121}+0.3\phi_{312},\qquad t=0.2\phi_{121}-0.15\phi_{312},\qquad F=\mathscr A u-\Q t,\quad G=\mathscr L t-\Q u.
\end{equation}
These functions satisfy the prescribed boundary conditions.

We use centered differences on $n^3$ interior nodes with mesh size $\ell=(n+1)^{-1}$.
Let $A_\ell,L_\ell,Q_\ell$ be the matrices discretizing $\mathscr A,\mathscr L,\Q$ with zero boundary values, and let $F_\ell,G_\ell$ be the sampled forcing terms.
The matrices commute and are diagonalized by the discrete sine transform.
For a sine-mode index $p=(p_1,p_2,p_3)\in\{1,\ldots,n\}^3$, put $d_j=4\ell^{-2}\sin^2(p_j\pi\ell/2)$.
Their eigenvalues are
\[
\widehat A_\ell(p)=d_1+d_2+d_3+1,\qquad \widehat L_\ell(p)=4d_1+4d_2+d_3+2,\qquad \widehat Q_\ell(p)=d_2-d_1.
\]
Starting from $t^{(0)}=0$, we compare the block iteration
\[
A_\ell u^{(j+1)}=F_\ell+Q_\ell t^{(j)},\qquad L_\ell t^{(j+1)}=G_\ell+Q_\ell u^{(j+1)}
\]
with direct sine-transform inversion of
\begin{equation}\label{num:fourth-discrete}
(L_\ell A_\ell-Q_\ell^2)u_\ell =L_\ell F_\ell+Q_\ell G_\ell, \qquad t_\ell=L_\ell^{-1}(G_\ell+Q_\ell u_\ell).
\end{equation}
Since the three matrices commute, eliminating $t$ gives exactly this fourth-order system.
The iteration factor in each sine mode is $\widehat Q_\ell(p)^2/(\widehat A_\ell(p)\widehat L_\ell(p))\le1/4$.
Let $u_\ell^{\rm ex},t_\ell^{\rm ex}$ denote samples of \eqref{num:exact-solution}.
Table~\ref{num:table-bulk} reports $\|u_\ell-u_\ell^{\rm ex}\|_\ell/\|u_\ell^{\rm ex}\|_\ell$ and $\|t_\ell-t_\ell^{\rm ex}\|_\ell/\|t_\ell^{\rm ex}\|_\ell$.
The iteration stops when the norm of the block residual divided by $\|(F_\ell,G_\ell)\|_\ell$ is below $10^{-11}$.

\begin{table}[htbp]
\centering
\small
\begin{tabular}{@{}rrrrrr@{}}
\toprule
$n$ & $\ell$ & Relative error in $u$ & Relative error in $t$ & Iterations & $\kappa_2(L_\ell A_\ell-Q_\ell^2)$\\
\midrule
7 & $1/8$ & $3.97\times10^{-2}$ & $5.30\times10^{-2}$ & 11 & $6.05\times10^{2}$\\
15 & $1/16$ & $9.77\times10^{-3}$ & $1.29\times10^{-2}$ & 12 & $1.01\times10^{4}$\\
31 & $1/32$ & $2.43\times10^{-3}$ & $3.20\times10^{-3}$ & 12 & $1.62\times10^{5}$\\
63 & $1/64$ & $6.07\times10^{-4}$ & $8.00\times10^{-4}$ & 12 & $2.60\times10^{6}$\\
\bottomrule
\end{tabular}
\caption{Relative discrete $L^2$ errors, iteration counts and fourth-order matrix condition numbers for the prescribed solution on the unit cube.}
\label{num:table-bulk}
\end{table}

\begin{figure}[htbp]
\centering
\includegraphics[width=\textwidth]{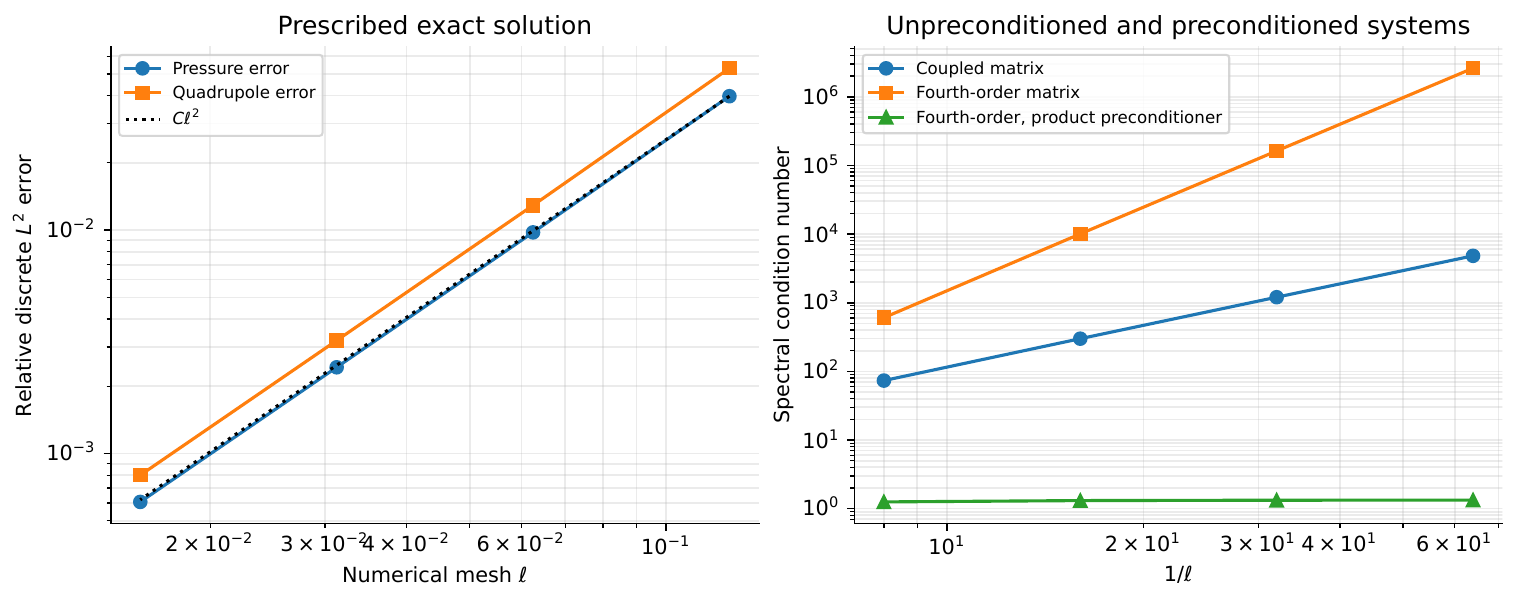}
\caption{Convergence and conditioning on the unit cube. The left panel shows second-order convergence for both fields. The right panel compares the condition numbers of the coupled matrix and the fourth-order matrix before and after preconditioning the latter by $L_\ell A_\ell$.}
\label{num:fig-bulk}
\end{figure}

As Figure~\ref{num:fig-bulk} shows, halving the mesh spacing reduces both errors by a factor of approximately four, while the iteration count remains between eleven and twelve.
The iterative and direct pressure solutions agree to within $5.3\times10^{-12}$ in relative norm.
At $n=63$, the unpreconditioned coupled and fourth-order condition numbers are approximately $4.82\times10^3$ and $2.60\times10^6$, respectively.
Preconditioning the fourth-order operator by $L_\ell A_\ell$ gives eigenvalues in $[3/4,1]$ and condition number at most $4/3$.
This bound is independent of the mesh size.
In this separable example the direct solver uses a fixed number of sine transforms, while each iteration requires two block solves and a residual evaluation.

\noindent\textit{Dependence on the detuning.}
We next give two examples on the same grid for which the scattering problem is uniquely solvable.
The Picard iteration converges in the first example and diverges in the second.

We take $\Omega=(-2,2)^3$, $k=1$, $a=-2$, and $U^{\inc}=e^{ix_1}$.
We use $n^3$ centered cells with $\ell=4/(n+1)$ and odd $n$.
Their closures lie strictly inside $\Omega$, as required by the inner-cell truncation.
For $n=7$, the numerical bottom eigenvalue of $B_{0,\ell}$ is $\beta_{0,\ell}=4.7590446851$ and $\|W_\ell\|_2=1.5128032806$.
At $\tau=4$, the matrix analogue of \eqref{num:qbnd} is $q_{\tau,\ell}=\|W_\ell\|_2/(\beta_{0,\ell}+\tau)=0.1727133$.
The norm and spectral radius of $T_{\tau,\ell}$ are $0.1189289$ and $0.1146432$, respectively.

We now set $\tau=-\beta_{0,\ell}+0.1\simeq-4.6590446851$ on the same mesh.
The preconditioner remains positive, but the spectral radius of the Picard matrix increases to $9.79294$.
The discrete Schur matrix is nonsingular.
Moreover, since $a=-2<-k^2$, Theorem~\ref{thm:finite-uniqueness} gives uniqueness for the continuum problem at every real detuning.
All iterations start from zero, and the stopping criterion is $\|g_\ell-L_{\tau,\ell}t_\ell^{(j)}\|_2/\|g_\ell\|_2<10^{-10}$.
Table~\ref{num:table-iterations} reports the corresponding iteration counts.
The adjoint iteration uses $\zeta=\tau$ and the optimal constant step computed from the extremal singular values of $\mathcal A_{\tau,\ell}$.

\begin{table}[htbp]
\centering
\small
\begin{tabular}{@{}rrrrr@{}}
\toprule
$\tau$ & $\rho(T_{\tau,\ell})$ & Picard & GMRES & Adjoint fixed point\\
\midrule
$4.0000$ & $0.1146$ & 11 & 7 & 12\\
$-4.6590$ & $9.7929$ & diverges & 8 & 3566\\
\bottomrule
\end{tabular}
\caption{Numbers of iterations required to reduce the relative residual of the unpreconditioned Schur equation below $10^{-10}$. The divergent Picard run is stopped when the relative residual exceeds $10^8$.}
\label{num:table-iterations}
\end{table}

\begin{figure}[htbp]
\centering
\includegraphics[width=\textwidth]{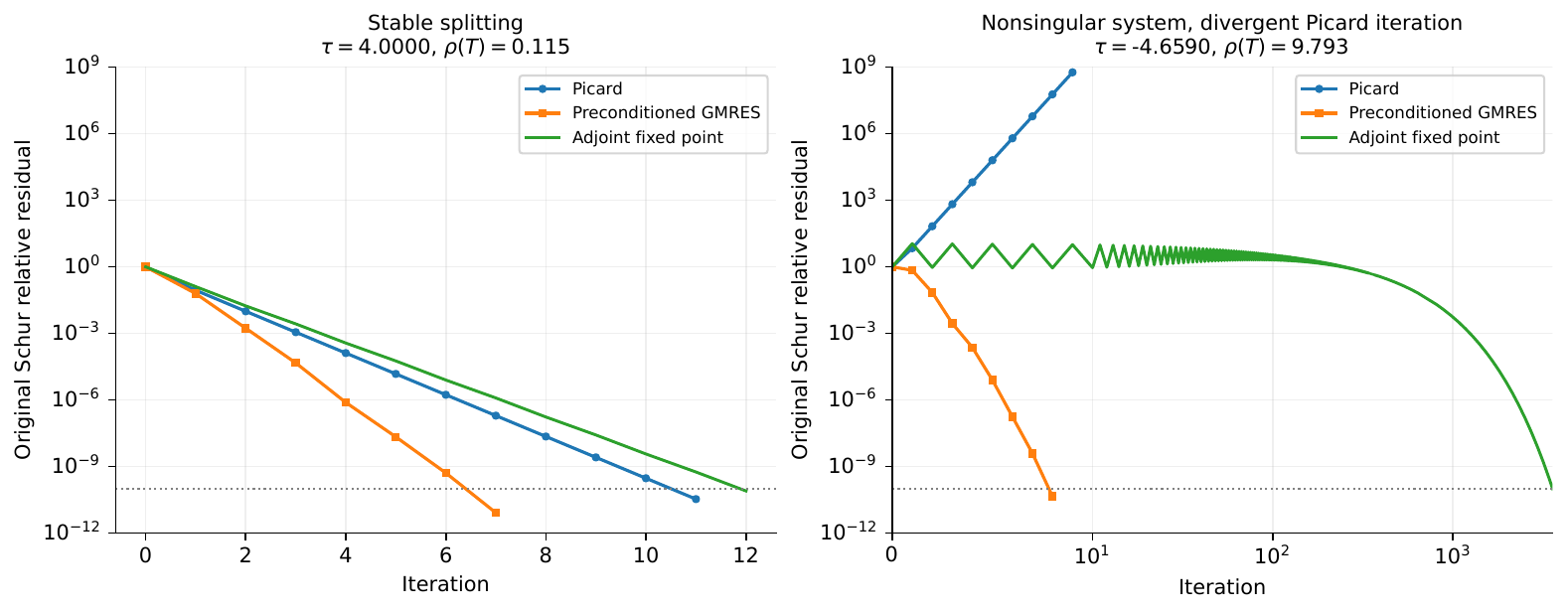}
\caption{Relative residuals of the original Schur equation. All three iterations converge for $\tau=4$ (left). At the negative detuning (right), Picard diverges while GMRES and the adjoint iteration converge. The horizontal scale on the right is linear up to ten iterations and logarithmic thereafter.}
\label{num:fig-iterations}
\end{figure}

Figure~\ref{num:fig-iterations} shows the residuals for both detunings.
At the negative detuning, preconditioned GMRES reaches the prescribed tolerance in eight iterations, while the adjoint iteration requires 3566.
Here, $\kappa_2(\mathcal A_{\tau,\ell})\simeq16.98$, and the convergence factor in Proposition~\ref{num:normal} depends on its square.
For both detunings, the GMRES solution agrees with the direct Schur solution to within $3.1\times10^{-12}$ in relative quadrupole norm.

\noindent\textit{Three-dimensional plane-wave scattering.}
We now refine the grid for $\Omega=(-2,2)^3$, $k=1$, $a=-2$, $\tau=4$ and $U^{\inc}=e^{ix_1}$, using the same centered cells.
At $\tau=4$ both inequalities in \eqref{eff:range} hold strictly, since $c_T<1.044$ by \eqref{cert:ct}.
From the three-dimensional densities $\vm_\ell$ and $t_\ell$, we compute the far field in the directions $\theta_j=(\cos\varphi_j,\sin\varphi_j,0)$, where $\varphi_j=2\pi j/360$ and $j=0,\ldots,360$.
We write $u_n^\infty=u_{4/(n+1)}^\infty$ and use the Euclidean norm on these samples.
We stop the Picard iteration at a relative Schur residual of $10^{-10}$.
Table~\ref{num:table-scattering} also gives the residual of the full block system.

\begin{table}[htbp]
\centering
\small
\begin{tabular}{@{}rrrrrr@{}}
\toprule
$n$ & $N_{\rm grid}=n^3$ & Picard steps & Block residual & Error versus direct solve & Far-field change\\
\midrule
5 & 125 & 11 & $1.62\times10^{-11}$ & $2.78\times10^{-12}$ & ---\\
7 & 343 & 11 & $1.76\times10^{-11}$ & $3.15\times10^{-12}$ & $1.05\times10^{-1}$\\
9 & 729 & 11 & $1.62\times10^{-11}$ & $2.97\times10^{-12}$ & $6.45\times10^{-2}$\\
11 & 1331 & 11 & $1.46\times10^{-11}$ & $2.72\times10^{-12}$ & $4.37\times10^{-2}$\\
13 & 2197 & 11 & $1.32\times10^{-11}$ & $2.48\times10^{-12}$ & $3.17\times10^{-2}$\\
\bottomrule
\end{tabular}
\caption{Plane-wave scattering at $\tau=4$. The block residual is relative to $\|(f_{0,\ell},f_{2,\ell})\|_2$. The comparison with the direct solution uses the relative norm of $(\vm_\ell,t_\ell)$. The last column gives the relative change $\|u_n^\infty-u_{n-2}^\infty\|/\|u_n^\infty\|$ on the sampled angles.}
\label{num:table-scattering}
\end{table}

The Picard iteration takes eleven steps on every mesh.
The algebraic error is much smaller than the relative change in the far field between successive meshes, which is still about $3.17\%$ on the last refinement.
These differences measure sensitivity to the mesh and give no bound on the continuum error.

\begin{figure}[htbp]
\centering
\includegraphics[width=\textwidth]{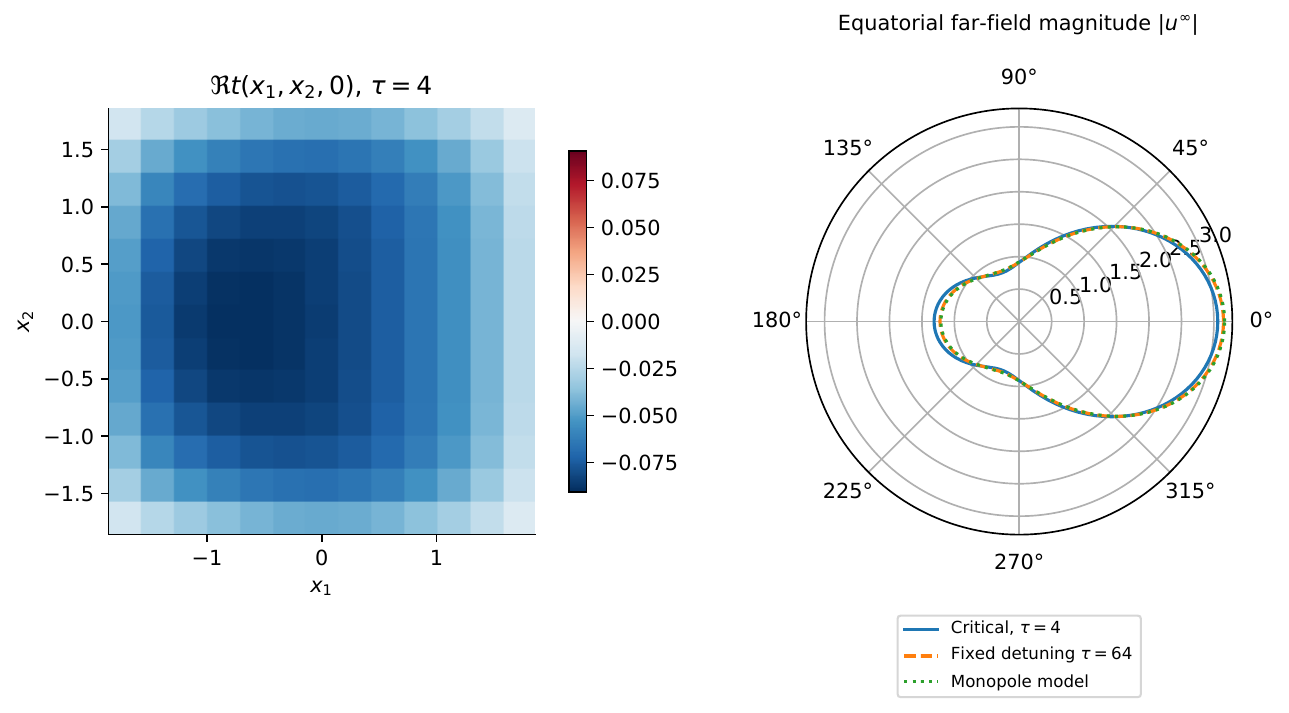}
\caption{Three-dimensional effective scattering for $n=13$. The left panel shows the quadrupole density in the midplane at $\tau=4$. The right panel compares the equatorial far-field magnitudes for two fixed detunings and the monopole model on the same mesh.}
\label{num:fig-scattering}
\end{figure}

Figure~\ref{num:fig-scattering} shows the quadrupole density at $n=13$ and compares the far fields at $\tau=4$, at the larger fixed detuning $\tau=64$, and in the monopole model.
The latter is computed on the same mesh by setting $t_\ell=0$ and solving $D_\ell\vm_\ell^0=f_{0,\ell}$.
Normalizing by the norm of this monopole far field, the relative differences are approximately $4.99\%$ and $0.766\%$, respectively.
The discrete quadrupole norms $\|t_\ell\|_\ell$ decrease from $0.4272$ to $0.06287$.
Both detunings are fixed and hence belong to the critical regime.
The decrease illustrates the suppression of the quadrupole response as the detuning increases.

\subsection{Comparison with microscopic scattering}
\label{num:microscopic}
We finally examine the approximation of a finite cluster by a point monopole and a point quadrupole.
For three aligned clusters, we solve the transmission problem by a spherical-wave expansion and compare the moments and the far field with those of the point system at the same frequency.
We decrease the physical spacing $h$ while keeping the number of clusters fixed.

We take the reference geometry of Appendix~\ref{cert:section}, with $R=1$, $r=\mu=0.01$ and $v_b=v=\Lambda=1$.
We place three aligned quadrimers at $z_1=-he_1$, $z_2=0$, and $z_3=he_1$, with $s=h^3$ and incident field $e^{ik_hx_1}$.
Each of the twelve balls has radius $r_s=rs$.

On each ball, we expand the scattered field in outgoing spherical waves through degree $L_{\max}=3$.
If $c_j$ is a ball center, a basis function with boundary coefficient $b_{j,nm}$ contributes
\[
b_{j,nm}\frac{h_n^{(1)}(k_h|x-c_j|)}{h_n^{(1)}(k_hr_s)} Y_{nm}\!\left(\frac{x-c_j}{|x-c_j|}\right), \qquad 0\le n\le L_{\max},\quad -n\le m\le n.
\]
Here, $Y_{nm}$ are orthonormal spherical harmonics, $h_n^{(1)}=j_n+i y_n$ is the outgoing spherical Hankel function, and $y_n$ is the spherical Bessel function of the second kind.
The coefficient $b_{j,nm}$ therefore describes the contribution of ball $j$ to its own scattered trace.
The full trace includes the waves from the other balls.
For equal interior and exterior wave speeds, the transmission conditions on a single ball give the response factor
\[
\vartheta_n(z)= -\frac{(1-\delta_s)j_n'(z)} {j_n'(z)-\delta_s j_n(z)(h_n^{(1)})'(z)/h_n^{(1)}(z)}, \qquad z=k_hr_s.
\]
Multiplying the corresponding coefficient of the exciting trace by $\vartheta_n$ gives $b_{j,nm}$.
We obtain a finite linear system by projecting the waves from all other balls onto each boundary.
For the angular integrals, we use Gauss--Legendre quadrature in the polar cosine and the periodic trapezoidal rule in the azimuthal angle.

To compute $\alpha_0$ and $\alpha_2$, we apply the same solver to a single quadrimer with the regular incident waves in \eqref{loc:calibration}.
For each $h$, we determine the real frequency from $\Re(h^3/\alpha_2)=\lambda h^{-2}+4$.
The absolute residual in this equation is at most $1.7\times10^{-4}$ in the reported runs.
We use the complex polarizabilities computed at this frequency in the point system.
We recover the physical layer density using the single-layer eigenvalue $ik_hr_s^2j_n(k_hr_s)h_n^{(1)}(k_hr_s)$ and normalize its moments as in \eqref{loc:moments}.

We write $q^{\rm mic},p^{\rm mic}$ for the resulting three-cluster moment vectors and $q^{\pt},p^{\pt}$ for the point solution.
Table~\ref{num:table-microscopic} reports
\[
\varepsilon_{\rm mom}= \frac{\|(q^{\rm mic}-q^{\pt},p^{\rm mic}-p^{\pt})\|_2} {\|(q^{\pt},p^{\pt})\|_2},\qquad \varepsilon_{\rm quad}= \frac{\|p^{\rm mic}-p^{\pt}\|_2}{\|p^{\pt}\|_2},
\]
and
\[
\varepsilon_\infty= \frac{\|U_h^{\rm mic,\infty}-(U_h^{\pt})^\infty\|_{L^2(\Sph)}} {\|(U_h^{\pt})^\infty\|_{L^2(\Sph)}}.
\]
Here, $U_h^{\rm mic,\infty}$ and $(U_h^{\pt})^\infty$ denote the scattered far fields of the spherical-wave and point approximations, respectively.
We evaluate their norms by angular quadrature.
\begin{table}[htbp]
\centering
\small
\begin{tabular}{@{}rrrrr@{}}
\toprule
$h$ & $\omega_h$ & $\varepsilon_{\rm mom}$ & $\varepsilon_{\rm quad}$ & $\varepsilon_\infty$\\
\midrule
0.30 & 1.7400120229 & $2.57\times10^{-3}$ & $2.00\times10^{-2}$ & $4.25\times10^{-3}$\\
0.25 & 1.7400197301 & $7.87\times10^{-4}$ & $9.12\times10^{-3}$ & $1.50\times10^{-3}$\\
0.20 & 1.7400220941 & $1.86\times10^{-4}$ & $3.56\times10^{-3}$ & $4.08\times10^{-4}$\\
0.15 & 1.7400227085 & $3.02\times10^{-5}$ & $1.09\times10^{-3}$ & $7.40\times10^{-5}$\\
\bottomrule
\end{tabular}
\caption{Microscopic and point scattering for three quadrimers. For each $h$ we solve the real detuning equation and use the unrounded frequency. At the smallest spacings, the displayed digits do not resolve the $O(h^{12})$ tuning window.}
\label{num:table-microscopic}
\end{table}

At the same physical frequency, we repeat the twelve-ball solve with $(L_{\max},N_{\rm polar},N_{\rm azimuth})=(4,14,28)$ and $(3,16,32)$, compared with the baseline $(3,12,24)$.
We evaluate all far fields on the same $12\times24$ angular grid.
The relative changes in the monopole vector, quadrupole vector, and far field are each below $3\times10^{-9}$.
The relative linear-system residuals are below $4\times10^{-14}$.
These checks give numerical evidence for the accuracy of the point approximation, without providing certified error bounds.
Since the number of clusters is fixed, the decrease in the errors establishes neither a homogenization rate nor a bound on the continuum error.

\subsection*{Declaration of AI use}
The authors interacted with and guided ChatGPT~6 whilst developing the proofs and then wrote the paper.
The authors take full responsibility for the accuracy and integrity of all content in this paper.

\appendix
\section{Layer potentials and operator expansions}
\label{app:layer-potentials}
We recall the layer-potential identities used in Section~\ref{p1:capacitance-notation} and derive the expansions of the two Dirichlet-to-Neumann maps at zero frequency.
In Sections~\ref{app:layer-definitions} and~\ref{app:operator-expansions}, we use the notation of Section~\ref{p1:capacitance-notation} and the Green function \eqref{p1:Green}.
In Section~\ref{app:isolated-expansion}, we apply these expansions to the square cluster with the sign convention of Section~\ref{loc:geometry}.
The geometry and wave speeds are fixed throughout this appendix.

\subsection{Layer potentials and jump relations}
\label{app:layer-definitions}
For a complex wavenumber $\kappa$, the single-layer potential and the Neumann--Poincar\'e operator are
\[
\mathcal S_D^\kappa[\varphi](x)=\int_\Gamma G^\kappa(x-y)\varphi(y)\,\dd\sigma(y),\qquad x\notin\Gamma,
\]
\[
\mathcal K_D^{\kappa,*}[\varphi](x)=\int_\Gamma\partial_{\nu_x}G^\kappa(x-y)\varphi(y)\,\dd\sigma(y),\qquad x\in\Gamma,
\]
initially for smooth densities.
We use the same notation $\mathcal S_D^\kappa$ for the common boundary trace.
The jump relations in \cite[(2.11)--(2.12)]{ADH} and \cite[(1.13)--(1.14)]{MTM} give
\begin{equation}\label{p1:layer-jumps}
\left.\mathcal S_D^\kappa[\varphi]\right|_+=\left.\mathcal S_D^\kappa[\varphi]\right|_-,\qquad \left.\partial_\nu\mathcal S_D^\kappa[\varphi]\right|_\pm=\left(\pm\tfrac12 I+\mathcal K_D^{\kappa,*}\right)\varphi.
\end{equation}

The trace operator $\mathcal S_D^0:L^2(\Gamma)\to H^1(\Gamma)$ is an isomorphism by \cite[Lemma~2.2]{ADH} and \cite[Lemma~1.4]{MTM}.
By symmetry of the kernel, duality and interpolation, $\mathcal S_D^0:Y\to X$ is also an isomorphism.

\subsection{Operator expansions}
\label{app:operator-expansions}
By \cite[Appendix~B.2.5.1, (B.55), and Lemma~B.11]{MTM}, the single-layer operator has the expansion
\begin{equation}\label{p1:Slayer}
\mathcal S_D^\kappa=\mathcal S_D^0+\sum_{n\ge1}\kappa^n\mathcal S_{D,n},\qquad \mathcal S_{D,n}[\varphi](x)=-\frac{i^n}{4\pi n!}\int_\Gamma |x-y|^{n-1}\varphi(y)\,\dd\sigma(y).
\end{equation}
In particular, the first correction has rank one and is given by
\[
\mathcal S_{D,1}[\varphi](x)=-\frac{i}{4\pi}\int_\Gamma\varphi\,\dd\sigma,\qquad x\in\Gamma.
\]
The series converges in $\mathcal L(L^2(\Gamma),H^1(\Gamma))$ and, by symmetry, duality and interpolation, also in $\mathcal L(Y,X)$.
The Taylor remainder estimates are uniform on smaller discs in $\kappa$.
Since $\mathcal S_D^0:Y\to X$ is invertible, analytic inversion gives, for sufficiently small $\kappa$,
\begin{equation}\label{p1:Sinverse}
(\mathcal S_D^\kappa)^{-1}=\sum_{n\ge0}\kappa^n\mathcal J_{D,n},\qquad \mathcal J_{D,0}=(\mathcal S_D^0)^{-1},\qquad \mathcal J_{D,n}=-\mathcal J_{D,0}\sum_{j=1}^n\mathcal S_{D,j}\mathcal J_{D,n-j}\quad(n\ge1),
\end{equation}
with convergence in $\mathcal L(X,Y)$.

For the Dirichlet-to-Neumann maps of Section~\ref{p1:capacitance-notation}, the layer representations and \eqref{p1:layer-jumps} yield
\[
T_{\rm int}(\kappa)=\left(-\tfrac12 I+\mathcal K_D^{\kappa,*}\right)(\mathcal S_D^\kappa)^{-1},\qquad T_{\rm ext}(\kappa)=\left(\tfrac12 I+\mathcal K_D^{\kappa,*}\right)(\mathcal S_D^\kappa)^{-1}.
\]
In particular,
\begin{equation}\label{p1:jump}
T_{\rm ext}(\kappa)=T_{\rm int}(\kappa)+(\mathcal S_D^\kappa)^{-1}.
\end{equation}
The formulas extend to $f\in X$ and densities in $Y$ by the continuity of the layer potentials and their weak normal traces.

To see why only even powers of $\kappa$ occur in the interior expansion, let $\mathcal H=\mathcal P_0$ be the componentwise harmonic extension and $R_D=(-\Delta_D)^{-1}$ the inverse Dirichlet Laplacian on $D$.
Expanding $\mathcal P_\kappa=(I-\kappa^2R_D)^{-1}\mathcal H$, we obtain
\begin{align}
\mathcal P_\kappa&=\mathcal H+\sum_{m\ge1}\kappa^{2m}R_D^m\mathcal H,\label{p1:Poisson}\\
T_{\rm int}(\kappa)&=T_0+\sum_{m\ge1}\kappa^{2m}I_{2m},\qquad T_0=T_{\rm int}(0),\qquad I_{2m}=\partial_\nu R_D^m\mathcal H.\label{p1:Tint}
\end{align}
These series converge in $\mathcal L(X,H^1(D))$ and $\mathcal L(X,Y)$, respectively.
Thus, $T_{\rm int}$ is analytic in $\kappa^2$, and \eqref{p1:jump} makes $T_{\rm ext}$ analytic in $\kappa$ near zero.
Green's formula yields
\begin{equation}\label{p1:Icoeff}
\langle I_{2m}f,g\rangle=-\int_D(R_D^{m-1}\mathcal Hf)(\mathcal Hg)\,\dd x,\qquad e^*I_2e=-\mathsf V_D.
\end{equation}
The static operator has kernel $\ker T_0=e\C^{N_D}$ and restricts to an isomorphism $T_0|_{X_0}:X_0\to Y_0$.
Indeed, the trace theorem and the Poincar\'e inequality make the Dirichlet energy coercive on traces with zero componentwise boundary averages.

\subsection{Higher-order expansion of the isolated quadrupole resonance}
\label{app:isolated-expansion}
The coefficients $\omega_2$ and $\omega_4$ in \eqref{loc:pole} and \eqref{arr:omega} come from the isolated cluster.
To compute them, we expand the boundary equation on $\partial D$, keeping the nonconstant part of the trace at each order.

With the sign convention of Section~\ref{loc:geometry}, write
\[
S_\kappa=S_0+\sum_{j\ge1}\kappa^j S_j,\qquad S_\kappa^{-1}=\sum_{j\ge0}\kappa^jJ_j.
\]
By \eqref{p1:Slayer} and \eqref{p1:Sinverse}, $S_0=-\mathcal S_D^0$, $S_j=-\mathcal S_{D,j}$ for $j\ge1$, and $J_j=-\mathcal J_{D,j}$ for $j\ge0$.
Comparing powers of $\kappa$ in $S_\kappa S_\kappa^{-1}=I$ gives
\[
J_0=S_0^{-1},\qquad J_n=-J_0\sum_{j=1}^nS_jJ_{n-j}\quad(n\ge1).
\]
In the quadrupole sector, the moments against $1$, $y_i$ and $|y|^2$ vanish by symmetry.
It follows from the kernels in \eqref{p1:Slayer} that $S_1=S_3=0$ on this sector, whence
\[
J_2=-J_0S_2J_0,\qquad J_4=J_0S_2J_0S_2J_0-J_0S_4J_0.
\]
Let $I_{2j}$ be the coefficients of $T_{\rm int}$ in \eqref{p1:Tint} and set $I_0=T_0$ and $E_j=I_j-J_j$ for $j=0,2,4$.
In the quadrupole sector, we obtain
\[
L_s=T_0+s^2L_2+s^4L_4+s^6L_6+O(s^7),
\]
\begin{align*}
L_2&=(\omega/v_b)^2I_2-\mu^2E_0,\\
L_4&=(\omega/v_b)^4I_4-\mu^2(\omega/v)^2E_2,\\
L_6&=(\omega/v_b)^6I_6-\mu^2(\omega/v)^4E_4.
\end{align*}
The equation $Q_YL_sf_q=0$ determines the successive corrections to $eb_q$.
Writing $R_*=A_0^{-1}$ on the mean-zero space, we set
\[
f_2=-R_*Q_YL_2eb_q,\qquad f_4=-R_*Q_Y(L_4eb_q+L_2f_2).
\]
Then $f_q=eb_q+s^2f_2+s^4f_4+O_X(s^6)$.
Substituting this expansion into the scalar equation for the pole gives $F(s,\omega)=F_0(\omega)+s^2F_2(\omega)+s^4F_4(\omega)+O(s^5)$, where
\begin{align*}
F_0&=\langle L_2eb_q,eb_q\rangle,\\
F_2&=\langle L_4eb_q+L_2f_2,eb_q\rangle,\\
F_4&=\langle L_6eb_q+L_4f_2+L_2f_4,eb_q\rangle.
\end{align*}
Equating the coefficients of $s^2$ and $s^4$ in $F(s,\omega_q(s))=0$ yields
\begin{equation}\label{arr:self-coefficients}
\omega_2=-\frac{F_2}{F_0'}(\omega_0),\qquad \omega_4=-\frac{F_4+\omega_2F_2'+\tfrac12\omega_2^2F_0''}{F_0'}(\omega_0).
\end{equation}
Both coefficients depend on the nonconstant part of the trace.
One can also determine $\omega_h$ directly from \eqref{arr:root} without computing $\omega_2$ and $\omega_4$ separately.

\section{A concrete parameter choice}
\label{cert:section}
We give explicit parameters for which the effective scattering problem is uniquely solvable for every real detuning.
At $\tau=4$, we also verify the two inequalities that exclude nonzero real bulk wave vectors.
We take
\begin{equation}\label{cert:parameters}
R=1,\qquad r=\mu=\frac1{100},\qquad v_b=v=\Lambda=1, \qquad \tau=4.
\end{equation}
Thus, the four physical balls in cell $i$ are $B(hi+h^3p_j,h^3/100)$, and $\delta_s=10^{-4}h^6$.

\subsection{Capacitance and quadrupole coupling}
We estimate the capacitance eigenvalues by placing point charges at the ball centers.
The sign of the exact charge on each component then gives bounds on the quadrupole moment.
Let
\[
b_e=(1,1,1,1),\qquad b_q=(1,-1,1,-1),\qquad b_d=(1,1,-1,-1).
\]
The corresponding capacitance eigenvalues are $c_e,c_q$ and $c_d$, with $c_d$ of multiplicity two.
We set
\[
\eta_e=\sqrt2+\tfrac12,\quad \eta_q=-\sqrt2+\tfrac12, \quad \eta_d=-\tfrac12,\qquad D_m=1+r\eta_m,\quad E=\frac{32}{25}r^2.
\]
Here, $m\in\{e,q,d\}$ labels a mode.

\begin{proposition}\label{cert:capacitance}
For the parameters \eqref{cert:parameters},
\begin{equation}\label{cert:capbounds}
\frac{4\pi r}{D_m+E}\le c_m\le\frac{4\pi r}{D_m-E}, \qquad (1-r)^2c_q\le\beta\le(1+r)^2c_q.
\end{equation}
In particular, $c_e<c_d<c_q$ and $\beta>0$.
\end{proposition}
\begin{proof}
Define the exterior harmonic comparison function
\[
\phi_m^{\rm app}(x)=\widehat c_m\sum_{j=1}^4 \frac{(b_m)_j}{4\pi|x-p_j|},\qquad \widehat c_m=\frac{4\pi r}{D_m}.
\]
Its charge on the $j$\textsuperscript{th} ball is exactly $\widehat c_m(b_m)_j$.
Its boundary value is $eb_m+e_m$, where
\[
\|e_m\|_\infty\le\frac{r^2}{D_m} \left(\frac{2}{\sqrt2(\sqrt2-r)}+\frac{1}{2(2-r)}\right) <\frac{E}{D_m}.
\]
The last inequality follows by replacing $\sqrt2$ in the parentheses by $7/5$ and using $r=1/100$.
The exact capacitary charge satisfies $(b_m)_j\rho_{b_m}>0$ on the $j$\textsuperscript{th} component, by the maximum principle and Hopf's lemma.
Thus, $\int_\Gamma|\rho_{b_m}|=4c_m$.
Reciprocity gives
\[
4(\widehat c_m-c_m)=\int_\Gamma e_m\rho_{b_m}\,\dd S, \qquad |\widehat c_m-c_m|\le(E/D_m)c_m.
\]
This proves the first bounds in \eqref{cert:capbounds}.
On a component where $b_q$ is positive, we have $(1-r)^2\le H(y)\le(1+r)^2$.
On a negative component the same bounds hold for $-H$.
For example, on the first sphere, writing $y=(1+\zeta_1,\zeta_2,\zeta_3)$ gives
\[
H(y)-(1-r)^2\ge2(\zeta_1+r)(1+\zeta_1-r)\ge0.
\]
Integration against the signed charge proves the bounds for $\beta$.
\end{proof}

Substituting the bounds in \eqref{cert:capbounds} gives the following strict enclosures.
\begin{center}
\small
\begin{tabular}{@{}lrr@{}}
\toprule
Quantity & Lower bound & Upper bound\\
\midrule
$c_e$ & $0.123287$ & $0.123319$\\
$c_d$ & $0.126278$ & $0.126312$\\
$c_q$ & $0.126806$ & $0.126840$\\
$c_q-c_d$ & $0.000494$ & $0.000562$\\
$\beta$ & $0.124282$ & $0.129390$\\
$k^2=\omega_0^2$ & $3.0272$ & $3.0281$\\
$a=a_0$ & $-17.934$ & $-17.612$\\
$r_0$ & $-0.028714$ & $-0.026487$\\
$\gamma_2$ & $0.00895$ & $0.00973$\\
\bottomrule
\end{tabular}
\end{center}
For these computations we use
\[
V_0=\frac{4\pi r^3}{3},\quad N=4V_0,\quad k^2=\frac{\mu^2c_q}{V_0},\quad a_0=\frac{4c_ec_q}{c_e-c_q},
\]
\[
r_0=-\frac{\mu^2\beta^2}{2\omega_0N},\qquad \gamma_2=\frac{\mu^2\beta^2\omega_0^4}{30\pi N}.
\]
For $0<c_e<c_q$, the expression $4c_ec_q/(c_e-c_q)$ decreases in $c_e$ and increases in $c_q$.
We use these monotonicities to bound $a_0$.
All interval computations use rational arithmetic with outward rounding.
We bound $\sqrt2$ by squaring rational endpoints and enclose $\pi$ by applying the alternating-series estimate to $\pi=16\arctan(1/5)-4\arctan(1/239)$.

\subsection{A bound on the lattice contact term}
To verify $\tau\ge k^2c_T$ at $\tau=4$, we estimate the tail of the spherical lattice sum defining $c_T$ by comparing the omitted cells with their volume integrals.

Write $\Slat_{aa}(L)=\sum_{0<|n|\le L}n_a^2K(n)$ and $d=\sqrt3/2$.
We claim that, for $L>3d$,
\begin{equation}\label{cert:tail}
|\Slat_{aa}-\Slat_{aa}(L)|\le \frac{114d}{L-d} +\frac{32004}{16(L-d)^2} \left(1-\frac{2d}{L-d}\right)^{-5}.
\end{equation}
Indeed, we set $F_a(x)=x_a^2K(x)$.
Its spherical mean is zero, and
\[
|F_a(x)|\le\frac{57}{4\pi}|x|^{-3},\qquad \|D^2F_a(x)\|_{\rm op}\le\frac{32004}{4\pi}|x|^{-5}.
\]
To check the second bound, the three terms in $4\pi F_a$ have numerator degrees $d_0=6,4,2$ and denominator powers $\nu=9,7,5$.
Their numerators satisfy the bounds $1,d_0,d_0(d_0-1)$ for value, gradient and Hessian on the unit sphere.
The product rule therefore gives
\[
105(228)+60(124)+12(52)=32004,
\]
where each parenthesis is $d_0(d_0-1)+2\nu d_0+\nu(\nu+1)$.
On a centered unit cube, the integral of the linear Taylor term vanishes and the quadrature error is at most one eighth of the supremum Hessian norm.
The omitted cubes lie outside the sphere of radius $L-d$, and two points of the same cube are at most $2d$ apart.
Summing the quadrature errors therefore gives the second term in \eqref{cert:tail}.
The symmetric difference between the union of the omitted cubes and $\{|x|>L\}$ lies in the shell $L-d\le|x|\le L+d$.
The absolute value of the resulting error is bounded by
\[
57\log\frac{L+d}{L-d}\le\frac{114d}{L-d}.
\]
The analogous outer boundary term tends to zero as its radius tends to infinity.
This proves \eqref{cert:tail}.

At $L=128$, replacing $d$ by $867/1000$ in the right side gives a bound less than $0.91$.
The finite sums obey
\begin{equation}\label{cert:finiteS}
\begin{aligned}
6.73854964572960&<\Slat_{11}(128)<6.73854964572961,\\
2.12950217566824&<\Slat_{33}(128)<2.12950217566825.
\end{aligned}
\end{equation}
To verify these bounds using rational arithmetic, we group the lattice points by squared radius.
For $1\le j\le128^2$, let
\[
P_a(j)=\sum_{|n|^2=j}n_a^2 \bigl[105(n_1^2-n_2^2)^2-60(n_1^2+n_2^2)j+12j^2\bigr].
\]
Then
\[
\Slat_{aa}(128)=\frac1{4\pi}\sum_{j=1}^{128^2} \frac{P_a(j)}{j^4\sqrt j}.
\]
We enclose each square root by squaring rational endpoints and bound $\pi$ as above.
Rounding outwards according to the sign of $P_a(j)$ gives \eqref{cert:finiteS}.
Since $\Slat_{22}=\Slat_{11}$ by cubic symmetry, we obtain
\begin{equation}\label{cert:ct}
c_T=\frac{2\Slat_{11}+\Slat_{33}}{14}-\frac4{15} <\frac{2(6.739+0.91)+2.130+0.91}{14}-\frac4{15} <1.044.
\end{equation}

\subsection{The verified model}
The capacitance bounds separate the quadrupole branch from the other constant-trace branches.
Using the rational endpoints before rounding and the bound \eqref{cert:ct}, we obtain
\begin{equation}\label{cert:margins}
-(a+k^2)>14.584,\qquad 4-k^2c_T>0.838.
\end{equation}
By Theorem~\ref{thm:finite-uniqueness}, the first inequality gives uniqueness for every real detuning.
Together the two inequalities exclude nonzero real bulk wave vectors at $\tau=4$ by \eqref{eq:dispersion} and \eqref{eq:principal}.
Thus, choosing the frequency by Proposition~\ref{arr:tuning} with $\eta_h=\tau=4$ gives an example of Theorem~\ref{eff:physical} on any fixed bounded Lipschitz domain with connected exterior.
The theorem applies for all sufficiently small $h$ without specifying a numerical threshold or a rate of convergence to the continuum.


\begin{thebibliography}{99}
\bibitem{MTM}
H. Ammari, B. Davies and E. O. Hiltunen, \emph{Mathematical Theories for Metamaterials: From Condensed Matter Theory to Subwavelength Physics}, CBMS Regional Conference Series in Mathematics, vol.~136, American Mathematical Society, Providence, RI, 2026.
\bibitem{Photonics}
H. Ammari, B. Fitzpatrick, H. Kang, M. Ruiz, S. Yu and H. Zhang, \emph{Mathematical and Computational Methods in Photonics and Phononics}, Mathematical Surveys and Monographs, vol.~235, American Mathematical Society, Providence, RI, 2018.
\bibitem{Minnaert}
H. Ammari, B. Fitzpatrick, D. Gontier, H. Lee and H. Zhang, \emph{Minnaert resonances for acoustic waves in bubbly media}, Annales de l'Institut Henri Poincar\'e C, Analyse non lin\'eaire \textbf{35} (2018), 1975--1998.
\bibitem{FA}
F. Feppon and H. Ammari, \emph{Modal decompositions and point scatterer approximations near the Minnaert resonance frequencies}, Studies in Applied Mathematics \textbf{149} (2022), 164--229.
\bibitem{ADH}
H. Ammari, B. Davies and E. O. Hiltunen, \emph{Functional analytic methods for discrete approximations of subwavelength resonator systems}, Pure and Applied Analysis \textbf{6} (2024), 873--939.
\bibitem{AZ}
H. Ammari and H. Zhang, \emph{Effective medium theory for acoustic waves in bubbly fluids near Minnaert resonant frequency}, SIAM Journal on Mathematical Analysis \textbf{49} (2017), 3252--3276.
\bibitem{AFLYZ}
H. Ammari, B. Fitzpatrick, H. Lee, S. Yu and H. Zhang, \emph{Double-negative acoustic metamaterials}, Quarterly of Applied Mathematics \textbf{77} (2019), 767--791.
\bibitem{FAH}
F. Feppon and H. Ammari, \emph{Homogenization of sound-soft and high-contrast acoustic metamaterials in subcritical regimes}, ESAIM: Mathematical Modelling and Numerical Analysis \textbf{57} (2023), 491--543.
\bibitem{ADFJM}
H. Ammari, Y. Du, X. Fu, W. Jing and M. Melcher, \emph{Band-edge homogenization and the sound-soft limit of finite bubbly crystals}, arXiv:2609.27494 (2026).
\bibitem{Bandgap}
H. Ammari, B. Fitzpatrick, H. Lee, S. Yu and H. Zhang, \emph{Subwavelength phononic bandgap opening in bubbly media}, Journal of Differential Equations \textbf{263} (2017), 5610--5629.
\bibitem{ALZ}
H. Ammari, H. Lee and H. Zhang, \emph{Bloch waves in bubbly crystal near the first band gap: A high-frequency homogenization approach}, SIAM Journal on Mathematical Analysis \textbf{51} (2019), 45--59.
\bibitem{CKP}
R. V. Craster, J. Kaplunov and A. V. Pichugin, \emph{High-frequency homogenization for periodic media}, Proceedings of the Royal Society A: Mathematical, Physical and Engineering Sciences \textbf{466} (2010), 2341--2362.
\bibitem{PS}
C. Pideri and P. Seppecher, \emph{A second gradient material resulting from the homogenization of an heterogeneous linear elastic medium}, Continuum Mechanics and Thermodynamics \textbf{9} (1997), 241--257.
\bibitem{LPDK}
F. Liu, P. Peng, Q. Du and M. Ke, \emph{Effective medium theory for photonic crystals with quadrupole resonances}, Optics Letters \textbf{46} (2021), 4597--4600.
\bibitem{Fradkin}
I. M. Fradkin, A. V. Nikulin, N. S. Solodovchenko, D. S. Filonov, D. G. Baranov, M. V. Rybin, K. B. Samusev, M. F. Limonov, S. A. Dyakov and N. A. Gippius, \emph{Quadrupole Mie-resonant metamaterial}, Photonics Research \textbf{14} (2026), 919--937.
\bibitem{Stein}
E. M. Stein, \emph{Singular Integrals and Differentiability Properties of Functions}, Princeton Mathematical Series, vol.~30, Princeton University Press, Princeton, NJ, 1970.
\bibitem{Mosco}
U. Mosco, \emph{Convergence of convex sets and of solutions of variational inequalities}, Advances in Mathematics \textbf{3} (1969), 510--585.
\bibitem{Saad}
Y. Saad, \emph{Iterative Methods for Sparse Linear Systems}, 2nd ed., Society for Industrial and Applied Mathematics, Philadelphia, PA, 2003.
\bibitem{GMRES}
Y. Saad and M. H. Schultz, \emph{GMRES: A generalized minimal residual algorithm for solving nonsymmetric linear systems}, SIAM Journal on Scientific and Statistical Computing \textbf{7} (1986), 856--869.
\bibitem{BrennerSung}
S. C. Brenner and L.-Y. Sung, \emph{$C^0$ interior penalty methods for fourth order elliptic boundary value problems on polygonal domains}, Journal of Scientific Computing \textbf{22--23} (2005), 83--118.
\bibitem{LiuMetafluids}
F. Liu, Z. Wang, M. Ke and Z. Liu, \emph{Metafluids beyond the bulk modulus}, Physical Review Letters \textbf{125} (2020), 185502.
\bibitem{TsimokhaSymmetry}
M. Tsimokha, V. Igoshin, A. Nikitina, I. Toftul, K. Frizyuk and M. Petrov, \emph{Acoustic resonators: Symmetry classification and multipolar content of the eigenmodes}, Physical Review B \textbf{105} (2022), 165311.
\bibitem{YuShi}
G. Yu and Z. Shi, \emph{Bianisotropic response of asymmetrical acoustic scatterers, including the quadrupole couplings}, Physical Review Applied \textbf{24} (2025), 034059.
\bibitem{SilveirinhaBC}
M. G. Silveirinha, \emph{Boundary conditions for quadrupolar metamaterials}, New Journal of Physics \textbf{16} (2014), 083042.
\end{thebibliography}
\end{document}